\documentclass[10pt,a4paper]{article}
\usepackage[textwidth=145mm,textheight=225mm]{geometry}
\usepackage{etoolbox}
\usepackage{amsmath,amssymb,amsthm}
\usepackage{microtype}
\usepackage{graphicx}
\usepackage{xcolor}
\usepackage{float}
\usepackage{booktabs}
\usepackage[ruled,vlined,linesnumbered,algo2e]{algorithm2e}
\usepackage{needspace}
\usepackage[loadonly,ignoredisplayed]{enumitem}
\usepackage{cite}
\usepackage[hidelinks]{hyperref}

\AtBeginEnvironment{table}{\setlength{\tabcolsep}{2.8pt}}
\DontPrintSemicolon
\newtheorem{theorem}{Theorem}[section]
\newtheorem{assumption}[theorem]{Assumption}
\newtheorem{lemma}[theorem]{Lemma}
\newtheorem{proposition}[theorem]{Proposition}
\newtheorem{corollary}[theorem]{Corollary}
\theoremstyle{definition}
\newtheorem{example}[theorem]{Example}
\numberwithin{equation}{section}
\AddToHook{env/theorem/before}{\Needspace{4\baselineskip}}
\AddToHook{env/lemma/before}{\Needspace{3\baselineskip}}
\AddToHook{env/proposition/before}{\Needspace{3\baselineskip}}
\AddToHook{env/corollary/before}{\Needspace{3\baselineskip}}

\newlist{assertions}{enumerate}{2}
\setlist[assertions,1]{label=(\roman*),wide=\parindent,labelsep=.33em,nosep}
\setlist[assertions,2]{label=(\alph*),wide=2\parindent,labelsep=.33em,nosep}

\newcommand{\R}{\mathbb{R}}
\newcommand{\sgn}{\operatorname{sgn}}
\newcommand{\shrink}{\operatorname{shrink}}
\newcommand{\dist}{\operatorname{dist}}
\newcommand{\Diag}{\operatorname{Diag}}
\newcommand{\uw}{\underline{\omega}}
\newcommand{\eps}{\varepsilon}
\newcommand{\Leb}{\operatorname{Leb}}

\title{Strict Saddle Avoidance and Escape Times in~Sparse~Optimization without Strict Complementarity}
\author{Lang Yu\thanks{School of Mathematics, Sichuan University, Chengdu 610064, China.\newline\hspace*{1.8em}Email:~\texttt{langyu9602@gmail.com}.}
\and Nanjing Huang\thanks{School of Mathematics, Sichuan University, Chengdu 610064, China.\newline\hspace*{1.8em}Email:~\texttt{nanjinghuang@hotmail.com} (corresponding author).}}
\date{}
\hypersetup{
  pdftitle={Strict Saddle Avoidance and Escape Times in Sparse Optimization without Strict Complementarity},
  pdfauthor={Lang Yu and Nanjing Huang}
}

\begin{document}
\maketitle

\begin{abstract}
In nonconvex sparse optimization, finite identification of the support and signs does not preclude convergence to a strict saddle point. We propose an event-triggered randomized proximal reweighting method for a class of nonseparable penalties. It randomly perturbs the thresholding input whenever a trial step would activate a zero coordinate or reverse a sign. Under a directional condition on the sampling law and a logarithmic integrability condition on its density, the iterates almost surely avoid all nonzero strict saddle points from every fixed initial point, even without strict complementarity or an active manifold. We establish a logarithmic upper bound on the conditional mean escape time after a perturbation is triggered. For each sufficiently small ball centered at such a saddle, the mean escape time from initialization is uniformly bounded over starting points. With the distribution of sampled radii fixed, changing how directions are sampled can reduce the probability of convergence to a given strict saddle point from one to zero.
\end{abstract}

\section{Introduction}\label{sec:intro}


Sparse optimization plays a central role in compressed sensing, high-dimensional statistics, and signal and image processing~\cite{Donoho2006CS,Tibshirani1996}.
The computational intractability of $\ell_0$ minimization~\cite{Natarajan1995Sparse} has motivated convex relaxations, most notably $\ell_1$ regularization.
Nonconvex alternatives for sparse recovery include the smoothly clipped absolute deviation (SCAD)~\cite{FanLi2001SCAD}, minimax concave (MCP)~\cite{Zhang2010MCP}, $\ell_q$ ($0<q<1$)~\cite{Chartrand2007Exact}, and logarithmic~\cite{CandesWakinBoyd2008} penalties.
Each has the separable form $\sum_{i=1}^n\varphi(|x_i|)$, so each component is penalized independently.

When several columns of a sensing matrix are highly correlated, a signal concentrated on a few of these coordinates can yield measurements nearly identical to those of a signal spread across many.
In such settings, a nonseparable penalty can promote concentration on fewer coordinates by adjusting each component's penalty according to its relative magnitude.
For instance, the partial derivative of the $\ell_1-\ell_2$ penalty with respect to $|x_i|$ is $1-|x_i|/\|x\|_2$ for $x_i\ne0$, so dominant components undergo less shrinkage.
Practical applications include fluorescent source localization~\cite{ZhangGengEtAl2016FMT,ZhangHeEtAl2021FMT}, magnetic resonance image reconstruction, spectral analysis, and image denoising with overcomplete dictionaries~\cite{yin2015minimization,lou2015computing}.

Although sparse recovery guarantees exist for several nonseparable penalties of difference form~\cite{ge2022dantzig,huo2023minimization,zhou2023rip,gu2024nonconvex,GeXieChen2024,CenZhangWangCen2019}, most algorithms remain tailored to individual models.
A common difficulty is that even after the support and signs stabilize, the iterates may converge to a strict saddle point, where the objective exhibits negative curvature on that support.
To study saddle avoidance across these models, we consider the unified problem
\begin{equation}\label{eq:P}
  \min_{x\in\R^n}\quad F(x):=g(x)+\lambda h(|x|),\qquad h(u):=\sum_{i=1}^n\varphi(u_i)-\alpha\,\varphi(\|u\|_p).
\end{equation}
Here $g:\R^n\to\R$ is a possibly nonconvex, twice continuously differentiable function with a Lipschitz continuous gradient. We take $\lambda>0$, $0<\alpha\le1$, and $1\le p<\infty$.
The scalar function $\varphi:[0,\infty)\to[0,\infty)$ is increasing and concave with $\varphi(0)=0$.
Table~\ref{tab:class} lists choices of $\varphi$ and parameter ranges satisfying Assumption~\ref{ass:basic}(iii).

\begin{table}[htbp]
\centering
\footnotesize
\caption{Scalar functions $\varphi$, corresponding penalties, and parameter ranges}
\label{tab:class}
\begin{tabular*}{\linewidth}{@{\extracolsep{\fill}}lllll@{}}
\toprule
$\varphi(t)$ & $p$ & $\alpha$ & $\varphi'(0^+)$ & Penalty and reference \\
\midrule
$t$ & $2$ & $0<\alpha\le1$ & $1$ & $\ell_1-\alpha\ell_2$, Ge and Li~\cite{ge2022dantzig} \\
$t$ & $p\ge1$ & $0<\alpha\le1$ & $1$ & $\ell_1-\alpha\ell_p$, Huo et al.~\cite{huo2023minimization} \\
$t$ & $2$ & $1$ & $1$ & $\ell_1-\ell_2$, Lou and Yan~\cite{LouYan2018}, Yin et al.~\cite{yin2015minimization} \\
$t^q$ & $1$ & $0<\alpha\le1$ & $+\infty$ & $\|x\|_q^q-\alpha\|x\|_1^q$, Zhou~\cite{zhou2023rip} \\
$t^q$ & $1\le p\le2$ & $0<\alpha\le1$ & $+\infty$ & $\|x\|_q^q-\alpha\|x\|_p^q$, Gu and Wan~\cite{gu2024nonconvex} \\
$t^q$ & $p\ge1$ & $0<\alpha\le1$ & $+\infty$ & $\|x\|_q^q-\alpha\|x\|_p^q$, Ge et al.~\cite{GeXieChen2024} \\
$t^q$ & $p\ge1$ & $1$ & $+\infty$ & $\|x\|_q^q-\|x\|_p^q$, Cen et al.~\cite{CenZhangWangCen2019} \\
$t^q+ct$ & $p\ge1$ & $0<\alpha\le1$ & $+\infty$ & -- \\
$t\log(1+1/t)$ & $p\ge1$ & $0<\alpha\le1$ & $+\infty$ & -- \\
$\log(1+t/b)$ & $p\ge2$ & $0<\alpha\le1$ & $1/b$ & -- \\
$t/(1+t^a)^{1/a}$ & $p\ge1+a$ & $0<\alpha\le1$ & $1$ & -- \\
\bottomrule
\end{tabular*}
\par\smallskip
\begin{minipage}{\linewidth}
\footnotesize
Here $0<q,a<1$ and $c,b>0$. For $\varphi(t)=t$, we require $(\alpha,p)\ne(1,1)$.
We extend $t\log(1+1/t)$ to the origin by continuity.
\end{minipage}
\end{table}

Following Bai et~al.~\cite{BaiHuWangYang2026}, we call a nonzero stationary point a \emph{strict saddle point} if the Hessian of $F$ restricted to the support subspace has a negative eigenvalue.
In the $\ell_1-\ell_2$ example of Lou and Yan~\cite[Example~2]{LouYan2018}, forward--backward splitting initialized on the positive diagonal converges to a strict saddle point where varying the nonzero components can lower $F$ without altering the support or signs.
Strict saddle points can occur even for a strongly convex quadratic loss (Proposition~\ref{prop:biased}).

We ask whether a single undamped soft-thresholding method for~\eqref{eq:P} can preserve exact zeros, almost surely avoid all nonzero strict saddles from every fixed initial point even without strict complementarity, and yield uniform mean escape-time bounds. How do perturbation directions affect saddle avoidance and escape times under soft thresholding?

\subsection{Related work}

Methods for difference-form nonseparable penalties typically use objective decompositions or model-specific proximal maps~\cite{ZhangGengEtAl2016FMT,ZhangHeEtAl2021FMT,yin2015minimization,lou2015computing,WenChenPong2018,LouYan2018}.
For power functions, reweighted methods solve linear systems~\cite{GeXieChen2024} or weighted $\ell_r^r$ least-squares subproblems ($r\ge1$)~\cite{CenZhangWangCen2019}. Neither yields a unified explicit soft-thresholding step.
For separable nonconvex penalties, concavity and monotonicity of $\varphi$ yield a weighted $\ell_1$ majorant~\cite{CandesWakinBoyd2008,ChenZhou2014,Lu2014}, which combines with a quadratic model of the loss to give weighted soft thresholding~\cite{WangZengJiashanWang2023Rate,SunJiangCheng2017,YuPong2019,SunPong2023}.
General reweighting frameworks handle nonseparable penalties~\cite{LuWeiLinYan2014,OchsDosovitskiyBroxPock2015} but require concavity of the multivariate outer function.
For~\eqref{eq:P}, subtracting $\alpha\varphi(\|u\|_p)$ means that concavity of $\varphi$ alone cannot ensure concavity of $h$ on $\R_+^n$.
Characterizing the concavity and monotonicity of $h$ directly from $\varphi$ to obtain a unified explicit update remains open.

The concavity of $h$, while aiding sparse recovery, can introduce negative curvature after the support and signs stabilize, even for strongly convex losses (Proposition~\ref{prop:biased}).
For $\ell_1$ regularization, the penalty is linear for fixed support and signs, so the second-order test~\cite{HuangBecker2019} uses only the loss Hessian and ignores penalty curvature in~\eqref{eq:P}.
Prior work establishes first-order stationarity of nonzero cluster points~\cite{yin2015minimization,WenChenPong2018,LouYan2018,CenZhangWangCen2019}, $\ell_1-\ell_2$ RIP recovery bounds~\cite{HuWangYang2026Consistency}, and finite active-manifold identification~\cite{WangZengJiashanWang2023Rate,Lewis2002Active,HareLewis2004,LiangFadiliPeyre2017,WangYeYang2024Active}.
Yet neither stationarity nor support stability prevents iterates from converging to a strict saddle~\cite[Example~2]{LouYan2018}, where varying the nonzero components can lower $F$ even with the support fixed.
This gap between stationarity and local optimality motivates strict saddle avoidance.

Existing nonsmooth saddle-avoidance theories~\cite{DavisDrusvyatskiy2022,BianchiHachemSchechtman2024,DavisDrusvyatskiyJiang2026} do not apply directly here.
Results for damped proximal, stochastic subgradient, and stochastic proximal gradient methods target active strict saddles, where $F$ has negative curvature along an active manifold~\cite{DavisDrusvyatskiy2022,DavisDrusvyatskiyJiang2026}. Some also require weak convexity~\cite{DavisDrusvyatskiy2022,BianchiHachemSchechtman2024}.
For~\eqref{eq:P}, even the Lipschitz penalty $\ell_1-\alpha\ell_2$ ($n\ge2$) has curvature $-\alpha/\|x\|_2$ in directions orthogonal to $x$ on $\R_{++}^n$. This curvature is unbounded below near zero, so $F$ need not be weakly convex.
Results beyond weak convexity~\cite{BianchiHachemSchechtman2024,DavisDrusvyatskiyJiang2026} still rely on active manifolds, sharpness, and regularity.
At a nonzero stationary point of~\eqref{eq:P}, strict complementarity (SC) requires strict inequalities at all zero coordinates.
A single equality allows limiting subgradient norms of $F$ to approach zero off the support subspace. Sharpness then fails, and no active manifold exists (Proposition~\ref{prop:face-sharpness}), even when $F$ has negative curvature on the support subspace.
Avoiding non-SC strict saddles of~\eqref{eq:P} without weak convexity or active manifolds thus remains unresolved.

Direct soft thresholding also complicates arguments based on random initialization and damping.
In smooth optimization, standard proofs show that points whose iterates stay near a strict saddle form a null set. When preimages of null sets are null, pulling this set back yields avoidance~\cite{LeePanageasPiliourasSimchowitzJordanRecht2019,SchaefferMcCalla2020,Josz2023,MusatBoumal2026} for almost every starting point.
For scalar soft thresholding ($\theta>0$), the preimage of $\{0\}$ is $[-\theta,\theta]$, which can create an atom at zero and invalidate this argument. Dimension-reducing projections can even send a set of positive measure to a strict saddle~\cite{NouiehedLeeRazaviyayn2018}.
Damping can restore invertibility. It makes proximal updates~\cite{DavisDrusvyatskiy2022} and Atenas's Davis--Yin shadow iteration~\cite{Atenas2026Splitting} bi-Lipschitz. Qiu et~al.~\cite{QiuMaMilzarekZhangSaddle} allow vanishing errors in their pathwise analysis but require an active manifold and an auxiliary variable with an absolutely continuous initial law and a bi-Lipschitz normal-map update~\cite{QiuJiangMilzarek2026}.
For separable penalties with SC at every stationary point, Bai et~al.~\cite{BaiHuWangYang2026} prove almost-everywhere avoidance via damped reweighted $\ell_1$ updates $x^{k+1}=(1-a)x^k+ay^k$ ($0<a<1$).
When $x_i^k\ne0$ and $y_i^k=0$, $x_i^{k+1}=(1-a)x_i^k\ne0$. Damping thus destroys the exact zero and, in~\eqref{eq:P}, can alter other weights.
Avoiding strict saddles from every fixed initial point while retaining exact zeros without damping or auxiliary variables remains an unsolved problem.

Random perturbations offer another approach.
Existing methods trigger perturbations based on the gradient norm~\cite{JinGeNetrapalliKakadeJordan2017}, the proximal step length~\cite{HuangBecker2019}, or an approximate Moreau-envelope gradient~\cite{DavisDiazDrusvyatskiy2022}. They bound escape times using negative curvature of the smooth objective or the Moreau envelope. Almost sure avoidance alone does not ensure rapid escape~\cite{DuEtAl2017Exponential}.
For undamped soft thresholding on~\eqref{eq:P}, two difficulties remain.
First, step length alone does not reveal support or sign changes. Support expansion can map a lower-dimensional stratum into a null subset of a higher-dimensional one, destroying absolute continuity. Sign reversals alter how weights enter the Jacobian.
Existing triggers neither target these transitions nor ensure absolute continuity on nonzero strata while preserving exact zeros.
Second, when SC fails in~\eqref{eq:P}, trial activations and resets can recur even after the support stabilizes. Vanishing perturbations may occur infinitely often, precluding reduction to a deterministic local analysis. Both conditional mean escape-time bounds and uniform bounds from initialization remain to be established.

Existing escape analyses overlook how soft thresholding selectively filters perturbation directions.
Prior work studies noise components along directions of negative curvature and approach directions in unthresholded iterations~\cite{DaneshmandEtAl2018,DixitEtAl2023Boundary}.
For a fixed perturbation magnitude, the direction can determine whether a trial-activated coordinate enters the next support or is pushed into the threshold interval and reset to zero.
Whether repeated perturbations alone ensure escape, and how directional laws affect mean escape times under SC as an inactive slack vanishes with the radial law fixed, remain unanswered.

\subsection{Research questions}

For~\eqref{eq:P}, soft thresholding can concentrate probability mass on lower-dimensional subspaces and suppress perturbations intended to aid escape. This raises three questions.

\textbf{(1) Proximal reweighting and random perturbations.}
How can $\varphi$'s curvature yield a unified soft-thresholding method for~\eqref{eq:P}? Which support or sign changes should trigger perturbations, and what scale preserves exact zeros and convergence? (See Sections~\ref{sec:model}--\ref{sec:convergence}.)

\textbf{(2) Saddle avoidance and escape times when strict complementarity fails.}
Even after the support of the iterates stabilizes, vanishing perturbations may occur infinitely often.
Can the iterates still almost surely avoid all nonzero strict saddle points from every fixed initial point? Can the mean escape time from a small neighborhood of a strict saddle be bounded uniformly over starting points? (See Sections~\ref{sec:saddle}, \ref{subsec:finite-boundary}, \ref{subsec:subquadratic}, and~\ref{sec:global-time}.)

\textbf{(3) The decisive role of perturbation directions.}
With the objective, initial point, and radial sampling law fixed, can the directional law alone determine whether the iterates almost surely avoid a given strict saddle?
Under SC, how does it affect the mean escape time from a fixed neighborhood as an inactive slack vanishes? (See Sections~\ref{subsec:biased} and~\ref{subsec:global-comparison}.)

\subsection{Main contributions}

Our main contributions are threefold.

\textbf{(1) A unified event-triggered randomized proximal reweighting method (ERPR).}
Decomposing $\nabla^2 h$ yields a verifiable scalar curvature condition under which $h$ is concave and coordinatewise nondecreasing on $\R_+^n$.
This concavity gives a unified weighted $\ell_1$ majorant with nonnegative weights and, for suitable step sizes, ensures that unperturbed steps preserve a joint density for the remaining nonzero entries.
ERPR uses undamped soft thresholding and perturbs its input only at initialization, at a safeguard step, and at ordinary steps with trial activation or sign reversal. At such ordinary steps, the trial step length controls the perturbation magnitude.
For every fixed initial point and all $k\ge1$, the law of $x^k$ is absolutely continuous on each nonzero stratum but may have an atom at zero (Theorem~\ref{thm:layered}). ERPR converges under mild assumptions.

\textbf{(2) Strict saddle avoidance and uniform escape-time bounds without strict complementarity.}
We characterize the existence of active manifolds at nonzero stationary points of~\eqref{eq:P} via SC (Proposition~\ref{prop:face-sharpness}) and prove saddle avoidance without assuming weak convexity or active manifolds.
For finitely many perturbations, we combine absolute continuity on strata with a nonautonomous cone estimate after the last perturbation (Theorem~\ref{thm:saddle}). For infinitely many perturbations, we establish a logarithmic upper bound on the conditional mean escape time at late events near the saddle (Theorem~\ref{thm:exit}).
Under the hypotheses of Theorem~\ref{thm:finite-boundary}, including~\eqref{eq:entropy}, ERPR almost surely avoids all nonzero strict saddles from every fixed initial point, with uniform mean escape-time bounds from initialization for small balls around such saddles (Theorem~\ref{thm:global-time}).

\textbf{(3) The decisive role of perturbation directions in saddle avoidance and escape times.}
We quantify how directional sampling and an inactive slack jointly govern the mean exit time from a truncated cone near a strict saddle (Theorem~\ref{thm:angular}).
For a fixed radial law, changing only the directional law can reduce the probability that ERPR converges to a given strict saddle from one to zero on a nonempty open set of initial points, even with a strongly convex quadratic loss, a bounded density, and infinitely many perturbations under the original law (Proposition~\ref{prop:biased}).
Even under SC, when two laws share a radial law and ensure almost sure avoidance, the mean escape time from a fixed neighborhood can diverge under one law yet remain uniformly bounded under the other as the slack vanishes (Corollaries~\ref{cor:strict-comparison} and~\ref{cor:initial-comparison}).

This work advances algorithm design and second-order analysis for difference-form sparse models and contributes more broadly to nonsmooth nonconvex optimization.
It reveals how thresholding and projection operators selectively filter perturbation directions in saddle escape.
It also provides an event-triggered, stratum-wise approach that preserves exact low-dimensional structure while achieving strict saddle avoidance and uniform escape-time bounds from every fixed initial point without weak convexity, active manifolds, or damping.

\paragraph{Notation.}
Write $S(x)=\{i:x_i\ne0\}$ and $\sgn(0)=0$. Let $\mathbf e_j$ be the $j$th standard basis vector and $E_I:\R^I\to\R^n$ the coordinate embedding. For $\varsigma\in\{\pm1\}^I$, set $O(I,\varsigma)=\{v\in\R^I:\varsigma_iv_i>0,\ i\in I\}$ and $\Sigma(\varsigma)=\Diag(\varsigma)$. The strata $\mathcal F_{I,\varsigma}=E_IO(I,\varsigma)$ of fixed support and signs (including $\{0\}$) partition $\R^n$, with $\overline{\mathcal F_{J,\varsigma'}}\subseteq\overline{\mathcal F_{I,\varsigma}}$ if and only if $J\subseteq I$ and $\varsigma'=\varsigma_J$. Norms are Euclidean unless specified. Vector inequalities are componentwise and $\eps\in\R^n_{++}$. Write $\Leb_d$ for $d$-dimensional volume and $u\circ v$ for the componentwise product of vectors. Set $\shrink(z,\theta)_i=\sgn(z_i)(|z_i|-\theta_i)_+$ and $\max\varnothing=0$ for nonnegative quantities.

\section{Properties of the penalty and optimality conditions}\label{sec:model}

We first establish the concavity and monotonicity of $h$, and then characterize stationarity, active-manifold sharpness, and local optimality for~\eqref{eq:P}.

\subsection{Properties of the penalty}\label{subsec:class}
In order to obtain some properties of the penalty and optimality conditions, we impose Assumption~\ref{ass:basic} throughout Sections~\ref{sec:model}--\ref{sec:algorithm}.
\begin{assumption}\label{ass:basic}
\leavevmode
\begin{assertions}
\item $g\in C^2(\R^n)$ is bounded below with $L$-Lipschitz $\nabla g$ ($L>0$). If $\alpha=1$ and $\nabla g(0)=0$, some $r_0>0$ satisfies $\varsigma\nabla_jg(\varsigma t\mathbf e_j)\ge0$ for all $j$, $\varsigma=\pm1$, and $t\in[0,r_0]$.
\item $\varphi$ is continuous and concave on $[0,\infty)$ with $\varphi(0)=0$, and $C^2$ with $\varphi'>0$ on $(0,\infty)$.
\item $1\le p<\infty$, $0<\alpha\le1$, and $G(t)=t^{2-p}|\varphi''(t)|$ is nonincreasing.
\item If $\alpha=1$, then $n\ge2$ and $\varphi$ is nonlinear whenever $p=1$.
\end{assertions}
\end{assumption}
Clearly, it follows from (ii) that $\ell:=\varphi'(0^+)\in(0,+\infty]$, and $\varphi$ is Lipschitz on $[0,\infty)$ if and only if $\ell<\infty$.
When $p=\alpha=1$, the nonlinearity of $\varphi$ implies $G(\bar t)>0$ for some $\bar t>0$, so the monotonicity of $G$ yields $\ell-\varphi'(\bar t)=\int_0^{\bar t}G(t)/t\,dt=+\infty$.

\begin{lemma}[Curvature decomposition]\label{lem:concave}
For $u\in\R^n_{++}$, set $N=\|u\|_p$, $r=u/N$, $a_i=r_i^{p-1}$, $R_p=\Diag(r_i^{p-2})$, and $K=R_p-aa^\top$.
\begin{assertions}
\item $\partial_i h(u)=\varphi'(u_i)-\alpha\varphi'(N)a_i\in[(1-\alpha)\varphi'(u_i),\varphi'(u_i)]$.
\item With $c_\varphi=|\varphi''|$ and $\beta=\alpha(p-1)\varphi'(N)/N$, the Hessian admits the decomposition
\begin{equation*}
 -\nabla^2 h(u)=\beta K+\Diag(c_\varphi(u_i))-\alpha c_\varphi(N)aa^\top
 \succeq\beta K\succeq0,\qquad \ker K=\operatorname{span}\{r\}.
\end{equation*}
\item $h$ is concave and coordinatewise nondecreasing on $\R^n_+$, with $h(v)\ge(1-\alpha)\sum_i\varphi(v_i)$.
\end{assertions}
\end{lemma}
\begin{proof}
(i) Since $\nabla N=a$, the chain rule gives the gradient formula. The bounds follow from $0<a_i\le1$ and $0<\varphi'(N)\le\varphi'(u_i)$.

(ii) The Hessian formula follows from $\nabla^2N=(p-1)K/N$. Setting $z_i=r_i^{p/2}$ gives $\|z\|=1$ and $K=R_p^{1/2}(\mathrm{Id}-zz^\top)R_p^{1/2}$, so $K\succeq0$ with kernel spanned by $R_p^{-1/2}z=r$. Since $G(u_i)\ge G(N)$, $c_\varphi(u_i)\ge c_\varphi(N)r_i^{p-2}$, yielding $-\nabla^2h(u)-\beta K\succeq c_\varphi(N)(R_p-\alpha aa^\top)\succeq0$.

(iii) Monotonicity and concavity follow from (i) and (ii), respectively, and extend to the boundary by continuity. For the lower bound, the monotonicity and subadditivity of $\varphi$ yield $\varphi(\|v\|_p)\le\varphi(\|v\|_1)\le\sum_i\varphi(v_i)$.
\end{proof}

\subsection{Stationarity and local optimality}\label{subsec:optimality}
Let $f(x)=h(|x|)$ and $I=S(x)$. Following Definition 8.3 in \cite{RockafellarWets1998}, $\widehat\partial$ and $\partial$  denote the regular and limiting subdifferentials. Then $\partial_i f(x)=\sgn(x_i)\partial_i h(|x|)$ for $i\in I$.  Define
\begin{equation}\label{eq:limweight}
 \uw_j(x)=\liminf_{(y,\eps)\to(x,0),\,\eps>0}\partial_j h(|y|+\eps),\quad j\notin I.
\end{equation}

We are now in the position to show some results concerned with the stationarity and local optimality for~\eqref{eq:P}. 
\begin{proposition}[Regular subdifferential of $f$]\label{prop:subdiff}
\leavevmode
\begin{assertions}
\item For $x\ne0$, we have $\widehat\partial f(x)=\{v:v_i=\partial_i f(x)\ (i\in I),\ |v_j|\le\uw_j(x)\ (j\notin I)\}$, where
\begin{equation*}
 \uw_j(x)=\lim_{\substack{(y,\eps)\to(x,0)\\\eps>0}}\partial_j h(|y|+\eps)
 =\ell-\alpha\mathbf1_{\{p=1\}}\varphi'(\|x\|_1)>0,\quad j\notin I.
\end{equation*}
\item For $j=1,\ldots,n$, we have
\begin{equation*}
 \uw_j(0)=\uw(0):=\begin{cases}(1-\alpha)\ell,&\alpha<1,\\0,&\alpha=1,\end{cases}
 \qquad \widehat\partial f(0)=\{v:\|v\|_\infty\le\uw(0)\}.
\end{equation*}
\end{assertions}
\end{proposition}
\begin{proof}
(i) Set $c=\alpha\mathbf1_{\{p=1\}}\varphi'(\|x\|_1)$. For $j\notin I$, Lemma~\ref{lem:concave}(i) gives $\partial_j h(u)\to\ell-c>0$ as $u\to|x|$ through $\R^n_{++}$, since $p=\alpha=1$ implies $\ell=\infty$. As $(y,z)\to(x_I,0)$, adding the coordinates $z$ indexed by $I^c$ increases $\|y\|_p$ by $\|z\|_1$ for $p=1$ and by $O(\|z\|^p)$ otherwise. Thus
$f(E_Iy+E_{I^c}z)-f(E_Iy) =\sum_{j\notin I}\bigl[\varphi(|z_j|)-c|z_j|\bigr]+o(\|z\|)$.
Testing along $\pm\mathbf e_i$ yields the stated conditions on $v$. Conversely, they imply $\liminf_{t\to0}[\varphi(|t|)-c|t|-v_jt]/|t|\ge0$ for $j\notin I$ since $\varphi(s)/s\to\ell$ as $s\downarrow0$; together with the expansion and differentiability on the active stratum, this proves sufficiency.

(ii) Lemma~\ref{lem:concave}(i) gives $\uw_j(0)\ge\uw(0)$ in \eqref{eq:limweight}, with the reverse inequality obtained by approaching $s\mathbf e_j$ from $\R^n_{++}$ and then letting $s\downarrow0$. By Lemma~\ref{lem:concave}(iii) and subadditivity, $f(d)\ge(1-\alpha)\varphi(\|d\|_1)$ with equality on the coordinate axes. Hence
$\min_{\|d\|_1=t}[f(d)-\langle v,d\rangle]/t={(1-\alpha)\varphi(t)/t}-\|v\|_\infty\to \uw(0)-\|v\|_\infty$.
The limit is nonnegative if and only if $v\in\widehat\partial f(0)$.
\end{proof}

By Proposition~\ref{prop:subdiff}, the stationarity condition $0\in\widehat\partial F(x)$ is equivalent to
\begin{alignat}{2}
 \nabla_i g(x)+\lambda\partial_i f(x)&=0 &&\qquad(i\in I),\tag{S1}\label{eq:S1}\\
 |\nabla_jg(x)|&\le\lambda\uw_j(x) &&\qquad(j\notin I).\tag{S2}\label{eq:S2}
\end{alignat}
SC denotes strict inequality in~\eqref{eq:S2}; for $\ell=\infty$, it holds automatically except at $x=0$ with $\alpha=1$. When $\alpha=1$, SC fails at $0$, which is stationary if and only if $\nabla g(0)=0$.

\begin{proposition}[Strict complementarity and sharpness]\label{prop:face-sharpness}
Let $x^*\ne0$ be stationary, $I=S(x^*)$, and $M_I=\{x:x_{I^c}=0\}$. For $M\ni x^*$, set $\sigma_{\rm sh}(M)=\liminf_{x\to x^*,\,x\notin M}\dist(0,\partial F(x))$.
\begin{assertions}
\item With the convention $\min\varnothing=+\infty$, we have
\begin{equation}\label{eq:face-margin}
 \sigma_{\rm sh}(M_I)=\min_{j\notin I}\{\lambda\uw_j(x^*)-|\nabla_jg(x^*)|\}.
\end{equation}
Thus $\sigma_{\rm sh}(M_I)>0$ if and only if SC holds.
\item If SC fails, $\sigma_{\rm sh}(M)=0$ for every embedded $C^1$ manifold $M$ without boundary through $x^*$ such that $F|_M$ is $C^1$ near $x^*$.
\end{assertions}
\end{proposition}
\begin{proof}
(i) As $y\to x$ with $y_j\ne0=x_j$ and $x\ne0$, $|\partial_j f(y)|\to\uw_j(x)$. Hence Proposition~\ref{prop:subdiff} shows that the graph of $\widehat\partial f$ is locally closed away from zero, so $\partial f=\widehat\partial f$ there. Fix $\varnothing\ne J\subseteq I^c$ and signs $s_j$ on $J$. As $x\to x^*$ with $S(x)=I\cup J$ and $\sgn(x_J)=s$, the contribution of the coordinates in $J^c$ to $\dist^2(0,\partial F(x))$ tends to zero by \eqref{eq:S1}--\eqref{eq:S2}. Thus
$
 \dist^2(0,\partial F(x))\to
 \sum_{j\in J}\bigl(\lambda\uw_j(x^*)+s_j\nabla_jg(x^*)\bigr)^2.
$
Minimizing over $J$ and $s$ yields \eqref{eq:face-margin} by \eqref{eq:S2}. If $I^c\ne\varnothing$, choose a minimizing index $j$ and $s_j\in\{-1,1\}$ with $s_j\nabla_jg(x^*)=-|\nabla_jg(x^*)|$. The residual tends to this minimum along $x^*+td$ with $d=s_j\mathbf e_j$ and $t\downarrow0$.

(ii) If SC fails, then $\ell<+\infty$ and $\dist(0,\partial F(x^*+td))\to0$. Thus $\sigma_{\rm sh}(M)>0$ forces $x^*+td\in M$ for small $t>0$. Since $d\in T_M(x^*)$, take a $C^1$ curve $\xi:(-\delta,\delta)\to M$ with $\xi(t)=x^*+td+o(|t|)$. Local Lipschitz continuity of $F$ and the expansion in the proof of Proposition~\ref{prop:subdiff}(i) give $(F\circ\xi)'_+(0)=0$ and $(F\circ\xi)'_-(0)=-2\lambda\uw_j(x^*)<0$, contradicting $F|_M\in C^1$.
\end{proof}

Let $x^*\ne0$ be stationary, $I=S(x^*)$, $v^*=x_I^*$, and $\varsigma=\sgn(v^*)$. Define $\Phi(v)=F(E_Iv)$ on $O(I,\varsigma)$. Let $h_I(u)=h(E_Iu)$ for $u\in\R_+^I$ and set $H_{{\rm pen},I}^*=\nabla^2 h_I(|v^*|)$. Lemma~\ref{lem:concave} gives
\begin{equation}\label{eq:H}
 H_*=\nabla^2\Phi(v^*)=\nabla^2_{II}g(x^*)+\lambda \Sigma(\varsigma)H_{{\rm pen},I}^*\Sigma(\varsigma)
 \preceq L\mathrm{Id}.
\end{equation}
We call $x^*$ a \emph{strict saddle point} if $\lambda_{\min}(H_*)<0$ (cf.~\cite[Definition~2.6]{BaiHuWangYang2026}).

We define active manifolds via the limiting subdifferential: a $C^2$ manifold $M$ through $x^*$ is \emph{active} if $F|_M$ is $C^2$ near $x^*$ and $\sigma_{\rm sh}(M)>0$, and $x^*$ is an \emph{active strict saddle} if $F$ has negative curvature along such a manifold at $x^*$ (cf.~\cite{DavisDrusvyatskiy2022,DavisDrusvyatskiyJiang2026}).

Under SC, $M_I$ is active by Proposition~\ref{prop:face-sharpness}(i). Any active manifold $M$ locally contains $M_I$, since $\dist(0,\partial F(x))\to0$ as $x\to x^*$ in $M_I$ by Proposition~\ref{prop:subdiff}(i) and~\eqref{eq:S1}--\eqref{eq:S2}.
Moreover, SC implies that $\widehat\partial F(x^*)$ contains a neighborhood of zero in $M_I^\perp$. Since $F|_M$ is differentiable and $0\in\widehat\partial F(x^*)$, all regular subgradients at $x^*$ are orthogonal to $T_M(x^*)$.
Thus $T_M(x^*)\subseteq M_I$, so the two manifolds have the same dimension and coincide locally.
By~\eqref{eq:H}, the two saddle criteria agree under SC.
When SC fails, Proposition~\ref{prop:face-sharpness}(ii) rules out any active manifold, even though $F|_{M_I}$ remains $C^2$ near $x^*$ and $H_*$ may still have a negative eigenvalue.

\begin{proposition}[Local optimality conditions]\label{thm:second-order}
\leavevmode
\begin{assertions}
\item Every nonzero local minimizer $x^*$ is stationary and satisfies $H_*\succeq0$.
\item A nonzero stationary point $x^*$ satisfying SC and $H_*\succ0$ is a strict local minimizer.
\item Suppose the origin is stationary.
\begin{assertions}
\item Under SC, the origin is a strict local minimizer.
\item If $\alpha=1$, the origin is a local minimizer (global if $g$ is convex).
\end{assertions}
\end{assertions}
\end{proposition}
\begin{proof}
(i) Local minimality implies stationarity, and the second-order necessary condition on the active stratum yields $H_*\succeq0$.

(ii) By \eqref{eq:S1} and $H_*\succ0$, Taylor's formula gives $F(E_Ix_I)-F(x^*)\ge c_\parallel\|x_I-v^*\|^2$ locally. SC and the expansion in the proof of Proposition~\ref{prop:subdiff}(i) yield $F(x)-F(E_Ix_I)\ge c_\perp\|x_{I^c}\|_1$ with $c_\parallel,c_\perp>0$.

(iii)(a) For $v=-\nabla g(0)/\lambda$, SC implies that the limit in the proof of Proposition~\ref{prop:subdiff}(ii) is positive, yielding strict local minimality.

(iii)(b) Here $\alpha=1$ and $\nabla g(0)=0$. Choose $r>0$ with $c:=[2\varphi(r)-\varphi(2^{1/p}r)]/r>0$. Concavity and strict monotonicity yield this inequality for every $r>0$ when $p>1$; for $p=1$, it follows from concavity and nonlinearity.

Let $|x_j|$ and $|x_k|$ be the two largest entries of $|x|$ with $j\ne k$ and $|x_j|\ge |x_k|$. Set $y=x_j\mathbf e_j$ and $t=|x_k|$. For $t\le r$, the monotonicity and concavity of $h$ yield $f(x)\ge h(t(\mathbf e_j+\mathbf e_k))=2\varphi(t)-\varphi(2^{1/p}t)\ge ct$. For $|x_j|\le r_0$, $g(y)\ge g(0)$ by Assumption~\ref{ass:basic}(i). Since $\|\nabla g(z)\|\le L\|x\|$ on $[y,x]$, we have $F(x)-F(0)\ge\lambda ct-L\|x\|\,\|x-y\| \ge(\lambda c-L\sqrt{n-1}\|x\|)t\ge0$ for all sufficiently small $x$. If $g$ is convex, then $g(x)\ge g(0)$ and $f(x)\ge0$ for all $x$.
\end{proof}

\section{Event-triggered randomized proximal reweighting}\label{sec:algorithm}

For $\eps>0$, set $F_\eps(x)=g(x)+\lambda h(|x|+\eps)$ and $w(x,\eps)=\nabla h(|x|+\eps)$. With $u=|x|+\eps$,
\begin{equation}\label{eq:weightformula}
 w_i(x,\eps)=\varphi'(u_i)-\alpha\varphi'(\|u\|_p)(u_i/\|u\|_p)^{p-1}.
\end{equation}
Fix $0<\tau<1/L$. Linearizing $h$ at $|x|+\eps$ and majorizing $g$ by a quadratic yields
\begin{equation}\label{eq:surrogate}
 \mathcal M_\eps(y;x)=F_\eps(x)+\langle\nabla g(x),y-x\rangle+
 \frac{\|y-x\|^2}{2\tau}+\lambda\langle w(x,\eps),|y|-|x|\rangle.
\end{equation}
\begin{lemma}\label{lem:weights}
Let $\eps\in\R^n_{++}$ with $N=\|\eps\|_p$, and fix $\bar t>0$.
\begin{assertions}
\item $F\le F_\eps\le F_\delta$ whenever $\eps\le\delta$, and $F_\eps\to F$ uniformly on bounded sets as $\eps\to0$.
\item $\mathcal M_\eps(\cdot;x)\ge F_\eps$ with equality at $x$. For $e\in\R^n$, the unique minimizer of $\mathcal M_\eps(y;x)-\langle e,y\rangle$ is $\shrink(x-\tau\nabla g(x)+\tau e,\tau\lambda w(x,\eps))$.
\item If $x_j=0$, then
\begin{equation*}
 w_j(x,\eps)\ge w_j(0,\eps)\ge
 \begin{cases}
 [1-(\eps_j/N)^{p-1}]\varphi'(\eps_j), & p>1,\\
 G(\bar t)\log(N/\eps_j), & p=1,\ N\le \bar t.
 \end{cases}
\end{equation*}
\end{assertions}
\end{lemma}
\begin{proof}
(i) This follows from Lemma~\ref{lem:concave}(iii) and the uniform continuity of $h$ on compact sets.

(ii) By concavity of $h$ and the descent lemma, $\mathcal M_\eps(y;x)-F_\eps(y)\ge\tfrac12(\tau^{-1}-L)\|y-x\|^2$, with equality at $x$. Up to a constant, completing the square yields $\|y-z\|^2/(2\tau)+\lambda\langle w(x,\eps),|y|\rangle$, where $z=x-\tau\nabla g(x)+\tau e$. Since $w(x,\eps)\ge0$, the claim follows.

(iii) Since $s^{1-p}\varphi'(s)$ is nonincreasing, \eqref{eq:weightformula} gives $w_j(x,\eps)\ge w_j(0,\eps)$ when $x_j=0$. For $p>1$, the second inequality follows from $\alpha\varphi'(N)\le\varphi'(\eps_j)$. For $p=1$ and $N\le \bar t$, we have $w_j(0,\eps)\ge\varphi'(\eps_j)-\varphi'(N)=\int_{\eps_j}^N G(s)/s\,ds\ge G(\bar t)\log(N/\eps_j)$.
\end{proof}
Fix $\mu\in(0,1)$, $\hat\eps\in\R^n_{++}$, and $\sigma,R>0$. Set $t_k=\mu^k$ and $\eps^k=t_k\hat\eps$, and let $\xi_k\stackrel{\mathrm{i.i.d.}}{\sim}\nu$, where $\nu\ll\Leb_n$ and $\operatorname{supp}\nu\subseteq\overline B(0,R)$. Write $\xi_{k,j}=(\xi_k)_j$. Since thresholding may fix a nonstationary origin, set $\theta_{\rm orig}=\lambda\uw(0)$ and $a_{\rm g}=\|\nabla g(0)\|_\infty-\theta_{\rm orig}$. If $a_{\rm g}\le0$, set $k_{\rm g}=+\infty$; otherwise, the safeguard is enabled: choose $j\in\arg\max_i|\nabla_i g(0)|$ and define
\begin{equation}\label{eq:guard}
  x_{\rm esc}:=-(a_{\rm g}/L)\sgn(\nabla_jg(0))\mathbf e_j,\quad \Delta_{\rm g}:=a_{\rm g}^2/(2L),\quad \rho_{\rm g}:=\Delta_{\rm g}/(8\|\nabla g(0)\|).
\end{equation}
Then set $k_{\rm g}:=\inf\{k\ge0:\|x^k\|\le\rho_{\rm g},\ F_{\eps^k}(x_{\rm esc})\le F(0)-3\Delta_{\rm g}/4\}$, with~\mbox{$\inf\varnothing=+\infty$}.
Let $\bar x^k=x_{\rm esc}$ at the \emph{safeguard step} $k=k_{\rm g}<\infty$, and $\bar x^k=x^k$ otherwise.

A step $k\ge1$ with $k\ne k_{\rm g}$ is called ordinary. An \emph{event} occurs at an ordinary step if $S(y^k)\not\subseteq S(x^k)$ (a \emph{trial activation}) or $x_i^ky_i^k<0$ for some $i$ (a sign reversal). Algorithm~\ref{alg:erpr} randomizes at $k=0$, the safeguard step, and events. All other steps are unperturbed ($a_k=0$).

\begin{algorithm2e}[!htbp]
\caption{Event-triggered randomized proximal reweighting (ERPR)}\label{alg:erpr}
\KwIn{$x^0\in\R^n$; $\tau\in(0,1/L)$, $\mu\in(0,1)$, $\hat\eps\in\R^n_{++}$, $\sigma>0$; $\nu$ and $R$; tolerances for \eqref{eq:stop}.}
\KwOut{the iterate satisfying the stopping criterion.}
\emph{Preprocessing:} compute $\theta_{\rm orig}$ and $\nabla g(0)$; if the safeguard is enabled, compute \eqref{eq:guard} and $g(x_{\rm esc})$\;
\For{$k=0,1,2,\dots$}{
  $t_k:=\mu^k$,\quad $\eps^k:=t_k\hat\eps$\;
  \emph{Safeguard:} $\bar x^k:=x_{\rm esc}$ if $k=k_{\rm g}$, and $\bar x^k:=x^k$ otherwise\;
  $w^k:=w(\bar x^k,\eps^k)$,\quad $z^k:=\bar x^k-\tau\nabla g(\bar x^k)$,\quad $y^k:=\shrink(z^k,\tau\lambda w^k)$\;
  \uIf{$k=k_{\rm g}$}{$a_k:=\min\{\sigma,\,R^{-1}\sqrt{\Delta_{\rm g}/(4\tau)}\}$\;}
  \uElseIf{$k=0$}{$a_k:=\sigma$\;}
  \uElseIf{$S(y^k)\not\subseteq S(x^k)$ or $x^k_iy^k_i<0$ for some $i$}{$a_k:=\min\{\sigma,\ \|y^k-x^k\|/(4\tau R)\}$\;}
  \lElse{$a_k:=0$}
  \leIf{$a_k=0$}{$x^{k+1}:=y^k$}{$x^{k+1}:=\shrink(z^k+\tau a_k\xi_k,\ \tau\lambda w^k)$}
  \lIf{$k\ge1$ and the stopping test \eqref{eq:stop} holds}{\KwRet{$x^{k+1}$}}
}
\end{algorithm2e}

Write $e_k=a_k\xi_k$, $d_k=x^{k+1}-x^k$, and $D_k=\|y^k-x^k\|$. The event indicator is determined before sampling $\xi_k$. At ordinary steps, $\tau\|e_k\|\le D_k/4$, so $3D_k/4\le\|d_k\|\le5D_k/4$. For $r_\infty(x)=\dist_\infty(0,\widehat\partial F(x))$, set $r_\infty(0)=(\|\nabla g(0)\|_\infty-\theta_{\rm orig})_+$. For $x\ne0$ with $I=S(x)$, Proposition~\ref{prop:subdiff} gives
\begin{equation}\label{eq:residual}
 r_\infty(x)=\max\left\{\max_{i\in I}|\nabla_i g(x)+\lambda\partial_i f(x)|,\ \max_{j\notin I}(|\nabla_jg(x)|-\lambda\uw_j(x))_+\right\}.
\end{equation}
Given tolerances $\mathrm{tol}_d,\mathrm{tol}_r>0$, the stopping criterion is
\begin{equation}\label{eq:stop}
  \|d_k\|\le\mathrm{tol}_d\max\{1,\|x^{k+1}\|\}\qquad\text{and}\qquad r_\infty(x^{k+1})\le\mathrm{tol}_r.
\end{equation}
Each proximal update requires one gradient evaluation and $O(n)$ additional arithmetic operations. The gradient in \eqref{eq:stop} can be reused if the next step is ordinary.

\section{Convergence of ERPR}\label{sec:convergence}
In Sections~\ref{sec:convergence}--\ref{sec:global-time}, we impose Assumption~\ref{ass:basic} and run Algorithm~\ref{alg:erpr} indefinitely without the stopping test \eqref{eq:stop}. In this section, the perturbation vectors are arbitrary subject to $\|\xi_k\|\le R$. Let $\mathcal X_{\rm acc}$ denote the cluster set of $\{x^k\}$ and set $P_k=F_{\eps^k}(x^k)$.

\subsection{Descent and support identification}\label{subsec:descent}

To obtain the descent and support identification of Algorithm~\ref{alg:erpr}, we need the following assumption.
\begin{assumption}\label{ass:level}
The set $\{x:F(x)\le C_0\}$ is bounded, where $C_0=P_0+\tau\sigma^2R^2/2$.
\end{assumption}
If $\alpha<1$ and $\varphi$ is unbounded, Lemma~\ref{lem:concave}(iii) ensures that $F$ is level-bounded. Now suppose $\alpha=1$ and $\varphi(t)=t^q$ with $0<q\le1$ and $q<p$. On any unbounded sublevel set, a sequence $\{z^m\}$ with $\|z^m\|\to\infty$ satisfies $h(|z^m|/\|z^m\|)\to0$ by homogeneity and the lower bound on $g$; since the coordinate vectors are the only zeros of $h$ on the unit sphere in $\R_+^n$, a subsequence satisfies $z^m/\|z^m\|\to\pm\mathbf e_j$ for some $j$. Hence, $F$ is level-bounded whenever $g(z^m)\to\infty$ along every such sequence. For $g(x)=\sum_i\ell_i(a_i^\top x-b_i)$ with nonnegative coercive losses, this holds if and only if $A=(a_i^\top)_i$ has no zero column: if the $j$th column is nonzero, then $|a_i^\top z^m-b_i|\to\infty$ for some $i$, whereas $A\mathbf e_j=0$ yields $F(t\mathbf e_j)=g(0)$.

Write $\bar d_k=x^{k+1}-\bar x^k$, $c_{\rm dec}=1/\tau-L/2$, and $G_k(x)=g(x)+\lambda\langle w^k,|x|\rangle$.

\begin{proposition}[Descent and stationarity]\label{prop:onestep}
\leavevmode
\begin{assertions}
\item For every $k\ge0$, $\|x^{k+1}-y^k\|\le\tau\|e_k\|$ and
\begin{subequations}
\begin{align}
 G_k(x^{k+1})-G_k(\bar x^k)&\le-c_{\rm dec}\|\bar d_k\|^2+\langle e_k,\bar d_k\rangle,\label{eq:fixedweight}\\
 P_{k+1}-F_{\eps^k}(\bar x^k)&\le G_k(x^{k+1})-G_k(\bar x^k)\le\tfrac\tau2\|e_k\|^2.\label{eq:onestep}
\end{align}
\end{subequations}
At every ordinary step, $\tau\|e_k\|\le D_k/4\le\|d_k\|/3$ and $P_k-P_{k+1}\ge c_d\|d_k\|^2$, where $c_d=2/(3\tau)-L/2>1/(6\tau)$.
\item If the safeguard is enabled, then $0\notin\mathcal X_{\rm acc}$ and $P_l\le F(0)-5\Delta_{\rm g}/8$ for $l>k_{\rm g}$.
\item For $k\ge1$, $F(x^k)\le P_k\le C_0$ and $P_{k+1}\le P_k$. Also, $\sum_k\|d_k\|^2<\infty$ and \mbox{$d_k,e_k,D_k\to0$}.
\item Under Assumption~\ref{ass:level}, $\{x^k\}$ is bounded and $\mathcal X_{\rm acc}$ is nonempty, compact, and connected. Each cluster point $x^*$ is stationary with $F(x^*)=\lim_k P_k$.
\end{assertions}
\end{proposition}
\begin{proof}
(i) The first bound follows from the nonexpansiveness of $\shrink$. First-order optimality gives $\nabla g(\bar x^k)+\lambda w^k\circ\zeta^k=e_k-\bar d_k/\tau$ for some $\zeta^k\in\partial\|\cdot\|_1(x^{k+1})$; pairing with $\bar d_k$ and using convexity of the weighted $\ell_1$ term and the descent lemma yield \eqref{eq:fixedweight}. Combining monotonicity and concavity of $h$ with $\eps^{k+1}\le\eps^k$ and Young's inequality ($c_{\rm dec}>1/(2\tau)$) establishes \eqref{eq:onestep}. At ordinary steps, $\bar d_k=d_k$ and $\tau\|e_k\|\le D_k/4\le\|d_k\|/3$ by definition of $a_k$, whence $c_d=c_{\rm dec}-1/(3\tau)$.

(ii) Since $\varphi$ is concave, $\lambda f(x_{\rm esc})\le\theta_{\rm orig}a_{\rm g}/L$, so $F(x_{\rm esc})-F(0)\le-a_{\rm g}^2/L+a_{\rm g}^2/(2L)=-\Delta_{\rm g}$. On $\overline B(0,\rho_{\rm g})$, \eqref{eq:guard} yields $F_\eps(x)-F(0)\ge-\|\nabla g(0)\|\rho_{\rm g}-L\rho_{\rm g}^2/2>-\Delta_{\rm g}/4$. Because $F_{\eps^k}(x_{\rm esc})\to F(x_{\rm esc})$, infinitely many visits to this ball would force $k_{\rm g}<\infty$; yet when $k_{\rm g}<\infty$, \eqref{eq:onestep} gives $P_{k_{\rm g}+1}\le F(0)-3\Delta_{\rm g}/4+\Delta_{\rm g}/8=F(0)-5\Delta_{\rm g}/8$, ruling out all subsequent visits by (i).

(iii) By \eqref{eq:onestep} and (ii), $P_1\le C_0$ and $P_k$ drops strictly if the safeguard step occurs. Since $P_k\ge F(x^k)\ge\inf g$, telescoping (i) yields $\sum_{k\ge1,\,k\ne k_{\rm g}}\|d_k\|^2\le6\tau(C_0-\inf g)$, and the ordinary-step bounds in (i) imply $d_k,e_k,D_k\to0$.

(iv) By (iii) and Assumption~\ref{ass:level}, $\{x^k\}$ is bounded. Since $d_k\to0$, $\mathcal X_{\rm acc}$ is nonempty, compact, and connected \cite[Lemma~5]{BolteSabachTeboulle2014}. Lemma~\ref{lem:weights}(i) gives $P_k-F(x^k)\to0$, so $F|_{\mathcal X_{\rm acc}}=\lim_k P_k$.

Suppose a subsequence satisfies $x^{k_j}\to x^*\ne0$. Then $x^{k_j+1}\to x^*$ and $\lambda w^{k_j}\circ\zeta^{k_j}\to-\nabla g(x^*)$. Since $\zeta_i^{k_j}=\sgn(x_i^*)$ eventually on $S(x^*)$ and $|\zeta_i^{k_j}|\le1$ elsewhere, Proposition~\ref{prop:subdiff}(i) yields \eqref{eq:S1}--\eqref{eq:S2}. If $0\in\mathcal X_{\rm acc}$, then (ii) gives $a_{\rm g}\le0$, proving stationarity.
\end{proof}

For $\eps>0$, write $T_\eps(x,e)=\shrink(x-\tau\nabla g(x)+\tau e,\tau\lambda w(x,\eps))$.

\begin{proposition}[Local support identification]\label{lem:local-id}
\leavevmode
\begin{assertions}
\item Let $x^*$ be a stationary point satisfying SC. As $(x,\eps,e)\to(x^*,0,0)$, we have $T_\eps(x,e)\to x^*$ and, eventually, $\sgn(T_\eps(x,e))=\sgn(x^*)$.
\item Suppose $\alpha=1$ and $\nabla g(0)=0$. There exist $r>0$ and $K_{\rm id}\ge1$ such that if $k\ge K_{\rm id}$ and $\|x^k\|\le r$, every step $l>k$ is unperturbed. Moreover, $x^l=\varsigma |x_j^l|\mathbf e_j$ for fixed $j$ and $\varsigma=\pm1$, with $|x_j^l|\ge |x_j^{l+1}|\ge0$ and $\sum_{l>k}\|d_l\|\le\|x^{k+1}\|$.
\end{assertions}
\end{proposition}
\begin{proof}
(i) Write $z=x-\tau\nabla g(x)+\tau e$. For $i\in S(x^*)$, \eqref{eq:S1} yields $\sgn(x_i^*)z_i-\tau\lambda w_i(x,\eps)\to |x_i^*|>0$, whereas for $i\notin S(x^*)$, SC implies $\lim|z_i|=\tau|\nabla_i g(x^*)|<\tau\lambda\uw_i(x^*)$. By \eqref{eq:limweight}, $|z_i|<\tau\lambda w_i(x,\eps)$ eventually, and both claims follow from the definition of soft thresholding.

(ii) Set $u=|x|+\eps^l$. If $x_i=0$ or $u_i$ is not the unique largest component of $u$, then $u_i/\|u\|_p\le\max\{2^{-1/p},\|\hat\eps\|_\infty/\|\hat\eps\|_p\}<1$. Thus Lemma~\ref{lem:weights}(iii) gives $w_i(x,\eps^l)=w_i(0,u)\ge c>0$ uniformly for small $u$, using $G(\bar t)>0$ for some $\bar t$ when $p=1$. Choose $r>0$ small and $K_{\rm id}$ large so that this holds for $\|x\|\le3r$ and $l\ge K_{\rm id}$, with $3r<\min\{r_0,\tau\lambda c\}$.

Because $\nabla g(0)=0$, the safeguard is disabled. For $k\ge K_{\rm id}$ with $\|x^k\|\le r$, we have $\|y^k\|\le\|z^k\|<2r$, so $\|z^k+\tau e_k\|\le\|z^k\|+D_k/4<3r$. Hence only a coordinate achieving the unique maximum of $u$ can survive thresholding. Along the coordinate ray $x^l=\varsigma |x_j^l|\mathbf e_j$ with $|x_j^l|<3r$, the other coordinates remain zero since $L|x_j^l|<\lambda c$. By Assumption~\ref{ass:basic}(i), $0\le\varsigma\nabla_jg(x^l)\le L|x_j^l|$, so soft thresholding yields $0\le |x_j^{l+1}|\le |x_j^l|$ without triggering an event. Induction and telescoping prove (ii).
\end{proof}

\subsection{Finite length and convergence}\label{subsec:length}
To show the finite length and convergence of Algorithm~\ref{alg:erpr}, we need the following assumption.
\begin{assumption}\label{ass:def}
The functions $g:\R^n\to\R$, $\varphi:[0,\infty)\to[0,\infty)$, and $t\mapsto t^p$ ($t>0$) are definable in a common o-minimal structure.
\end{assumption}

\begin{theorem}[Infinite slope of $\varphi$ at the origin]\label{thm:nonlip-length}
Suppose Assumption~\ref{ass:level} holds and $\ell=+\infty$. Then only finitely many steps are randomized.
\begin{assertions}
\item If $0\notin\mathcal X_{\rm acc}$, all cluster points share a common sign pattern that the iterates eventually identify. Moreover, the nonzero iterate entries are bounded away from zero in magnitude.

If $0\in\mathcal X_{\rm acc}$, then $x^k=0$ eventually for $\alpha<1$, whereas for $\alpha=1$ the iterates converge to zero along a single coordinate ray.
\item If Assumption~\ref{ass:def} also holds, then $\sum_k\|d_k\|<\infty$ and $x^k\to x^*$ for a stationary point $x^*$. If $x^*=0$, it is a strict local minimizer for $\alpha<1$ and a local minimizer for $\alpha=1$ (and global if $g$ is convex).
\end{assertions}
\end{theorem}
\begin{proof}
(i) If $0\notin\mathcal X_{\rm acc}$, every $z\in\mathcal X_{\rm acc}$ satisfies SC. Along any subsequence $x^{k_j}\to z$, we also have $x^{k_j-1}\to z$ and $e_k\to0$ by Proposition~\ref{prop:onestep}. Applying Proposition~\ref{lem:local-id}(i) at $k_j-1$ and $k_j$ gives $\sgn(x^{k_j})=\sgn(y^{k_j})=\sgn(x^{k_j+1})=\sgn(z)$ eventually. Compactness thus rules out both infinitely many sign-pattern changes and nonzero entries tending to zero.

If $0\in\mathcal X_{\rm acc}$ and $\alpha<1$, SC and Proposition~\ref{lem:local-id}(i) give $y^k=x^{k+1}=0$ whenever $k$ is large and $x^k$ is near zero. If $\alpha=1$, stationarity yields $\nabla g(0)=0$, so Proposition~\ref{lem:local-id}(ii) implies that the iterates eventually remain on a single coordinate ray and decay in norm to zero. Thus only finitely many steps are randomized.

(ii) If $0\in\mathcal X_{\rm acc}$, the claim follows from (i) and Proposition~\ref{thm:second-order}(iii), using Proposition~\ref{lem:local-id}(ii) for finite length when $\alpha=1$. Otherwise, let $I,\varsigma$ be the eventual support and signs, $v^k=x_I^k$, and $\Phi(v)=F(E_Iv)$. For all large $k$, the update reduces to
\begin{equation}\label{eq:perturbed-gradient}
 v^{k+1}=v^k-\tau\nabla\Phi(v^k)-\tau\lambda \Sigma(\varsigma)\delta_k,\qquad
 \delta_k=w_I(x^k,\eps^k)-\nabla h_I(|v^k|).
\end{equation}
By (i), the active-coordinate magnitudes and the $p$-norm in \eqref{eq:weightformula} remain in a compact subset of $(0,\infty)$, so $\|\delta_k\|\le C\mu^k$. Set $V(v,t)=\Phi(v)+\eta t^2$ and $Z_k=(v^k,t_k)$, and choose $\eta(1-\mu^2)>\lambda^2C^2/c_{\rm dec}$. Applying \eqref{eq:fixedweight} and Young's inequality to absorb $\lambda C\mu^k\|d_k\|$ yields $V(Z_k)-V(Z_{k+1})\ge c\|Z_{k+1}-Z_k\|^2$ for some $c>0$. By \eqref{eq:perturbed-gradient} and the local Lipschitz continuity of $\nabla\Phi$, we have $\|\nabla V(Z_{k+1})\|=O(\|Z_{k+1}-Z_k\|)$. The definable function $V$ is $C^1$ near, and constant on, the compact cluster set of $\{Z_k\}$ by Proposition~\ref{prop:onestep}. The uniform Kurdyka--\L{}ojasiewicz inequality \cite[Lemma~6]{BolteSabachTeboulle2014} and the argument of \cite{AttouchBolteSvaiter2013} yield $\sum_k\|Z_{k+1}-Z_k\|<\infty$. Hence $\sum_k\|d_k\|<\infty$, and the limit is stationary by Proposition~\ref{prop:onestep}.
\end{proof}

When $\varphi$ is Lipschitz, our uniform path-length bound relies on the closed convex function
\begin{equation}\label{eq:Theta}
 \Theta(v)=\sup_{u\ge0}\{h(u)-\langle v,u\rangle\}.
\end{equation}
For $u>0$ and $v=\nabla h(u)$, the concavity of $h$ gives
\begin{equation}\label{eq:Theta-tangent}
 \Theta(v)=h(u)-\langle v,u\rangle,\qquad -u\in\partial\Theta(v).
\end{equation}

\begin{theorem}[Finite slope of $\varphi$ at the origin]\label{thm:lip-length}
Suppose Assumptions~\ref{ass:level} and~\ref{ass:def} hold and $\ell<+\infty$. Then ERPR converges to a stationary point. For fixed parameters and initial point, the path length satisfies the uniform bound
\begin{equation}\label{eq:uniform-length}
 \sup_{\|\xi_k\|\le R\ \forall k}\ \sum_{k\ge0}\|d_k\|\le\Lambda<\infty.
\end{equation}
\end{theorem}
\begin{proof}
Let $\mathcal V(x,v,\omega)=g(x)+\lambda[\langle v,|x|+\omega^2\hat\eps\rangle+\Theta(v)]+\omega^2$ and $\mathcal V_k=\mathcal V(x^k,w^{k-1},\sqrt{t_k})$ for $k\ge1$. At ordinary steps, \eqref{eq:Theta-tangent} gives $\mathcal V_k\ge\mathcal V(x^k,w^k,\sqrt{t_k})$. By \eqref{eq:fixedweight}, Proposition~\ref{prop:onestep}(i), and $w^k\ge0$, we obtain $\mathcal V_k-\mathcal V_{k+1}\ge c_d\|d_k\|^2+t_k-t_{k+1}\ge c s_{k+1}^2$, where $c=\min\{1,c_d\}$ and $s_{k+1}^2=\|d_k\|^2+(\sqrt{t_k}-\sqrt{t_{k+1}})^2$.

For $Z=(x,v,\omega)$, $u,v\ge0$, $\Theta(v)=h(u)-\langle v,u\rangle$, and $\zeta\in\partial\|\cdot\|_1(x)$, we have $r_{\mathcal V}=(\nabla g(x)+\lambda v\circ\zeta,\allowbreak\,\lambda(|x|+\omega^2\hat\eps-u),\allowbreak\,2\omega(1+\lambda\langle v,\hat\eps\rangle))\in\widehat\partial\mathcal V(Z)$ since $-u\in\partial\Theta(v)$ and the mixed remainder term is $O(\|\Delta v\|\|\Delta x\|)$. At ordinary steps, take $Z=(x^{k+1},w^k,\sqrt{t_{k+1}})$, $u=|x^k|+\eps^k$, and $\zeta=\zeta^k$ as in the proof of Proposition~\ref{prop:onestep}(i). Then $(r_{\mathcal V})_x=\nabla g(x^{k+1})-\nabla g(x^k)+e_k-d_k/\tau$. Proposition~\ref{prop:onestep}(i), $0\le w^k\le\ell\mathbf1$, and $t_{k+1}=\mu t_k$ give \mbox{$\|r_{\mathcal V}\|\le C_1(\|d_k\|+\sqrt{t_k})\le C s_{k+1}$}.

Restrict $(Z,u,\zeta)$ to $v\le\ell\mathbf1$, $0\le\omega\le1$, and $\|x\|,\|u\|\le M$, where $M$ is uniform by Proposition~\ref{prop:onestep}. The equality constraint on $\Theta$ reduces to $\Theta(v)\le h(u)-\langle v,u\rangle$. On this compact definable set, $r_{\mathcal V}$ and $\mathcal V$ are continuous. Following \cite{Josz2023}, set $m(e)=\min_{\mathcal V(Z)=e}\|r_{\mathcal V}\|$ on the range $\mathcal E$ of $\mathcal V$ and choose a definable minimizer $(Z(e),u(e),\zeta(e))$. On each open interval where the selected curve is $C^1$, the regular subgradient inequality gives $1=\langle r_{\mathcal V}(e),Z'(e)\rangle$. Hence $m(e)>0$, and $1/m(e)\le\|Z'(e)\|$ is integrable by the boundedness and piecewise monotonicity of $Z$. Partition $\mathcal E$ into finitely many points and open intervals on which $1/m$ is positive and monotone.

For consecutive ordinary steps $k-1$ and $k$ with $\mathcal V_k,\mathcal V_{k+1}$ in one such interval, we have $m(\mathcal V_j)\le Cs_j$ for $j\in\{k,k+1\}$. Hence $\int_{\mathcal V_{k+1}}^{\mathcal V_k}de/m(e)\ge(c/C)s_{k+1}^2/\max\{s_k,s_{k+1}\}\ge(c/C)(s_{k+1}-s_k/2)$. Summing over each of at most two maximal blocks of ordinary steps absorbs the $-s_k/2$ term. Since $\mathcal V_k$ decreases strictly there, each partition point lies in at most two intervals $[\mathcal V_{k+1},\mathcal V_k]$. Both the number of excluded terms and each individual term are uniformly bounded by compactness. Thus $\sum_k\|d_k\|\le(4C/c)\int_{\mathcal E}de/m(e)+O(1)$, proving \eqref{eq:uniform-length}. Stationarity follows from Proposition~\ref{prop:onestep}.
\end{proof}

\subsection{Identification, stopping\texorpdfstring{,}{,} and local rates}\label{subsec:identification}
In this subsection, we give the identification, stopping, and local rates of  Algorithm~\ref{alg:erpr}.
\begin{proposition}[Identification and termination]\label{thm:identification}
For parts (i) and (ii), suppose $x^k\to x^*$.
\begin{assertions}
\item If $\ell<\infty$ and $x^*=0$, then $w_i^k\to(1-\alpha)\ell$ uniformly on $S(x^{k+1})$. In this case, if $p>1$, then $|S(x^{k+1})|\le1$ eventually.
\item Under SC at $x^*$, $\sgn(x^k)=\sgn(x^*)$ and $a_k=0$ eventually. If $x^*=0$ and $\alpha=1$, then $a_k=0$ eventually despite the failure of SC.
\item Under Assumption~\ref{ass:level}, the convergence of $\{x^k\}$ implies $r_\infty(x^k)\to0$. If Assumption~\ref{ass:def} also holds, then ERPR converges and \eqref{eq:stop} holds eventually for any positive tolerances.
\end{assertions}
\end{proposition}
\begin{proof}
Suppose $x^k\to x^*$. For all sufficiently large $k$, set $x=x^{k+1}$, $I=S(x)$, and $u=|x^k|+\eps^k$. By the argument in Proposition~\ref{prop:onestep}(iv), $x^*$ is stationary and $\varrho_k:=\nabla g(x)+\lambda w^k\circ\zeta^k$ satisfies $\|\varrho_k\|\le(L+4/(3\tau))\|d_k\|\to0$.

(i) Uniformly for $i\in I$, $\theta_{\rm orig}+o(1)=\lambda(1-\alpha)\varphi'(u_i)\le\lambda w_i^k\le\|\nabla g(x)\|_\infty+\|\varrho_k\|\le\theta_{\rm orig}+o(1)$. For $p>1$, \eqref{eq:weightformula} gives $u_i/\|u\|_p\to1$, so $|I|+o(1)=\sum_{i\in I}(u_i/\|u\|_p)^p\le1$.

(ii) Under SC, applying Proposition~\ref{lem:local-id}(i) with $e=0$ and $e=e_k\to0$ yields $\sgn(y^k)=\sgn(x^{k+1})=\sgn(x^*)$ eventually. When $x^*=0$ and $\alpha=1$, stationarity forces $\nabla g(0)=0$, so Proposition~\ref{lem:local-id}(ii) applies.

(iii) If $x\ne0$, $i\in I$, and $j\notin I$, then
$|\nabla_i g(x)+\lambda\partial_i f(x)|\le|\varrho_{k,i}|+\lambda|w_i^k-\partial_i h(|x|)|$ and $(|\nabla_j g(x)|-\lambda\uw_j(x))_+\le|\varrho_{k,j}|+\lambda(w_j^k-\uw_j(x))_+$.
For $x^*\ne0$, both bounds tend to zero by \eqref{eq:weightformula} and Proposition~\ref{prop:subdiff}(i) (using~(ii) when $\ell=\infty$). When $x^*=0$, $r_\infty(0)=0$ and the residual in \eqref{eq:S2} is at most $L\|x\|$ since $\lambda\uw_j(x)\ge\theta_{\rm orig}$. If $\ell<\infty$, then (i) gives $p=1$ or $|I|\le1$ eventually, so $\partial_i h(|x|)=(1-\alpha)\ell+o(1)=w_i^k+o(1)$ on $I$. If $\ell=\infty$, then Theorem~\ref{thm:nonlip-length}(i) implies that $x^{k+1}\ne0$ forces $\alpha=1$ and $|I|=1$ for all large $k$, so $\partial_i f(x)=0$ and $r_\infty(x)\le L\|x\|$. Under Assumptions~\ref{ass:level} and~\ref{ass:def}, Theorems~\ref{thm:nonlip-length}(ii) and~\ref{thm:lip-length} ensure convergence, so \eqref{eq:stop} holds eventually.
\end{proof}

\begin{proposition}[Local rate on the identified stratum]\label{thm:rate}
Suppose $x^k\to x^*$ for a nonzero stationary point $x^*$ with $H_*\succ0$, and that $a_k=0$ and $\sgn(x^k)=\sgn(x^*)$ for all sufficiently large $k$. For $\max\{\mu,1-\tau\lambda_{\min}(H_*)\}<\rho_{\rm lin}<1$, we have $\|x^k-x^*\|=O(\rho_{\rm lin}^k)$ and, eventually, $0\le F(x^k)-F(x^*)=O(\rho_{\rm lin}^{2k})$.
\end{proposition}
\begin{proof}
On the identified stratum, \eqref{eq:perturbed-gradient} holds with $\|\delta_k\|=O(\mu^k)$ whether $\ell$ is finite or infinite. Since $0\prec H_*\preceq L\mathrm{Id}$, $v\mapsto v-\tau\nabla\Phi(v)$ is locally contractive at $v^*=x_I^*$ with any factor $\rho\in(1-\tau\lambda_{\min}(H_*),\rho_{\rm lin})$. Thus $\|v^{k+1}-v^*\|\le\rho\|v^k-v^*\|+C\mu^k$. Iterating this bound yields the linear rate for $\{x^k\}$, and Taylor's formula for $\Phi$ gives the objective bound.
\end{proof}

\section{Avoidance of strict saddle points}\label{sec:saddle}

We establish absolute continuity on nonzero strata, prove almost sure saddle avoidance under SC or finite randomization, and quantify activations near stationary points.

\subsection{Absolute continuity on strata}\label{subsec:layered}
On each nonzero stratum $\mathcal F_{I,\varsigma}$, absolute continuity is relative to $\Leb_{|I|}$ (atoms at $0$ allowed).

\begin{lemma}\label{lem:nonevent}
Suppose $a_k=0$, $x^k\in\mathcal F_{I,\varsigma}$, and $x^{k+1}\in\mathcal F_{J,\varsigma'}$ with $J\ne\varnothing$. Then $J\subseteq I$, $\varsigma'=\varsigma_J$, and under the restricted update map, the preimage of every $\Leb_{|J|}$-null set is $\Leb_{|I|}$-null.
\end{lemma}
\begin{proof}
Since $a_k=0$, no coordinate is activated or changes sign, so $J\subseteq I$ and $\varsigma'=\varsigma_J$. For $x=E_Iv$, the $J$-coordinates of the output are given by $T(v)=v_J-\tau\nabla_Jg(x)-\tau\lambda \Sigma(\varsigma')w_J(x,\eps^k)$. On $O(I,\varsigma)$, Lemma~\ref{lem:concave}(ii) implies $\partial_{v_J}T=\mathrm{Id}-\tau\nabla^2_{JJ}g(x)-\tau\lambda \Sigma(\varsigma')[\nabla^2h(|x|+\eps^k)]_{JJ}\Sigma(\varsigma')\succeq(1-\tau L)\mathrm{Id}$. For fixed $v_{I\setminus J}$, integrating along segments in $v_J$ yields $\|T(v)-T(v')\|\ge(1-\tau L)\|v_J-v'_J\|$. Hence each slice inverse is Lipschitz, and Fubini's theorem yields null-set preservation.
\end{proof}

Unless indicated otherwise, we fix $x^0\in\R^n$, take probabilities over Algorithm~\ref{alg:erpr}'s draws, and let $\mathfrak F_k=\sigma(\xi_0,\ldots,\xi_{k-1})$; then $z^k,w^k,a_k$ are $\mathfrak F_k$-measurable and $\xi_k$ is independent of $\mathfrak F_k$.

\begin{theorem}\label{thm:layered}
For every $k\ge1$, the law of $x^k$ is absolutely continuous on each nonzero stratum. The same holds for the conditional law of $x^{k+1}$ given $\mathfrak F_k$ on $\{a_k>0\}$, including at $k=0$.
\end{theorem}
\begin{proof}
Let $A\subset O(J,\varsigma')$ be any $\Leb_{|J|}$-null set with $J\ne\varnothing$, and define $z_J^{\rm off}=z_J^k-\tau\lambda \Sigma(\varsigma')w_J^k$. On $\{a_k>0\}$, soft thresholding implies $\mathbb P(x^{k+1}\in E_J A\mid\mathfrak F_k)\le\mathbb P(z_J^{\rm off}+\tau a_k\xi_{k,J}\in A\mid\mathfrak F_k)=0$, because $\xi_{k,J}$ has a density; this immediately covers $x^1$ since $a_0>0$. On $\{a_k=0\}$, $x^k=0$ forces $x^{k+1}=0$, whereas Lemma~\ref{lem:nonevent} applies on each nonzero input stratum. Inducting on $k$ and summing over strata establishes both claims.
\end{proof}

\Needspace{6\baselineskip}
\subsection{Strict complementarity and finite randomization}\label{subsec:main-saddle}
To give the avoidance of strict saddle points of  Algorithm~\ref{alg:erpr}, we first show the following lemma.
\begin{lemma}[Nonautonomous cone estimate]\label{lem:cone}
Let $V\subset\R^d$ be compact and convex. Let $\R^d=E^{cs}\oplus E^u$ be an orthogonal $M$-invariant splitting with $\dim E^u>0$. Suppose $\|M|_{E^{cs}}\|\le1$ and $\|Mu\|\ge(1+\delta)\|u\|$ for $u\in E^u$ ($\delta>0$). If $C^1$ maps $T_k$ satisfy $\sup_V\|DT_k-M\|\le\eta<\delta/4$ for all $k\ge K$, then $N_K(V):=\{v^K\in V:v^{k+1}=T_k(v^k)\in V\ \forall k\ge K\}$ is a closed null set.
\end{lemma}
\begin{proof}
For two trajectories in $V$, let $(s,u)$ and $(s^+,u^+)$ be their split differences at consecutive steps. Integrating $DT_k$ along the segment shows that $\|u\|>\|s\|$ implies $\|u^+\|\ge(1+\delta-2\eta)\|u\|>(1+2\eta)\|u\|\ge\|s^+\|$. Iterating contradicts boundedness of $V$, so $N_K(V)$ is a $1$-Lipschitz graph over a subset of $E^{cs}$ (hence null), closed by continuity.
\end{proof}

\begin{theorem}[Avoidance of strict saddle points]\label{thm:saddle}
Under Assumption~\ref{ass:basic}, fix $x^0$ and $\hat\eps>0$.
\begin{assertions}
\item Almost surely, ERPR avoids converging to any nonzero strict saddle point with SC.
\item Assume $p\in\{1\}\cup[2,\infty)$ and $\varphi''(0^+)\in\R$. Almost surely, if $a_k=0$ eventually, then ERPR does not converge to any nonzero strict saddle point, even in the absence of SC.
\item Under the parameter conditions of~(ii) and Assumptions~\ref{ass:level} and~\ref{ass:def}, ERPR converges to a stationary point $x^*$; moreover, almost surely, if $a_k=0$ eventually and $x^*\ne0$, then $H_*\succeq0$.
\end{assertions}
\end{theorem}
\begin{proof}
(i) If $x^k$ converges to such a saddle $x^*$, Proposition~\ref{thm:identification}(ii) ensures that $a_k=0$ and $x^k\in\mathcal F_{I,\varsigma}$ eventually, where $I=S(x^*)$ and $\varsigma=\sgn(x_I^*)$. The reduced maps are $T_k=\mathrm{Id}-\tau\nabla\Phi_k$ with $\Phi_k(v)=g(E_Iv)+\lambda h(E_I\Sigma(\varsigma) v+\eps^k)$. As $k\to\infty$ and $v\to v^*=x_I^*$, Lemma~\ref{lem:concave}(ii) and \eqref{eq:H} yield $DT_k(v)\to M=\mathrm{Id}-\tau H_*\succeq(1-\tau L)\mathrm{Id}$ with $\lambda_{\max}(M)>1$. With $E^u$ the spectral subspace for eigenvalues above $1$, Lemma~\ref{lem:cone} gives $\Leb_{|I|}(N_K(V))=0$ for every small closed ball $V\subset O(I,\varsigma)$ around $v^*$ and all large $K$. Taking a countable subcover by the ball interiors on each stratum and applying Theorem~\ref{thm:layered} across strata, balls, and $K$ yields~(i).

(ii) Suppose only finitely many steps are randomized and $x^k$ converges to a nonzero strict saddle point $x^*$. By Lemma~\ref{lem:nonevent}, eventually $x^k\in\mathcal F_{J,\varsigma}$ for fixed $J$ and $\varsigma$ with $I=S(x^*)\subseteq J$ and $\varsigma_I=\sgn(x_I^*)$. Define $T_k$ and $\Phi_k$ as in~(i) with $J$ replacing $I$; since $\eps^k>0$, each $\Phi_k$ is $C^2$ near $C=\overline{O(J,\varsigma)}$. Set $v^*=x_J^*$. In Lemma~\ref{lem:concave}(ii), $(r_i^{p-1},(p-1)r_i^{p-2})$ tends to $(1,0)$, $(0,1)$, or $(0,0)$ as $r_i\downarrow0$ for $p=1$, $p=2$, or $p>2$, respectively. Because $\varphi''(0^+)$ is finite, so is $\ell$, and these limits extend $\nabla^2h$ continuously to $\overline H_{\rm pen}\preceq0$ on $\R_+^n\setminus\{0\}$. As $k\to\infty$ and $v\to v^*$ in $C$, we obtain $\nabla^2\Phi_k(v)\to H=\nabla^2_{JJ}g(x^*)+\lambda \Sigma(\varsigma)[\overline H_{\rm pen}(|x^*|)]_{JJ}\Sigma(\varsigma)\preceq L\mathrm{Id}$. By \eqref{eq:H}, $H_{II}=H_*$, whence $\lambda_{\min}(H)\le\lambda_{\min}(H_*)<0$. Repeating the argument of~(i) on $C$ with $M=\mathrm{Id}-\tau H$, $V=\overline B(v^*,r)\cap C$, and $N_K(V)\cap O(J,\varsigma)$ (using relative interiors in $C$) establishes~(ii).

(iii) Since $\varphi''(0^+)\in\R$ implies $\ell<\infty$, this follows from Theorem~\ref{thm:lip-length} and~(ii).
\end{proof}

\subsection{Coordinate activation near stationary points}\label{subsec:activation-scale}

For $t>0$, set $Y_t(x)=T_{t\hat\eps}(x,0)$, extended continuously to $t=0$ if $\ell<\infty$ and $x\ne0$. In Proposition~\ref{prop:face-sharpness} with $p>1$ and $I^c\ne\varnothing$, \eqref{eq:face-margin} gives $\gamma:=\sigma_{\rm sh}(M_I)=\min_{j\notin I}\gamma_j$ with \mbox{$\gamma_j=\lambda\ell-|\nabla_jg(x^*)|$}. Set $r_{\rm id}=\sup\{\rho>0:S(Y_t(x))\subseteq I\ \forall x\in M_I\cap\overline B(x^*,\rho),\ \forall t\in(0,\rho]\}$ ($\sup\varnothing=0$). Under Assumption~\ref{ass:basic} with $p\ge2$ and $\varphi''(0^+)\in\R$, the next proposition covers only two cases. Set $\chi=1$ if $p=2$ or $\varphi''(0^+)<0$, and $\chi=p-1$ if $p>2$ and $\varphi(s)=s$.

\begin{proposition}[Activation thresholds and support inclusion]\label{thm:activation-scale}
For fixed model and algorithm parameters, these bounds are uniform over $\min_{i\in I}|x_i^*|\ge a_*>0$ and $\|x^*\|\le M_*$.
\begin{assertions}
\item For each $j\notin I$, there exists $c_j>0$ such that, as $t\downarrow0$,
\begin{equation}\label{eq:critical-activation}
 |Y_t(x^*)_j|=\tau[\Delta_j^{\mathrm{w}}(t)-\gamma_j]_+,\qquad
 \Delta_j^{\mathrm{w}}(t):=\lambda[\ell-w_j(x^*,t\hat\eps)]=c_jt^\chi+o(t^\chi).
\end{equation}
\item For each $j\notin I$ and sufficiently small $\gamma_j>0$, the last activation index at $x^*$ satisfies
\begin{equation}\label{eq:critical-index}
 k_j:=\max\{k\ge1:Y_{\mu^k}(x^*)_j\ne0\}
 =\frac{\log(1/\gamma_j)}{\chi\log(1/\mu)}+O(1)
 \quad(\gamma_j\downarrow0).
\end{equation}
\item If $\gamma=0$, then $r_{\rm id}=0$. For all sufficiently small $\gamma>0$, we have
\begin{equation}\label{eq:critical-radius}
 c\gamma\le r_{\rm id}\le C\gamma^{1/\chi},\qquad
 r_{\rm id}\asymp\gamma\quad\text{if }\chi=1.
\end{equation}
\end{assertions}
\end{proposition}
\begin{proof}
(i) Soft thresholding gives the first equality in \eqref{eq:critical-activation}. For $N_t=\||x^*|+t\hat\eps\|_p$, \eqref{eq:weightformula} gives
$\Delta_j^{\mathrm{w}}(t)/\lambda=\ell-\varphi'(t\hat\eps_j)+\alpha\varphi'(N_t)(t\hat\eps_j/N_t)^{p-1}$.
For $p=2$ or $\varphi''(0^+)<0$, the linear term is positive. If $\chi>1$, then $\varphi'\equiv1$ and the leading term has order $t^\chi$. Replacing $x^*$ by $x\in M_I$ within $a_*/2$ keeps $N_t$ bounded above and away from zero. Thus for uniform $c_\pm>0$ and all small $t>0$,
\begin{equation}\label{eq:critical-uniform}
 c_-t^\chi\le\lambda[\ell-w_j(x,t\hat\eps)]\le c_+t^\chi .
\end{equation}

(ii) By \eqref{eq:critical-activation} and \eqref{eq:critical-uniform}, for sufficiently large $k$, the inequality $c_-\mu^{\chi k}>\gamma_j$ is sufficient for activation, whereas $c_+\mu^{\chi k}>\gamma_j$ is necessary; taking logarithms then gives \eqref{eq:critical-index}.

(iii) When $\gamma_j=\gamma$, $Y_t(x^*)_j\ne0$ for small $t$ with $c_-t^\chi>\gamma$, whence $r_{\rm id}\le(\gamma/c_-)^{1/\chi}$ (even at $\gamma=0$). Conversely, for $\rho=\gamma/(L+c_+)\le1$ and $x,t$ as in the definition of $r_{\rm id}$, \eqref{eq:critical-uniform} implies $|\nabla_jg(x)|-\lambda w_j(x,t\hat\eps)\le-\gamma+L\rho+c_+\rho^\chi\le0$ for all $j\notin I$.
\end{proof}

\section{Event-triggered escape times and saddle avoidance}\label{subsec:finite-boundary}

Let $\mathcal S_-$ denote the set of nonzero strict saddle points and $\mathcal S_{\rm dir}$ the set of unit vectors with at least one zero component ($\{-1,1\}$ if $n=1$), and let $\rho_\nu$ denote the density of $\nu$. We impose
\begin{subequations}\label{eq:entropy}
\begin{gather}
 \forall e\in\mathcal S_{\rm dir}\quad\exists r_e\in(0,R]\quad
       \{-r_e e,r_e e\}\subseteq\operatorname{supp}\nu,\label{eq:entropy-direction}\\
 \int_{\R^n}\rho_\nu(\xi)\log^+\rho_\nu(\xi)\,d\xi<\infty,\label{eq:entropy-integrability}
\end{gather}
\end{subequations}
where $\log^+s=\max\{0,\log s\}$ and $0\log^+0=0$. We call \eqref{eq:entropy-direction} the \emph{directional condition}.

\begin{theorem}[Almost sure avoidance of strict saddle points]\label{thm:finite-boundary}
Suppose that Assumption~\ref{ass:basic}, \eqref{eq:entropy}, and one of the following conditions hold.
\begin{assertions}
\item $p\ge2$, $\varphi''(0^+)\in\R$, and either $p=2$ or $\varphi''(0^+)<0$.
\item $\varphi(s)=s$ and $p\in\{1\}\cup(2,\infty)$.
\end{assertions}
Then $\mathbb P\{\exists x^*\in\mathcal S_-\ \text{such that}\ x^k\to x^*\}=0$ for every fixed $x^0\in\R^n$ and every admissible choice of algorithm parameters.
\end{theorem}
\begin{proof}
By Theorem~\ref{thm:saddle}(ii), it suffices to consider trajectories with infinitely many events. For each $x^*\in\mathcal S_-$, we choose $a_*,M_*,\kappa_*>0$ satisfying \eqref{eq:uniform-class}; by continuity of $\nabla^2g$, choose a ball $V=B(x^*,r)$ satisfying \eqref{eq:hessian-window} with the constants of Theorem~\ref{thm:exit}. Take a countable subcover. Any trajectory converging to a point of $\mathcal S_-$ stays in one such $V$ from some event time $k$ with $\mu^k\le r$ onward. For fixed $V$ and $k$, both the event indicator and $x^k$ are $\mathfrak F_k$-measurable, so \eqref{eq:exit-mean} rules out this event almost surely; a countable union finishes the proof.
\end{proof}

For $n\ge2$, the uniform distribution on the open $\epsilon$-neighborhood of $r_0\mathcal S_{\rm dir}$ satisfies \eqref{eq:entropy} whenever $0<r_0<R$ and $0<\epsilon<\min\{R-r_0,r_0/\sqrt n\}$. Its support contains no sphere centered at the origin, since $\dist(r_0e,\R\mathbf1)^2=r_0^2(1-\langle e,\mathbf1\rangle^2/n)\ge r_0^2/n$ for every $e\in\mathcal S_{\rm dir}$.

Fix $n,L$, the penalty, the algorithm parameters, $\nu$, and $a_*,M_*,\kappa_*>0$. Consider pairs $(g,x^*)$ with $x^*\in\mathcal S_-$ and $I=S(x^*)$ satisfying
\begin{equation}\label{eq:uniform-class}
 \min_{i\in I}|x_i^*|\ge a_*,\qquad \|x^*\|\le M_*,
 \qquad\lambda_{\min}(H_*)\le-\kappa_*.
\end{equation}
For $r_*,\eta_*>0$, let $V=B(x^*,r)$ satisfy
\begin{equation}\label{eq:hessian-window}
 0<r\le r_*,\qquad
 \Omega_g(x^*,2r):=\sup_{\|x-x^*\|\le2r}
 \|\nabla^2g(x)-\nabla^2g(x^*)\|\le\eta_*.
\end{equation}
The escape time from $V$ starting at step $k$ is $T_V(k)=\inf\{j\ge1:x^{k+j}\notin V\}$. Conditional on the state at step $k$---including whether the safeguard is enabled and whether it has already been triggered---the perturbations $\xi_k,\xi_{k+1},\ldots$ are independent with law $\nu$.

\begin{theorem}[Conditional escape-time bounds]\label{thm:exit}
Under the hypotheses of Theorem~\ref{thm:finite-boundary}, there exist $r_*,\eta_*,C_D,C>0$ uniform over \eqref{eq:uniform-class}--\eqref{eq:hessian-window} such that the following bounds hold at every event $k$ with $x^k\in V$ and $\mu^k\le r$.
\begin{assertions}
\item $0<D_k\le\bar D:=C_Dr$ and
\begin{equation}\label{eq:exit-mean}
 \mathbb E[T_V(k)\mid\mathfrak F_k]\le C\bigl(1+\log(\bar D/D_k)\bigr).
\end{equation}
\item If $\rho_\nu\in L^{1+\delta}$ for some $\delta>0$, then for every $\beta>0$ there exists a uniform $c>0$ such that, after decreasing $r_*,\eta_*$ and increasing $C$ if necessary,
\begin{equation}\label{eq:exit-tail}
 \mathbb P(T_V(k)>N\mid\mathfrak F_k)
 \le C(\bar D/D_k)^\beta e^{-cN}\qquad (N\ge1).
\end{equation}
\end{assertions}
\end{theorem}
\begin{proof}
Take $r_*<\min\{1,a_*/4\}$. On $V\times[0,r]$, the norm in \eqref{eq:weightformula} stays uniformly bounded away from zero by \eqref{eq:uniform-class}. Since $\varphi''(0^+)$ is finite for $p\ge2$ and the weights are constant for $p=1$, $Y_t(x)$ extends continuously to $t=0$ and is uniformly Lipschitz in $(x,t)$. Since $Y_0(x^*)=x^*$, we obtain $D_k\le C(\|x^k-x^*\|+\mu^k)\le C_Dr$ at ordinary steps, while $D_k>0$ at events.

If \eqref{eq:exit-mean} fails, or if \eqref{eq:exit-tail} fails for some fixed $\beta>0$ under the stronger density assumption, Lemma~\ref{lem:event-records} produces a limiting law to which Lemma~\ref{lem:exit-limit} applies. Since $I\subseteq A$, Lemma~\ref{lem:exit-local}(ii) gives $M=(M_{\mathcal K})_{\mathcal I\mathcal I}\succ0$ with $e^\top Me\ge1+\tau\kappa_*$ for some unit vector $e$ supported on $I$, contradicting Lemma~\ref{lem:exit-growth} under \eqref{eq:entropy-direction}.
\end{proof}

\begin{proposition}[Pathwise lower bound and sharpness]\label{prop:exit-lower}
Let $V=B(x^*,r)$ be as in Theorem~\ref{thm:exit} and $k$ an ordinary step with $x^k\in V$, $\mu^k\le r$. Define $\mathcal B^{\rm g}_k=\overline B(0,\rho_{\rm g})$ if the safeguard is enabled and unused, and $\mathcal B^{\rm g}_k=\varnothing$ otherwise, and let $\Delta_{V,k}=\dist(x^k,V^c\cup \mathcal B^{\rm g}_k)$.
\begin{assertions}
\item There exists a uniform $C_{\mathrm{gr}}>1$ such that every admissible continuation satisfies
\begin{equation}\label{eq:exit-lower}
 T_V(k)\ge \frac{1}{\log C_{\mathrm{gr}}}\log\left(1+
 \frac{4(C_{\mathrm{gr}}-1)\Delta_{V,k}}{5(D_k+\mu^k)}\right).
\end{equation}
\item If $k$ is an event with $\Delta_{V,k}\ge\theta r$ and $\mu^k\le KD_k$ for fixed $\theta,K>0$, then
\begin{equation*}
 \mathbb E[T_V(k)\mid\mathfrak F_k]\asymp 1+\log(r/D_k)
 \qquad(D_k/r\to0).
\end{equation*}
\end{assertions}
\end{proposition}
\begin{proof}
(i) Along consecutive ordinary steps remaining in $V$, the Lipschitz bound for $Y_t$ together with $\|d_j\|\le5D_j/4$ implies $D_{j+1}+\mu^{j+1}\le C_{\mathrm{gr}}(D_j+\mu^j)$ for a uniform $C_{\mathrm{gr}}>1$. Whenever $T_V(k)$ is finite, summing over the $m\le T_V(k)$ ordinary steps prior to escape or the first safeguard step yields $\Delta_{V,k}\le\tfrac54(D_k+\mu^k)(C_{\mathrm{gr}}^m-1)/(C_{\mathrm{gr}}-1)$, which rearranges to \eqref{eq:exit-lower}.

(ii) Under the bounds $\Delta_{V,k}\ge\theta r$ and $\mu^k\le KD_k$, taking conditional expectations in \eqref{eq:exit-lower} and combining the result with \eqref{eq:exit-mean} yields the desired two-sided scaling.
\end{proof}

The volume estimates in Lemmas~\ref{lem:exit-local}--\ref{lem:interval-volume} produce a shift-invariant weak limit law whenever either bound fails (Lemma~\ref{lem:event-records}); conditioning on an invariant event of positive probability then yields \eqref{eq:nonpositive-exp} via Lemma~\ref{lem:exit-limit}. Lemmas~\ref{lem:quad-steps}--\ref{lem:exit-growth} then combine negative curvature with \eqref{eq:entropy-direction} to rule out a nonpositive asymptotic growth rate at events.

\subsection{Local projected dynamics and volume estimates}

We retain the assumptions of Theorem~\ref{thm:exit} on the loss, penalty, and parameters, while assuming only $\|\xi_k\|\le R$ for the perturbations. Consider a sequence $(g^{(m')},x^{*,(m')},r_{m'})$ satisfying \eqref{eq:uniform-class} with $r_{m'}\to0$ and $\Omega_{g^{(m')}}(x^{*,(m')},2r_{m'})\to0$, and set $V_{m'}=B(x^{*,(m')},r_{m'})$. If a uniform bound fails for all $r_*,\eta_*>0$, we may extract counterexamples with $r_*,\eta_*\le1/m'$.

By stationarity of $x^{*,(m')}$ and $\ell<\infty$, the gradients at $x^{*,(m')}$ remain bounded. Since $\|\nabla^2g^{(m')}\|\le L$, passing to a subsequence fixes the support $I$ and signs and ensures $x^{*,(m')}\to x^\circ$, $\nabla g^{(m')}(x^{*,(m')})\to b^\circ$, and $\nabla^2 g^{(m')}(x^{*,(m')})\to G^\circ$.
By \eqref{eq:uniform-class}, $S(x^\circ)=I$. For $j\notin I$, let $\gamma_{m',j}=\lambda\uw_j(x^{*,(m')})-|\nabla_jg^{(m')}(x^{*,(m')})|$, and define $W=\{j\notin I:\gamma_{m',j}\to0\}$, $\mathcal K=I\cup W$, $s_I^\circ=\sgn x_I^\circ$, and $s_W^\circ=-\sgn b^\circ_W$.
Here $\uw_j(x^{*,(m')})$ equals $\ell$ for $p>1$ and $1-\alpha$ for $p=1$, so each $\gamma_{m',j}$ converges; in particular, for $j\in W$, $b^\circ_j\ne0$ and $\gamma_{m',j}\to0$ even if $\gamma_{m',j}>0$ for every $m'$. On $\mathcal K^c$, the slack in \eqref{eq:S2} stays uniformly bounded away from zero, whereas for fixed $(g,x^*)$, $W$ consists of precisely the indices with equality in \eqref{eq:S2}.

Set $\mathcal C=\{x\in\R^n:x_{\mathcal K^c}=0,\ \Sigma(s^\circ)x_{\mathcal K}\in\R_{++}^I\times\R_+^W\}$, write $u=\Sigma(s^\circ)x_{\mathcal K}$ for $x\in\mathcal C$, and let $\Pi_{\mathcal K}$ denote the projection onto $\R^I\times\R_+^W$. Suppressing the sequence index $m'$ in $g^{(m')}$, we define $\Phi_t(u)=g(E_{\mathcal K}\Sigma(s^\circ)u)+\lambda h(E_{\mathcal K}u+t\hat\eps)$ and $\mathcal U_t(u)=-\tau\nabla_u\Phi_t(u)$, with one-sided derivatives along the boundary. Let $\overline H_{\rm pen}$ denote the continuous extension of $\nabla^2h$ from the proof of Theorem~\ref{thm:saddle}(ii), and define on $\R^{\mathcal K}$
$B_{\mathcal K}=-\tau\bigl(\Sigma(s^\circ)G^\circ_{\mathcal K\mathcal K}\Sigma(s^\circ)+\lambda\overline H_{\rm pen}(|x^\circ|)_{\mathcal K\mathcal K}\bigr)$,
$f_{\rm sm}=-\tau\lambda[\overline H_{\rm pen}(|x^\circ|)\hat\eps]_{\mathcal K}$, and $M_{\mathcal K}=\mathrm{Id}+B_{\mathcal K}$. In this subsection, $M_{SS}:=(M_{\mathcal K})_{SS}$ for $S\subseteq\mathcal K$. At step $k$, we write $t=\mu^k$, $D=D_k$, $\zeta=\Sigma(s^\circ)\xi_{k,\mathcal K}$, and $\iota=\iota_k$ for the event indicator, using a superscript $+$ to indicate the next step.

\begin{lemma}[Local projection and linearization]\label{lem:exit-local}
Fix the subsequence above.
\begin{assertions}
\item For all sufficiently large $m'$, an ordinary step with $x^k\in V_{m'}$ and $t\le r_{m'}$ satisfies $y^k,x^{k+1}\in\mathcal C$, with $a_k=D/(4\tau R)$ at events. If $x^k\in\mathcal C$ as well, then
\begin{equation}\label{eq:event-local}
 D=\|\Pi_{\mathcal K}(u+\mathcal U_t(u))-u\|,\qquad
 u^+=\Pi_{\mathcal K}(u+\mathcal U_t(u)+\iota D\zeta/(4R)).
\end{equation}
In this case, $\iota=1$ if and only if $u_j=0$ and $(\mathcal U_t(u))_j>0$ for some $j\in W$.
\item Uniformly for $x\in\mathcal C\cap V_{m'}$ and $0\le t\le r_{m'}$, $\mathrm{D}_u\mathcal U_t\to B_{\mathcal K}$ and $\partial_t\mathcal U_t\to f_{\rm sm}$. Moreover, $M_{\mathcal K}\succeq(1-\tau L)\mathrm{Id}$ and $e^\top M_{\mathcal K}e\ge1+\tau\kappa_*$ for some unit vector $e$ supported on $I$.
\item If $k$ is ordinary, $t\le r_{m'}$, and $x^k,x^{k+1}\in\mathcal C\cap V_{m'}$, then uniformly in $\xi_k$,
\begin{equation}\label{eq:adjacent-p}
 \mathcal U_{\mu t}(u^+)=\mathcal U_t(u)+B_{\mathcal K}(u^+-u)-(1-\mu)tf_{\rm sm}+o(D+t).
\end{equation}
\end{assertions}
\end{lemma}
\begin{proof}
(i) For all sufficiently large $m'$, $D/(4\tau R)\le C_Dr_{m'}/(4\tau R)<\sigma$. On $\mathcal K^c$, the uniform slack bound and $\tau\|e_k\|\le D/4$ force $y^k_{\mathcal K^c}=x^{k+1}_{\mathcal K^c}=0$; meanwhile, on $W$ the thresholding inputs tend to $-\tau b^\circ_W$, while $y_I^k$ and $x_I^{k+1}$ approach $x_I^\circ$, giving $y^k,x^{k+1}\in\mathcal C$. When $x^k\in\mathcal C$, applying $\Sigma(s^\circ)$ on $\mathcal K$ yields \eqref{eq:event-local}, so events coincide with trial activations in $W$; in particular, if $W=\varnothing$, no event can occur even when $x^k\notin\mathcal C$.

(ii) The derivative limits follow from the continuity of $\overline H_{\rm pen}$ and the uniform convergence $\nabla^2g^{(m')}\to G^\circ$ on $B(x^{*,(m')},2r_{m'})$. Since $\overline H_{\rm pen}\preceq0$ and $\|G^\circ\|\le L$, we obtain $M_{\mathcal K}\succeq(1-\tau L)\mathrm{Id}$, while \eqref{eq:uniform-class} gives $\lambda_{\max}(M_{II})\ge1+\tau\kappa_*$.

(iii) Integrating on $[(u,t),(u^+,\mu t)]$ via~(ii) and $\|u^+-u\|\le5D/4$ yields \eqref{eq:adjacent-p}.
\end{proof}

Let $\mathcal R_t=\mathcal U_t-\mathcal U_0$. We set $(\chi,H_1,H_2)=(1,t,0)$ in case~(i) of Theorem~\ref{thm:finite-boundary} and $(\chi,H_1,H_2)=(1,0,0)$ when $\varphi(s)=s$ and $p=1$.

When $\varphi(s)=s$ and $p>2$, we let $\chi=p-1$, define $\Psi(v)=v^\chi/\|v\|_p^\chi$ (with componentwise powers), $\mathcal A(v)=\tau\lambda\alpha\Psi'(v)\hat\eps_I$, and $c_*=\tau\lambda\alpha/\|x^\circ\|_p^\chi$ for $v\in\R_{++}^I$, and set
$H_1=t(\|\mathcal A(u_I)\|+\sum_{j\in W}u_j^{\chi-1})$ and $H_2=t^\chi$.
At each ordinary step with $x^k\in\mathcal C$, set $\mathcal H=D+H_1+H_2$.

\begin{lemma}\label{lem:smoothing-scales}
The following estimates hold uniformly along the subsequence of Lemma~\ref{lem:exit-local} as $m'\to\infty$.
\begin{assertions}
\item For $x\in\mathcal C\cap V_{m'}$ and $0<t\le r_{m'}$, $\|\mathcal R_t(u)\|\le C(H_1+H_2)$. More precisely,
\begin{assertions}
\item If $p>1$ and $\chi=1$, then $(f_{\rm sm})_j>0$ for $j\in W$ and $\mathcal R_t(u)=tf_{\rm sm}+o(t)$.
\item If $p=1$, then $\mathcal R_t(u)=0$.
\item If $\chi>1$, then
\begin{equation}\label{eq:linear-smoothing}
 \begin{aligned}
 (\mathcal R_t(u))_I&=t\mathcal A(u_I)+o(H_1+H_2),\\
 (\mathcal R_t(u))_j&=c_*[(u_j+t\hat\eps_j)^\chi-u_j^\chi]+o(H_1+H_2)
                       \quad(j\in W).
 \end{aligned}
\end{equation}
\end{assertions}
\item For consecutive ordinary steps $k$ and $k+1$ with $x^k,x^{k+1}\in\mathcal C\cap V_{m'}$ and $t=\mu^k\le r_{m'}$, uniformly in the perturbations,
\begin{equation}\label{eq:scale-evolution}
 H_1^+=\mu H_1+o(\mathcal H),\qquad H_2^+=\mu^\chi H_2,\qquad
 \mathcal H^+\le C\mathcal H.
\end{equation}
If $\chi>1$, then $Z^+=\mu Z+o(\mathcal H)$ for $Z=t\mathcal A(u_I)$ and for each $Z=tu_j^{\chi-1}$, $j\in W$.
\end{assertions}
\end{lemma}
\begin{proof}
(i) In~(a), by Lemma~\ref{lem:concave}(ii) and our curvature assumptions, each row $j\in W$ of $\overline H_{\rm pen}(|x^\circ|)$ has a negative diagonal entry and zero off-diagonal entries. Thus $(f_{\rm sm})_j>0$ on $W$. Integrating $\partial_t\mathcal U_t$ via Lemma~\ref{lem:exit-local}(ii) yields the expansion. In~(b), the weights are constant, so $\mathcal R_t\equiv0$.

In~(c), write $v=u_I$, $\hat\eps_I=a'v+b'$ ($b'\perp v$). Since $\Psi=\nabla\|\cdot\|_p$, Lemma~\ref{lem:concave}(ii) gives $\ker\Psi'(v)=\R v$; by \eqref{eq:uniform-class}, $v$ lies in a compact set in $\R_{++}^I$, so $\|b'\|\le C\|\mathcal A(v)\|$. Homogeneity gives $\Psi(v+t\hat\eps_I)=\Psi(v+tb'/(1+ta'))$ with linearization error $O(t^2\|\mathcal A(v)\|)$.

The $I$-component of the smoothing error carries the factor $\varrho(t)=(\|v+t\hat\eps_I\|_p/\|E_{\mathcal K}u+t\hat\eps\|_p)^\chi\to1$. Since $\|v\|_p$ remains bounded away from zero, $\varrho(t)-\varrho(0)=O(t\sum_{j\in W}(u_j+t)^\chi+t^p)=o(H_1+H_2)$, as $tu_j^\chi\le u_jH_1$ and $t^p=tH_2$. On $W$, the variation in $\|E_{\mathcal K}u+t\hat\eps\|_p^{-\chi}$ contributes $O(t(u_j+t)^\chi)=o(H_1+H_2)$, establishing \eqref{eq:linear-smoothing}, and integrating shows each power difference is comparable to $tu_j^{\chi-1}+t^\chi$.

(ii) Since $t^+=\mu t$, we immediately have $H_2^+=\mu^\chi H_2$, and $H_1^+=\mu H_1$ when $\chi=1$. Suppose now that $\chi>1$. For fixed $t$, $\|u^+-u\|\le5D/4$ perturbs $t\mathcal A(u_I)$---and, when $\chi\ge2$, each $tu_j^{\chi-1}$---by $O(tD)$. For $1<\chi<2$, H\"older continuity and $\mathcal H\ge t^\chi$ yield $t|(u_j^+)^{\chi-1}-u_j^{\chi-1}|/\mathcal H\le Ct\mathcal H^{\chi-2}\le Ct^{(\chi-1)^2}$. Replacing $t$ by $\mu t$ then yields the recurrences for $Z$ and $H_1$.

Finally, nonexpansiveness in \eqref{eq:event-local}, Lipschitz continuity of $\mathcal U_0$, and~(i) imply $D^+\le D+C\|u^+-u\|+\|\mathcal R_t(u)\|+\|\mathcal R_{\mu t}(u^+)\|=O(\mathcal H)$.
If $\mathcal H=0$, then $p=1$ and $D=0$, so the iterate remains stationary unless the safeguard is applied.
\end{proof}

When taking differences of consecutive updates, the constant term $\mathcal U_0(|(x^{*,(m')})_{\mathcal K}|)=-\tau(0,\gamma_{m',W})$ cancels even if $\|\gamma_{m',W}\|/\mathcal H$ diverges. For inputs as in Lemma~\ref{lem:smoothing-scales}(ii), integrating along $[u,u^+]$ yields
\begin{equation}\label{eq:uniform-difference}
 \|\mathcal U_0(u^+)-\mathcal U_0(u)-B_{\mathcal K}(u^+-u)\|
 \le\epsilon_{\rm loc}\|u^+-u\|\le 5\epsilon_{\rm loc}D/4,
\end{equation}
where $\epsilon_{\rm loc}=\sup_{x\in\mathcal C\cap V_{m'}}\|\mathrm{D}_u\mathcal U_0(u)-B_{\mathcal K}\|\to0$ by Lemma~\ref{lem:exit-local}(ii).

For $j\ge1$ and $m\ge0$, let $\mathcal N_{j,m}$ denote the event that steps $j,\ldots,j+m$ are ordinary with inputs in $V$ and $\iota_{j+l}=0$ for $0\le l<m$. At an event $k$ in $V$, fixing the history prior to sampling $\xi_k$, we set $A(m,\upsilon)=\{\xi_k\in\overline B(0,R):\mathcal N_{k+1,m-1},\ D_{k+m}\le\upsilon D_k\}$ for $m\ge1$.
For a $d$-dimensional stratum $\mathcal F$, specifying whether the safeguard is enabled and unused at $k$, we set $\mathcal B_{k,\mathcal F}(m,\upsilon)=\{x^k\in\mathcal F:\mathcal N_{k,m},\ D_{k+m}\le\upsilon r\}$ for $m\ge0$. Thus part~(i) measures perturbation sets for a fixed history, whereas part~(ii) measures input-state sets on $\mathcal F$.

\begin{lemma}[Volume estimates on strata and in $\R^n$]\label{lem:interval-volume}
There exist $r_*,\eta_*,C,b_{\rm vol}>0$, uniform over \eqref{eq:uniform-class}--\eqref{eq:hessian-window}, such that the following bounds hold for $k\ge1$, $\mu^k\le r$, and $\upsilon>0$.
\begin{assertions}
\item For every history prior to sampling $\xi_k$ at an event $k$ in $V$,
\begin{equation}\label{eq:interval-volume}
 \Leb_n A(m,\upsilon)\le C\upsilon e^{-2b_{\rm vol}m}\qquad(m\ge1).
\end{equation}
\item For every such $\mathcal F$, whether or not the safeguard is enabled and still unused,
\begin{equation}\label{eq:before-volume}
 r^{-d}\Leb_d\mathcal B_{k,\mathcal F}(m,\upsilon)\le C\upsilon e^{-2b_{\rm vol}m}\qquad(m\ge0).
\end{equation}
\end{assertions}
\end{lemma}
\begin{proof}
If uniformity fails, select counterexamples with $r_*=\eta_*=b_{\rm vol}=1/m'$, $C=m'$; it thus suffices to prove both bounds along the Lemma~\ref{lem:exit-local} subsequence with fixed $C,b_{\rm vol}>0$, since eventually $C\le m'$ and $b_{\rm vol}\ge1/m'$. Write $V=V_{m'}$, $r=r_{m'}$, and $|\cdot|$ for volume.

(i) For $m\ge1$, both parts rely on a volume estimate for the admissible inputs at $k+1$. By Lemma~\ref{lem:exit-local}(i), $x^{k+1},\ldots,x^{k+m}\in\mathcal C\cap V$ even when $x^k\notin\mathcal C$, and by Lemma~\ref{lem:nonevent}, the supports are nested. Fix a nested sequence of supports
$\mathcal K\supseteq S_1\supseteq\cdots\supseteq S_m\supseteq T\supseteq I$, where $S_j=S(x^{k+j})$ and $T=S_m\cap S(y^{k+m})$.
Within a ball of radius $\delta>0$ in $\R^{S_1}$, let $X_1$ consist of all $x^{k+1}_{S_1}$ with $x^{k+1}\in\mathcal C$ that produce this support sequence together with $\mathcal N_{k+1,m-1}$ and $D_{k+m}\le \upsilon\delta$, leaving the preceding step unrestricted. The sign change $\widetilde X_1=\Sigma(s^\circ_{S_1})X_1$ preserves volume.

For $I\subseteq S\subseteq \mathcal K$, let $U_S$ be the spectral subspace of $M_{SS}$ associated with eigenvalues greater than one, let $\pi_S$ be the orthogonal projection onto $U_S$, and set $\Lambda_S=M_{SS}|_{U_S}$. By Lemma~\ref{lem:exit-local}(ii), $d_S:=\dim U_S\ge1$. Choose $1<\rho_1<\min_S\lambda_{\min}(\Lambda_S)$, and define $J_S=M_{SS}-\rho_1\mathrm{Id}$ and $\mathcal J_S(v)=v^\top J_S^{-1}v$. By \eqref{eq:event-local}, each of the $m-1$ unperturbed updates starting from $x^{k+1}$ first maps $u_S$ to $v=(u+\mathcal U_t(u))_S$ before projection and then restricts $v$ to the next support $S'$. For two inputs with support $S$ at the same step, integrating along the connecting segment yields $\Delta v=(M_{SS}+E)\Delta u_S$ with $\|E\|\le\epsilon_{m'}\to0$ by Lemma~\ref{lem:exit-local}(ii). Since $M_{SS}J_S^{-1}M_{SS}-\rho_1^2J_S^{-1}=M_{SS}+\rho_1\mathrm{Id}\succ0$, we obtain $\mathcal J_S(\Delta v)\ge\rho_1^2\mathcal J_S(\Delta u_S)+c\|\Delta u_S\|^2$.

For sufficiently small $c_0>0$ independent of $S$, every affine slice $X$ parallel to $U_S$ satisfies $\mathcal J_S(x-y)\ge c_0\|x-y\|^2$ for all $x,y\in X$, a cone condition preserved by the unprojected update since $\|\Delta v\|\le C\|\Delta u_S\|$. On any such $X$, the bound $\mathcal J_S(v)\le C\|\pi_Sv\|^2$ ensures that $z=\pi_S x$ is a bi-Lipschitz parametrization.

By inner regularity, it suffices to treat an arbitrary compact subset of $\widetilde X_1$ sliced parallel to $U_{S_1}$. Enclose each $Z=\pi_S X$ in a box $\mathcal P$ with side lengths $l_j\in[l,2l]$ along an orthonormal eigenbasis of $\Lambda_S$, initially taking $l=2\delta$.
Write $z'=\pi_S v$ and denote the image of $Z$ by $Z'$. Since $\|\Delta z'-\Lambda_S\Delta z\|\le C\epsilon_{m'}\|\Delta z\|$, the inverse Lipschitz bound for $z\mapsto\Lambda_S^{-1}z'$ implies $|Z|\le(1-C\epsilon_{m'})^{-d_S}(\det\Lambda_S)^{-1}|Z'|$. Because $\operatorname{diam}\mathcal P=O(l)$, $Z'$ lies in a box $\mathcal P'$ with side lengths $(\lambda_j+C\epsilon_{m'})l_j$, where $\lambda_j$ are the corresponding eigenvalues; as each side exceeds $\rho_1l$, we may subdivide $\mathcal P'$ into boxes $\mathcal P_\alpha$ with sides in $[\rho_1l,2\rho_1l]$.
For sufficiently large $m'$, $|Z|/|\mathcal P|\le(1+C\epsilon_{m'})|Z'|/|\mathcal P'|\le{\sqrt{\rho_1}\max_\alpha\bigl(|Z'\cap\mathcal P_\alpha|/|\mathcal P_\alpha|\bigr)}$.

For a coordinate restriction $R_0:\R^S\to\R^{S'}$ with $I\subseteq S'\subseteq S$, set $L_0=J_SR_0^\top J_{S'}^{-1}$. Since ${R_0J_SR_0^\top=J_{S'}}$, $L_0$ is a right inverse of $R_0$ satisfying $\mathcal J_S(L_0y)=\mathcal J_{S'}(y)$, whose image is $\mathcal J_S$-orthogonal to $\ker R_0$. By Sylvester's law of inertia, $\mathcal J_S(v)=\mathcal J_{S'}(R_0v)+\|L_+v\|^2-\|L_-v\|^2$, where $L_\pm v$ are the normalized positive and negative coordinates of $v-L_0R_0v$ in $\ker R_0$, with $L_+v\in\R^{d_S-d_{S'}}$. The cone condition yields $c_0\|\Delta v\|^2\le\mathcal J_S(\Delta v)\le C\|\pi_{S'}R_0\Delta v\|^2+\|L_+\Delta v\|^2$, so the map $\pi_Sv\mapsto(\pi_{S'}R_0v,L_+v)$ is bi-Lipschitz. For fixed $L_+v$, $\mathcal J_{S'}(R_0\Delta v)\ge\mathcal J_S(\Delta v)$, showing that restriction preserves the cone condition.
For $S'\subsetneq S$ and $Z=\pi_S X\subseteq\mathcal P$, set \mbox{$Z'_\omega=\{\pi_{S'}R_0v:v\in X,\ L_+v=\omega\}$}. For some $C_{\rm b}\ge1$, $L_+X$ and all $Z'_\omega$ have diameter at most $C_{\rm b}l$. The bi-Lipschitz bound and Fubini's theorem give $|Z|/|\mathcal P|\le C\sup_\omega |Z'_\omega|/(C_{\rm b}l)^{d_{S'}}$. Each section thus fits in a cube of side $C_{\rm b}l$, the new scale.

At step $k+m$, we apply the preceding coordinate-restriction estimate to $u_S$ with $S=S_m$ and $S'=T$ (when $T=S_m$, no restriction is needed and $L_+=0$). By the definition of $T$ and \eqref{eq:event-local}, $\|u_{S\setminus T}\|,\|[\mathcal U_{\mu^{k+m}}(u)]_T\|\le \upsilon\delta$. Taking differences and invoking Lemma~\ref{lem:exit-local}(ii) together with $\|\Delta u_{S\setminus T}\|\le2\upsilon\delta$ yields $\|(M_{TT}-\mathrm{Id})\Delta u_T\|\le C\upsilon\delta+\epsilon_{m'}\|\Delta u_S\|$. For fixed $L_+u_S$, the left-hand side is at least $(\rho_1-1)\|\pi_T\Delta u_T\|\ge c\|\Delta u_S\|$, so each projected slice has diameter at most $C\min\{l,\upsilon\delta\}$. Since $d_T\ge1$, the final relative volume is at most $C\min\{1,\upsilon\delta/l\}^{d_T}\le C\upsilon\delta/l$.

After $m-1$ updates, the scale is at least $2\delta\rho_1^{m-1}$, and at most $n$ strict support reductions occur, each contributing a uniformly bounded factor. Iterating the volume-ratio estimates and integrating over $U_{S_1}^\perp$ yields $\delta^{-|S_1|}|X_1|\le C\rho_1^{(m-1)/2}\upsilon\rho_1^{1-m}\le C\upsilon\rho_1^{-m/2}$.
At an event $k$, fix the history prior to sampling $\xi_k$ and take $\delta=D_k$. The output $x^{k+1}_{S_1}$ lies within $D_k/4$ of $y^k_{S_1}$ and, under fixed signs with $a_k=D_k/(4\tau R)$, depends affinely on $\xi_{k,S_1}$ with linear part $D_k\mathrm{Id}/(4R)$. Integrating over the remaining coordinates of $\xi_k$ bounds the contribution of this support sequence by $CD_k^{-|S_1|}|X_1|\le C\upsilon\rho_1^{-m/2}$. Since each index leaves the support at most once before the next event, summing over at most $C(m+1)^n$ nested support sequences proves \eqref{eq:interval-volume} for any $0<2b_{\rm vol}<\tfrac12\log\rho_1$.

(ii) For $m=0$, the index set of any stratum meeting $V$ contains $I$. Slice $\mathcal F\cap V$ along $E_Ie$, where $e$ is a unit eigenvector of $H_*$ with eigenvalue at most $-\kappa_*$; the fixed active signs, \eqref{eq:hessian-window}, and the continuity of the active penalty Hessian give $\partial_{E_Ie}\langle e,(Y_{\mu^k}(x)-x)_I\rangle=-\tau e^\top H_*e+o(1)\ge\tau\kappa_*/2$. On $\mathcal B_{k,\mathcal F}(0,\upsilon)$, step $k$ is ordinary and $|\langle e,(Y_{\mu^k}(x)-x)_I\rangle|\le D_k\le\upsilon r$, so each section has length at most $4\upsilon r/(\tau\kappa_*)$. Because the projection of $\mathcal F\cap V$ onto $(E_Ie)^\perp$ has $(d-1)$-volume at most $Cr^{d-1}$, Fubini's theorem yields the bound $C\upsilon r^d$.

For $m\ge1$, step $k$ is unperturbed; since $x^{k+1}\in V$, we take $\delta=r$ in the estimate for $X_1$ in~(i). When the input coordinates outside $S_1$ are fixed, on each resulting slice of the input orthant the smooth extension of the update restricted to $S_1$ has derivative $\succeq(1-\tau L)\mathrm{Id}$ and is injective by the proof of Lemma~\ref{lem:nonevent}. Changing variables and integrating over these fixed coordinates bounds the contribution of this support sequence to \eqref{eq:before-volume} by $Cr^{-d}(2r)^{d-|S_1|}|X_1|\le Cr^{-|S_1|}|X_1|\le C\upsilon\rho_1^{-m/2}$, and summing as in~(i) proves \eqref{eq:before-volume}.
\end{proof}

\subsection{Escape-time estimates via a shift-invariant law for event records}

For $d\nu=\rho_{\rm rel}\,d\mathfrak m$ and measurable $A_v$, splitting the integral at $\rho_{\rm rel}=e^{v/2}$ yields
\begin{equation}\label{eq:density-transfer}
 \nu(A_v)\le e^{v/2}\mathfrak m(A_v)+\nu\{\log^+\rho_{\rm rel}>v/2\},\qquad v\ge0 .
\end{equation}

At an event $k$ in $V$ with $\mu^k\le r$, we condition on $\mathfrak F_k$ throughout Lemma~\ref{lem:event-records}. For a finite horizon $N_0$, define $\widetilde T_V=T_V(k)\wedge\inf\{j\ge1:k+j=k_{\rm g}\}$ and $\bar N=\min\{N_0,\widetilde T_V-1\}$. Enumerate the events through $k+\bar N$ as $k=k_1<\cdots<k_{N_e}$ and set $k_{N_e+1}=k+\bar N$, so that the last record has length zero whenever $k_{N_e}=k+\bar N$.

For each $k_i$, the \emph{event record} stores $m_i=k_{i+1}-k_i$, $q_i=\log(D_{k_{i+1}}/D_{k_i})$, $\xi_{k_i}$, and---for $i>1$---the index $j_*=\min\{j\in W:u_j=0,\ (\mathcal U_t(u))_j>0\}$ at $k_i$. For $i>1$, we also record at each step $s\in[k_i,k_{i+1})$ the support $S(x^s)$ and the ratios
\begin{equation*}
 (\widehat D,\theta^{(1)},\theta^{(2)},\widehat u,\hat p,\mathcal R',r_{\mathcal H},\widehat\Delta)
 =\frac{1}{\mathcal H}\bigl(D,H_1,H_2,u_W,\mathcal U_t(u),\mathcal R_t(u),\mathcal H^+,u^+-u\bigr).
\end{equation*}
For $\chi>1$, add $t\mathcal A(u_I)/\mathcal H$ and $tu_j^{\chi-1}/\mathcal H$ for $j\in W$. We omit the support and all ratios on $[k_1,k_2)$ for every $\chi$ since $x^{k_1}$ may lie outside $\mathcal C$.

We pad the records and their sequence $\omega$ with an isolated symbol, indexing $\omega$ by $\mathbb Z$, and adjoin $+\infty$ to lengths and $\pm\infty$ to real coordinates. Under the product topology, let $\mathsf T^i$ shift record $i$ to zero, and let $\mathcal G^-$ be generated by past records and pre-sampling current data, including $j_*$ but excluding $m,q,r_{\mathcal H},\widehat\Delta,\xi$, and the output.

\begin{lemma}\label{lem:event-records}
If \eqref{eq:exit-mean} or \eqref{eq:exit-tail} fails under its hypotheses, there exist a subsequence as in Lemma~\ref{lem:exit-local}, finite horizons $N_0$, and positive-probability events $S_0$ for which the following assertions hold with $\mathbb E_*=\mathbb E[\,\cdot\mid S_0]$.
\begin{assertions}
\item  Along this subsequence, indexed by $m'$,
\begin{equation*}
 \mathsf P_{m'}=\frac{\mathbb E_*\sum_{i=1}^{N_e}\delta_{\mathsf T^i\omega}}{\mathbb E_*N_e}
 \ \Rightarrow\ \mathsf P,\qquad (\mathsf T)_\#\mathsf P=\mathsf P .
\end{equation*}
\item  Under $\mathsf P$, $m\ge1$, $m,|q|\in L^1$, and $\mathbb E_{\mathsf P}q\le0$. The limit $\bar q=\lim_{i\to\infty}i^{-1}\sum_{j=0}^{i-1}q_j$ exists almost surely, is shift-invariant, and satisfies $\mathsf P(\bar q\le0)>0$.
\item  $\mathcal L_{\mathsf P}(\xi\mid\mathcal G^-)=\nu$. This conditional law and invariance under the record shift persist under conditioning on any shift-invariant event of positive probability.
\end{assertions}
\end{lemma}
\begin{proof}
(i) For $r<a_*/4$, a safeguard step in $V$ requires $\rho_{\rm g}\ge a_*-r>2r$, so that $V\subset B(0,2\rho_{\rm g})$. By \eqref{eq:guard} and Proposition~\ref{prop:onestep}(ii)--(iii), $\inf_V F\ge F(0)-2\rho_{\rm g}\|\nabla g(0)\|-2L\rho_{\rm g}^2>F(0)-5\Delta_{\rm g}/8\ge F(x^{k_{\rm g}+1})$, which gives $\widetilde T_V\le T_V(k)\le \widetilde T_V+1$. Take $r_*,\eta_*\le1/m'$ as in Lemma~\ref{lem:interval-volume}, allowing $k$, the state, $N_0$, and $S_0$ to depend on $m'$, and write $\Gamma_k=\log(C_Dr_{m'}/D_k)$. If \eqref{eq:exit-mean} fails, we choose admissible data with $\mathbb E\widetilde T_V>1+m'(1+\Gamma_k)$, select $N_0$ satisfying $\mathbb E\bar N>m'(1+\Gamma_k)$ by monotone convergence, and take $S_0$ to be the whole space. If \eqref{eq:exit-tail} fails for fixed $\beta>0$, it likewise fails for $\widetilde T_V$ since $T_V(k)\le \widetilde T_V+1$; choosing data and $N_0$ such that $\mathbb P(S_0)>\exp(m'+\beta \Gamma_k-N_0/m')$ for $S_0=\{\widetilde T_V>N_0\}$ gives $\mathbb E_*\bar N=N_0$. In both cases, $1+\Gamma_k+\log(1/p_{m'})=o(\mathbb E_*\bar N)$ for $p_{m'}=\mathbb P(S_0)$. Passing to the subsequence of Lemma~\ref{lem:exit-local} and letting $\upsilon\downarrow0$ in \eqref{eq:interval-volume} after each event (using $\nu\ll\Leb_n$) yields $D_{k+j}>0$ almost surely for $0\le j\le \bar N$. Set $Z_i=(b_{\rm vol}m_i-q_i)_+$.

For $k\le s\le k+N_0$, $I_s=\mathbf1_{\{\widetilde T_V>s-k\}}\iota_s$ indicates an event at $s\le k+\bar N$; hence $\sum_s I_s=N_e$ and $I_s$ is $\mathfrak F_s$-measurable. Moreover, $\widetilde Z_s=\sum_{i=1}^{N_e}Z_i\mathbf1_{\{s=k_i\}}$ is $\mathfrak F_{s+1}$-measurable since intervening steps are unperturbed. On $\{I_s=1\}$, the event $\widetilde Z_s>v$ requires $\xi_s\in\bigcup_{m\ge1}A(m,e^{b_{\rm vol}m-v})$, whose volume is at most $C\sum_{m\ge1}e^{-b_{\rm vol}m-v}$ by \eqref{eq:interval-volume}, so \eqref{eq:density-transfer} yields
\begin{equation}\label{eq:loss-tail}
 \mathbb P(\widetilde Z_s>v\mid\mathfrak F_s)
 \le I_s\big(Ce^{-v/2}+\nu\{\log^+\rho_\nu>v/2\}\big)=:I_sG_{\rm tail}(v).
\end{equation}
By \eqref{eq:entropy-integrability}, $G_{\rm tail}\in L^1(\R_+)$, while telescoping yields
\begin{equation}\label{eq:exit-telescope}
 \sum_i m_i=\bar N,\qquad \sum_i q_i=\log(D_{k+\bar N}/D_k)\le \Gamma_k,\qquad
 b_{\rm vol}\bar N\le \Gamma_k+\sum_i Z_i .
\end{equation}

For $u\ge0$, set $\widetilde Z_s^{>u}=\widetilde Z_s\mathbf1_{\{\widetilde Z_s>u\}}$. We claim that $\mathbb E_*\sum_s \widetilde Z_s^{>u}\le K_{\rm tail}(u)\mathbb E_*N_e+C\log(1/p_{m'})$ for constants $K_{\rm tail}(u)\to0$ as $u\to\infty$. When \eqref{eq:exit-mean} fails, integrating \eqref{eq:loss-tail} yields this with $K_{\rm tail}(u)=uG_{\rm tail}(u)+\int_u^\infty G_{\rm tail}(v)\,dv$. When \eqref{eq:exit-tail} fails, H\"older's inequality and the volume estimate imply $\mathbb P(\widetilde Z_s>v\mid\mathfrak F_s)\le I_sCe^{-c_1v}$ with $c_1=\delta/(1+\delta)$. Fixing $0<\lambda_0<c_1$ and setting $K_{\rm tail}(u)=C'e^{-(c_1-\lambda_0)u}$ for sufficiently large $C'$, integrating the conditional tail bound yields $\mathbb E[e^{\lambda_0(\widetilde Z_s^{>u}-K_{\rm tail}(u)I_s)}\mid\mathfrak F_s]\le1$; successive conditioning then gives $\mathbb E e^{\lambda_0(\sum_s\widetilde Z_s^{>u}-K_{\rm tail}(u)N_e)}\le1$, and Jensen's inequality under $\mathbb P(\cdot\mid S_0)$ establishes the claim with $C=1/\lambda_0$.

The preceding bound at $u=0$ and \eqref{eq:exit-telescope} give $\mathbb E_*\bar N=O(\mathbb E_*N_e)$, hence $\mathbb E_*N_e\to\infty$ and $\Gamma_k=o(\mathbb E_*N_e)$. The record space is compact and metrizable, so $\mathsf P_{m'}\Rightarrow\mathsf P$ along a subsequence. A shift gives $\|(\mathsf T)_\#\mathsf P_{m'}-\mathsf P_{m'}\|_{\rm TV}\le2/\mathbb E_*N_e\to0$, proving stationarity.

(ii) Since $q_i^-=(-q_i)_+\le Z_i$ and $\sum_i|q_i|\le \Gamma_k+2\sum_i q_i^-$, the estimates in~(i) yield $\mathbb E_*\sum_i(m_i+|q_i|)=O(\mathbb E_*N_e)$ and
\begin{equation}\label{eq:exit-moments}
 \lim_{u\to\infty}\limsup_{m'\to\infty}
 \frac{\mathbb E_*\sum_i q_i^-\mathbf1_{\{q_i^->u\}}}{\mathbb E_*N_e}=0 .
\end{equation}
Because the first and last records carry vanishing mass, $m\ge1$ almost surely, and the first-moment bound together with lower semicontinuity ensures $m,|q|\in L^1(\mathsf P)$. By \eqref{eq:exit-telescope},
$\mathbb E_{\mathsf P}\max(q,-u) \le\liminf_{m'\to\infty}(\Gamma_k+\mathbb E_*\sum_i q_i^-\mathbf1_{\{q_i^->u\}})/(\mathbb E_*N_e)$.
Letting $u\to\infty$ and invoking \eqref{eq:exit-moments} yields $\mathbb E_{\mathsf P}q\le0$. By the ergodic theorem, the shift-invariant limit $\bar q$ exists with $\mathbb E_{\mathsf P}\bar q=\mathbb E_{\mathsf P}q\le0$, so $\mathsf P(\bar q\le0)>0$.

(iii) For a continuous $\mathcal G^-$-measurable cylinder function $\psi$, let $\psi_s$ denote its value on past records and untruncated pre-sampling input data at each event $k<s\le k+\bar N$, setting $\psi_s=0$ otherwise. Take a continuous function $\phi$ with $\int\phi\,d\nu=0$, normalized so that $|\psi_s\phi|\le1$, and set $U=\sum_s I_s\psi_s\phi(\xi_s)$. Since $I_s\psi_s$ is $\mathfrak F_s$-measurable, successive conditioning yields $\mathbb E e^{\lambda_0 U}\le e^{(N_0+1)\lambda_0^2/2}$ for all $\lambda_0\in\R$; by Jensen's inequality, $|\mathbb E_*U|\le\sqrt{2(N_0+1)\log(1/p_{m'})}=o(\mathbb E_*N_e)$, since $p_{m'}=1$ when \eqref{eq:exit-mean} fails and $\mathbb E_*\bar N=N_0$ when \eqref{eq:exit-tail} fails. The shifted sum differs from $U$ by at most two bounded endpoint terms, so $\mathbb E_{\mathsf P}[\psi\phi(\xi)]=\lim_{m'}\mathbb E_*U/\mathbb E_*N_e=0$, and a monotone-class argument identifies the conditional law as $\nu$. By stationarity, shifting a cylinder approximation of an invariant event into the past preserves the probability of the symmetric difference; hence every invariant event is measurable with respect to the completed past $\sigma$-algebra, and conditioning on any such event of positive probability preserves both stationarity and the conditional law $\nu$.
\end{proof}

For disjoint $A,J\subseteq \mathcal K$ with $I\subseteq A$, $J\ne\varnothing$, set $\mathcal I=A\cup J$, $B=(B_{\mathcal K})_{\mathcal I\mathcal I}$, $M=\mathrm{Id}+B$, $\Pi=P_{\R^A\times\R_+^J}$, and $\bar z=P_{N^\perp}z$ with $N=\ker B_{:,A}$ embedded in $A$. In the limit, $z(k)$ is the state, $\iota_k$ the event indicator, and $D_k$ the trial displacement norm. Set $\zeta=(\Sigma(s^\circ)\xi_{\mathcal K})_{\mathcal I}$ at events and $\zeta=0$ otherwise.

\begin{lemma}[Limiting projected dynamics]\label{lem:exit-limit}
Let $\mathsf P$ be the limit law in Lemma~\ref{lem:event-records}. Conditional on some shift-invariant event of positive probability, the records determine sets $A,J$ as above together with a process satisfying the following properties.
\begin{assertions}
\item There exist $\vartheta\in(0,1)$ and vectors $c$ and $\tilde f$ constant along each trajectory, with $\tilde f$ bounded, such that $\tilde t^+=\vartheta \tilde t$ and
\begin{equation}\label{eq:affine-events}
 z^+=\Pi(z+p'+\iota D\zeta/(4R)),
\end{equation}
where $z\in\R^A\times\R_+^J$, $p'=Bz+c+\tilde t \tilde f$, $y=\Pi(z+p')$, and $D=\|y-z\|$. Either $\tilde t\equiv0$, or $\tilde t>0$, $c=0$, and $\|\Pi(\tilde f)\|\ge\eta>0$.
\item The recorded support $S_{\rm rec}$ restricted to $\mathcal I$ satisfies $A\cup S(z)\subseteq S_{\rm rec}$, $\iota=0\Rightarrow S_{\rm rec}^+\subseteq S_{\rm rec}$, and $z_j^+=\mathbf1_{\{j\in S_{\rm rec}^+\}}(z_j+p'_j+\iota D\zeta_j/(4R))$. At events, $j_*\in J\setminus S_{\rm rec}$, $p'_{j_*}\ge0$, and $\mathcal L(\xi\mid\mathcal G)=\nu$, where $\mathcal G$ is the history before sampling, including $z,c,\tilde t,\tilde f,S_{\rm rec},\iota$, and the triggering index $j_*$.
\item At the event times $n_0=0$, $n_{i+1}=n_i+m_i$, $((c,\bar z,\tilde t,D)/\mathcal H,\tilde f)$ forms a stationary sequence. This property and the conditional law in~(ii) persist under conditioning on any event of positive probability invariant under the record shift. Moreover,
\begin{equation}\label{eq:nonpositive-exp}
 \mathcal H_k=D_k+\tilde t_k>0\quad(k\ge0),\qquad
 \limsup_{i\to\infty}i^{-1}\log\mathcal H_{n_i}\le0 .
\end{equation}
\end{assertions}
\end{lemma}
\begin{proof}
(i) We first condition on $\{\bar q\le0\}$ via Lemma~\ref{lem:event-records}(ii)--(iii). For any fixed block length, blocks meeting an endpoint carry $\mathsf P_{m'}$-mass $O(1/\mathbb E_*N_e)$; by the Portmanteau theorem, blocks avoiding both endpoints approximate almost every limiting block. Since $m,|q|<\infty$ almost surely, the block lengths eventually agree and $q$ remains bounded.

On each interval after the first, Lemmas~\ref{lem:exit-local} and~\ref{lem:smoothing-scales} yield $\widehat D+\theta^{(1)}+\theta^{(2)}=1$, $\|\widehat\Delta\|\le5\widehat D/4$, $r_{\mathcal H}\le C$, $\|\hat p_I\|\le\widehat D$, and $|\max\{-\widehat u_j,\hat p_j\}|\le\widehat D$ for each $j\in W$, all of which pass to the limit. Using subscripts for offsets within the interval and taking $\widehat D_m$ from the next record, we have
\begin{equation}\label{eq:scale-product}
 \prod_{j=0}^{m-1}r_{\mathcal H,j}=e^q \widehat D_0+\mu^m\theta^{(1)}_0+\mu^{\chi m}\theta^{(2)}_0,
 \qquad\widehat D_m\prod_{j=0}^{m-1}r_{\mathcal H,j}=e^q \widehat D_0 .
\end{equation}
The second identity holds between consecutive events away from the endpoints, while the first follows by dividing \eqref{eq:scale-evolution} by the initial $\mathcal H$ and iterating: for bounded $m,|q|$, $r_{\mathcal H}\le C$ keeps the cumulative error $o(1)$ and the terminal displacement contributes $e^q\widehat D_0$. Since $m,|q|<\infty$ almost surely, \eqref{eq:scale-product} follows, and in particular $r_{\mathcal H}>0$ because $\widehat D_0+\theta^{(1)}_0+\theta^{(2)}_0=1$. By definition, $r_{\mathcal H}\widehat u^+=\widehat u+\widehat\Delta_W$, while \eqref{eq:scale-evolution} passes to $r_{\mathcal H}(\theta^{(1)})^+=\mu\theta^{(1)}$ and $r_{\mathcal H}(\theta^{(2)})^+=\mu^\chi\theta^{(2)}$ in the limit. By \eqref{eq:uniform-difference}, the normalized error is at most $5\epsilon_{\rm loc}/4$, so $\mathcal U_t=\mathcal U_0+\mathcal R_t$ yields $r_{\mathcal H}(\hat p^+-(\mathcal R')^+)=\hat p-\mathcal R'+B_{\mathcal K}\widehat\Delta$. The sets $W_+=\{j\in W:\widehat u_j=+\infty\}$ and $W_-=\{j\in W:\hat p_j=-\infty\}$ are invariant (as $\widehat\Delta,\mathcal R'$ are bounded) and disjoint (by $|\max\{-\widehat u_j,\hat p_j\}|\le\widehat D$). The limiting nonnegativity constraints are inactive on $W_+$, whereas for $j\in W_-$, $\widehat u_j$ is finite and the normalized perturbation bounded, so $\Pi_{\mathcal K}$ forces $\widehat u_j^+=0$; by shift invariance of the two-sided sequence, every step has a predecessor with the same $W_-$, whence $\widehat u_j=\widehat\Delta_j=0$ throughout. Set $A=I\cup W_+$ and $J=W\setminus(W_+\cup W_-)$. Every triggering index satisfies $\widehat u_{j_*}=0$ and $\hat p_{j_*}\ge0$, so $j_*\in J$. We now condition on an invariant event of positive probability on which $A,J$ are fixed, and use the corresponding matrix $B$ and projection $\Pi$ defined above.

Set $\theta=\theta^{(1)}+\theta^{(2)}$. On the invariant event $\{\theta^{(1)}\theta^{(2)}>0\}$, $\chi>1$ and $\theta^{(2)}/\theta^{(1)}$ contracts by $\mu^{(\chi-1)m}<1$ between events; hence this event is null, as otherwise conditioning on it would render the ratio stationary. On each remaining invariant event, we find $\vartheta\in\{\mu,\mu^\chi\}$ and a bounded $\tilde f$, constant along each trajectory, such that
\begin{equation}\label{eq:forcing-limit}
 r_{\mathcal H}\theta^+=\vartheta\theta,\qquad \mathcal R'_{\mathcal I}=\theta \tilde f,\qquad
 \theta>0\ \Longrightarrow\ \|\Pi(\tilde f)\|>0 .
\end{equation}
Take $\vartheta=\mu$ when $\theta^{(2)}=0$, and set $\tilde f=0$ when $\theta=0$. For $\theta>0$ and $\chi=1$, Lemma~\ref{lem:smoothing-scales}(i)(a) gives $\tilde f=(f_{\rm sm})_{\mathcal I}$ with $\tilde f_J>0$. If $\chi>1$ and $\theta^{(1)}>0$, then $H_1/\mathcal H\to\theta^{(1)}$, so the recorded ratios and Lemma~\ref{lem:smoothing-scales}(ii) yield limits $a_I=\lim(t\mathcal A(u_I)/H_1)$ and $b_j=\lim(tu_j^{\chi-1}/H_1)$ for $j\in W$, constant along each trajectory and satisfying $\|a_I\|+\sum_{j\in W}b_j=1$ by definition of $H_1$. Since $tu_j^{\chi-1}/H_1=(u_j/t)^{\chi-1}H_2/H_1$ and $H_2/H_1\to0$, $b_j>0$ forces $u_j/t\to\infty$ and hence $u_j/\mathcal H\to\infty$ (as $\mathcal H=O(H_1)=O(t)$), so $j\in A$. By \eqref{eq:linear-smoothing}, $\tilde f_I=a_I$ and $\tilde f_j=c_*\chi\hat\eps_j b_j$ on $W\cap\mathcal I$, whence $\tilde f_A\ne0$. Finally, if $\theta^{(2)}>0$, then $H_1/H_2\to0$ forces $u_j/t\to0$ on $W$, yielding $\vartheta=\mu^\chi$, $\tilde f_I=0$, and $\tilde f_j=c_*\hat\eps_j^\chi>0$ on $W\cap\mathcal I$. We condition on one such invariant event of positive probability, requiring also $\|\Pi(\tilde f)\|\ge\eta$ for some $\eta>0$ when $\theta>0$.

Set $\mathcal H_0=1$, $\mathcal H^+=r_{\mathcal H}\mathcal H$, and $(D,\tilde t,p',z_J)=\mathcal H(\widehat D,\theta,\hat p_{\mathcal I},\widehat u_J)$, so that $\mathcal H=D+\tilde t>0$. With $L_A=B_{:,A}$ and $b'=p'-B_{:,J}z_J-\tilde t \tilde f$, define initial values $c=P_{(\operatorname{ran}L_A)^\perp}b'$ and $z_A=L_A^\dagger(b'-c)$ via the Moore--Penrose inverse, and propagate $z_A^+=z_A+\mathcal H\widehat\Delta_A$. Since $\widehat\Delta_{W_-}=0$, $(p')^+-p'=B(z^+-z)+(\tilde t^+-\tilde t)\tilde f$, preserving $b'-L_Az_A=c$ and $p'=Bz+c+\tilde t \tilde f$ at every step. Normalized trial increments vanish on $W_-$ and equal $\hat p_j$ on $W_+$; hence $D^2=\|p'_A\|^2+\sum_{j\in J}\max\{-z_j,p'_j\}^2$, giving $D=\|\Pi(z+p')-z\|$, while the update on $A$ and projection on $J$ yield \eqref{eq:affine-events}. Each event record determines $\hat b=b'/\mathcal H=\hat p_{\mathcal I}-B_{:,J}\widehat u_J-\theta\tilde f$, so $c/\mathcal H=P_{(\operatorname{ran}L_A)^\perp}\hat b$ is jointly stationary with $\theta$. On $\{c\ne0\}$, the ratio $\tilde t/\|c\|=\theta/\|c/\mathcal H\|$ has the same law at successive events yet contracts by $\vartheta^m\le\vartheta<1$, so it vanishes almost surely.

(ii) The support relations, the coordinatewise update on $S_{\rm rec}^+$, and the inequalities for $j_*$ pass to the limit as closed conditions; because a coordinate recorded as nonzero may vanish in the limit, $A\cup S(z)\subseteq S_{\rm rec}$ need not hold with equality. At each event, $z,c,\tilde t,\tilde f$ are determined by past records and pre-sampling data via~(i), so $\mathcal G\subseteq\mathcal G^-$, and Lemma~\ref{lem:event-records}(iii) yields $\mathcal L(\xi\mid\mathcal G)=\nu$ after conditioning on any of the preceding invariant events.

(iii) At events, $L_A^\dagger c=0$ and $L_A^\dagger L_A=P_{(\ker L_A)^\perp}$ yield $(\bar z_A,\bar z_J,\tilde t,D)/\mathcal H=(L_A^\dagger\hat b,\widehat u_J,\theta,\widehat D)$. Since the current record determines this vector together with $c/\mathcal H$ and $\tilde f$, stationarity persists under the stated conditioning by Lemma~\ref{lem:event-records}(iii). Iterating \eqref{eq:scale-product} from $n_0=0$ yields
\begin{equation}\label{eq:total-scale}
 \mathcal H_{n_i}=\widehat D_0\exp\left(\sum_{j=0}^{i-1}q_j\right)+\theta_0\vartheta^{n_i}.
\end{equation}
Because $n_i\ge i$, the limit superior in \eqref{eq:nonpositive-exp} is at most $\max\{\bar q,\log\vartheta\}\le0$.
\end{proof}

\begin{lemma}[Quadratic estimates]\label{lem:quad-steps}
For $B=B^\top\succeq-\mathrm{Id}$, set $E(z)=z^\top Bz/2$. For $z\in\R^A\times\R_+^J$ and $c_{\rm aff}\in\R^{A\cup J}$, set $D=\|\Pi(z+Bz+c_{\rm aff})-z\|$. Given $\|h_{\rm pert}\|\le D/4$, set $z^+=\Pi(z+Bz+c_{\rm aff}+h_{\rm pert})$ and $d_z=z^+-z$.
\begin{assertions}
\item $3D/4\le\|d_z\|\le5D/4$ and $E(z^+)-E(z)+\langle c_{\rm aff},d_z\rangle\ge\|d_z\|^2/6$.
\item For some $C$ depending only on $B$,
\begin{equation}\label{eq:quad-steps}
 E(z^+)-E(z)\ge \tfrac{3}{64}D^2-3\|c_{\rm aff}\|^2,\quad \max\{E(z),|E(z^+)|\}\le C(D^2+\|c_{\rm aff}\|^2).
\end{equation}
\end{assertions}
\end{lemma}
\begin{proof}
(i) Nonexpansiveness implies $|\|d_z\|-D|\le D/4$, while the projection inequality with comparison point $z$ yields $\langle Bz+c_{\rm aff}+h_{\rm pert},d_z\rangle\ge\|d_z\|^2$; consequently, $E(z^+)-E(z)+\langle c_{\rm aff},d_z\rangle\ge\|d_z\|^2/2-D\|d_z\|/4\ge\|d_z\|^2/6$.

(ii) The first bound follows from~(i) and $\langle c_{\rm aff},d_z\rangle\le\|d_z\|^2/12+3\|c_{\rm aff}\|^2$. On $T=A\cup\{j\in J:z_j^+>0\}$, we have $(Bz+c_{\rm aff})_T=(d_z-h_{\rm pert})_T$, whence $\|B_{TT}z_T^+\|=\|(d_z-h_{\rm pert}-c_{\rm aff}+Bd_z)_T\|\le C(D+\|c_{\rm aff}\|)$. Applying $|v^\top B_{TT}v|\le\|B_{TT}^\dagger\|\|B_{TT}v\|^2$ over the finitely many principal submatrices $B_{TT}$ bounds $|E(z^+)|$; the first bound then estimates $E(z)$.
\end{proof}

In the next two lemmas, let $A,J,\Pi$, and $\zeta$ be as in Lemma~\ref{lem:exit-limit}, suppose $M=\mathrm{Id}+B\succ0$ is symmetric with $\kappa=e^\top Be>0$ for a unit vector $e$ supported on $A$, and assume $\nu\ll\Leb_n$, $\operatorname{supp}\nu\subseteq\overline B(0,R)$, and \eqref{eq:entropy-direction}. Since $J\ne\varnothing$, the inverse sign change and embedding yield $\tilde e=E_{\mathcal I}\Sigma(s^\circ_{\mathcal I})e\in\mathcal S_{\rm dir}$, so that $\zeta=\pm r_{\tilde e}e$ at $\pm r_{\tilde e}\tilde e\in\operatorname{supp}\nu$. We set $\delta_{\rm dir}=r_{\tilde e}D/(4R)$.

\begin{lemma}\label{lem:bounded-displacements}
Assume \eqref{eq:affine-events} with $\tilde t\equiv0$, $c$ constant along each trajectory, $\iota_0=1$, and the support relations and conditions on the triggering index in Lemma~\ref{lem:exit-limit}(ii). Set $X_k=(z_J,p',S_{\rm rec},\iota,j_*)_k$ with $j_*=\varnothing$ when $\iota=0$. For each $k\ge0$, assume $\mathcal L(\xi_k\mid\mathcal G_k^0)=\nu$ on $\{\iota_k=1\}$, where $\mathcal G_k^0=\sigma(z(k),X_k)$. Then no constants $d_*,D_{\max}$ satisfy
\begin{equation}\label{eq:bounded-D}
 0<d_*\le D_k\le D_{\max}<\infty\qquad(k\ge0)\quad\text{almost surely}.
\end{equation}
\end{lemma}
\begin{proof}
Assume \eqref{eq:bounded-D} and form the compact set $\mathcal X=\overline{\bigcup_{k\ge0}\operatorname{supp}\mathcal L(X_k)}$ using extended real coordinates and discrete $S_{\rm rec},\iota,j_*$. The bounds $\|p'_A\|\le D_{\max}$ and $|\max\{-z_j,p'_j\}|\le D_{\max}$ for $j\in J$ rule out $p'_j=+\infty$ and $(z_j,p'_j)=(+\infty,-\infty)$. For $h_{\rm pert}=\iota D\zeta/(4R)$, the increments $\Delta z_A=p'_A+(h_{\rm pert})_A$ and $\Delta z_J=\max\{-z_J,p'_J+(h_{\rm pert})_J\}$ extend continuously to $\mathcal X$ (with $D=\|\Delta z\|$ at $h_{\rm pert}=0$), as do $z_J^+=z_J+\Delta z_J$ and $(p')^+=p'+B\Delta z$; hence \eqref{eq:bounded-D} holds on $\mathcal X$ with $\|\Delta z\|\le5D_{\max}/4$. Every event state in $\mathcal X$ admits a successor in $\mathcal X$ for each $\xi\in\operatorname{supp}\nu$: for any neighborhoods $U,O$ of the state and $\xi$, some $k$ satisfies $\mathbb P(X_k\in U,\iota_k=1,\xi_k\in O)=\mathbb P(X_k\in U,\iota_k=1)\nu(O)>0$, and shrinking $U$ and $O$ before passing to a convergent subsequence produces a successor in $\mathcal X$ (the same argument applies when $\iota=0$ with $h_{\rm pert}=0$). Because the trigger conditions, support nesting for $\iota=0$, and the relations $\Delta z_j=p'_j+(h_{\rm pert})_j$ on $S_{\rm rec}^+$ and $z_j+\Delta z_j=0$ off it are closed, we consider paths in $\mathcal X$ obeying these relations.

For paths $X(k)$ in $\mathcal X$, choose an initial event state $X(0)$ maximizing $|J_+|+|J_-|$ for $J_+=\{j\in J:z_j=+\infty\}$ and $J_-=\{j\in J:p'_j=-\infty\}$; bounded increments leave both sets invariant. Set $A'=A\cup J_+$, $J'=J\setminus(J_+\cup J_-)$, and $\mathcal I'=A'\cup J'$, so that $j_*\in J'$. Reachable event states lie in the compact set $\{X\in\mathcal X:\iota=1,\,z_{J_+}=+\infty,\,p'_{J_-}=-\infty\}$, where $z_{J'}$ and $p'_{\mathcal I'}$ are finite by maximality and hence uniformly bounded. On $\mathcal I'$, define $\tilde z(0)=(0,z_{J'}(0))$, $\tilde z^+=\tilde z+\Delta z_{\mathcal I'}$, $B'=B_{\mathcal I'\mathcal I'}$, and $c'=p'_{\mathcal I'}(0)-B'\tilde z(0)-B_{\mathcal I',J_-}z_{J_-}(0)$. The first step uses the full $D(0)$, including the contribution from $J_-$. Projection is inactive on $J_+$, and $p'_{J_-}=-\infty$ forces $z_{J_-}^+=0$ with $J_-\cap S_{\rm rec}^+=\varnothing$, so $\Delta z_{J_-}(0)=-z_{J_-}(0)$ and $\Delta z_{J_-}=0$ thereafter. Summation gives $p'_{\mathcal I'}=B'\tilde z+c'$ for $k\ge1$, so \eqref{eq:affine-events} and \eqref{eq:bounded-D} hold on $\mathcal I'$ with $\tilde t=0$.

Fix any finite path from $X(0)$ ending at an event (possibly at time zero). If no further event occurs, the nested supports stabilize at some $A'\subseteq S\subseteq\mathcal I'$ with $\tilde z_S^+=M_{SS}\tilde z_S+c'_S$. For each $S$, choose an eigenpair $(\lambda_{\rm u},v)$ for the largest eigenvalue of $M_{SS}$; since $\lambda_{\rm u}\ge e^\top Me>1$, $v^\top\tilde z_S+v^\top c'_S/(\lambda_{\rm u}-1)$ scales by $\lambda_{\rm u}$ at each step and must thus vanish at stabilization by bounded increments. For fixed supports, the event update has linear part $D/(4R)>0$ times a signed coordinate restriction of $\xi$, while each subsequent unperturbed transition $T\to T'\subseteq T$ has linear part $M_{T'T}$, which has full row rank since $M_{T'T'}\succ0$. Thus the affine extension for each finite support sequence has full row rank, confining exceptional draws to a proper affine hyperplane; their countable union is $\nu$-null, so another event follows for $\nu$-almost every $\xi$.

Let $\Pi'$ project onto $\R^{A'}\times\R_+^{J'}$, embed $N'=\ker B'_{:,A'}$ in $A'$, and write $\mathcal P=P_{(N')^\perp}$, $x=\mathcal P \tilde z$, and $c_{\rm proj}=\mathcal P c'$. For $k\ge1$, $x^+=\Pi'(x+B'x+c_{\rm proj}+\mathcal P (h_{\rm pert})_{\mathcal I'})$ since $B'N'=0$ and $\mathcal P$ commutes with $\Pi'$. The set $\mathcal E$ of $x(m)$ at event times $m\ge1$ on paths from $X(0)$ is nonempty by the preceding argument. It is bounded since $X(m)$ determines $x(m)$ via $x_{J'}=z_{J'}$ and $x_{A'}=(B'_{:,A'})^\dagger(p'_{\mathcal I'}-B'_{:,J'}z_{J'}-c')$.

Set $\Phi_{\rm aff}(x)=x^\top B'x/2+c_{\rm proj}^\top x$ and $\Phi_{\rm aff}^*=\sup_{x\in\mathcal E}\Phi_{\rm aff}(x)\in\R$. For $\hat y=\Pi'(x+B'x+c_{\rm proj})$, the projection inequality at $x$ yields $\Phi_{\rm aff}(\hat y)-\Phi_{\rm aff}(x)\ge\|\hat y-x\|^2/2$. At each reachable event time after zero, another event follows for $\nu$-almost every $\xi$; since $\Phi_{\rm aff}$ cannot decrease between events, $\Phi_{\rm aff}(x^+(\xi))\le\Phi_{\rm aff}^*$ on this dense subset of $\operatorname{supp}\nu$, and hence throughout $\operatorname{supp}\nu$ by continuity. Because $A\subseteq A'$, $u'=\mathcal P(e_{\mathcal I'})$ is supported on $A'$ with $(u')^\top B'u'=e_{\mathcal I'}^\top B'e_{\mathcal I'}=e^\top Be=\kappa$; consequently, $\Phi_{\rm aff}^*\ge\max_{\varsigma\in\{-1,1\}}\Phi_{\rm aff}(\hat y+\varsigma\delta_{\rm dir}u')\ge\Phi_{\rm aff}(x)+(\kappa/2)(r_{\tilde e}d_* /(4R))^2$, and taking the supremum over $x\in\mathcal E$ yields a contradiction.
\end{proof}

\begin{lemma}\label{lem:exit-growth}
Under the assumptions stated before Lemma~\ref{lem:bounded-displacements}, no process satisfies the conclusions of Lemma~\ref{lem:exit-limit}.
\end{lemma}
\begin{proof}
Suppose such a process exists, and continue to write $\mathbb P$ after conditioning on invariant events of positive probability. First, if $\{c\ne0\}$ has positive probability, condition on it; then $\tilde t=0$, $\mathcal H=D>0$, and $(D,\bar z,c)/\|c\|=(1,\bar z/D,c/D)/\|c/D\|$ is stationary at events by Lemma~\ref{lem:exit-limit}(iii). Rescaling $z,p',c,D$ by $\|c\|$ (which is known before sampling) preserves both the dynamics and the conditional law of $\xi$.

Now $c_N=P_Nc$ is shift-invariant. If $\{c_N=0\}$ had positive probability, conditioning on it would give $E(z)+c^\top z=E(\bar z)+c^\top\bar z$ the same law at successive events, contradicting its strict increase at every step by Lemma~\ref{lem:quad-steps}(i). Thus $\{c_N=0\}$ is null, and we may restrict to a positive-probability invariant event on which $\|c_N\|\ge d_*>0$. Since $\Pi$ acts as the identity on $\R^A$, it follows that $D\ge\|P_N(y-z)\|=\|c_N\|$.

Set $E_k=E(z(k))=E(\bar z(k))$ and $\alpha_0=3/64$. The two estimates in \eqref{eq:quad-steps} yield $E_{k+1}-E_k\ge\alpha_0D_k^2-3$ and $\max\{E_k,|E_{k+1}|\}\le C(D_k^2+1)$. For sufficiently large $E_+$, $E_k>E_+$ implies $E_{k+1}\ge(1+\alpha_0/(2C))E_k$ and hence $E_{n_i}\to\infty$, which is excluded almost surely by tightness of the common marginal law at events. With $E_-=-C(4/\alpha_0+1)$, splitting at $D_k^2=4/\alpha_0$ yields $E_{k+1}\ge\min\{E_k+1,E_-\}$; hence $E_k\ge E_-$ eventually, and stationarity at events gives $\mathbb P(E_0<E_-)=\lim_i\mathbb P(E_{n_i}<E_-)=0$. This lower bound persists, so almost surely $E_-\le E_k\le E_+$ for all $k$, whence $\alpha_0D_k^2\le E_+-E_-+3$.
Because $n_i,z(n_i),X_{n_i}$ are known before sampling at $n_i$, summing over $\{n_i=k\}$ ($0\le i\le k$) in Lemma~\ref{lem:exit-limit}(ii)--(iii) yields $\mathcal L(\xi_k\mid\mathcal G_k^0)=\nu$ on $\{\iota_k=1\}$, so the two-sided bounds on $D_k$ contradict Lemma~\ref{lem:bounded-displacements}.

Thus $c=0$ almost surely. Set $x=\bar z$, $\bar f=P_{N^\perp}\tilde f$, and $U=K_0\tilde t^2-E(x)$. Since $\tilde f$ is bounded and $\vartheta<1$, we can choose $K_0$ large enough that \eqref{eq:quad-steps} with $c_{\rm aff}=\tilde t \tilde f$ yields $U-U^+\ge c_1\mathcal H^2$, $|U^+|\le C\mathcal H^2$, and $-U\le CD^2$. If $U<0$ at any step, then $-U^+\ge(1+c_1/C)(-U)$ thereafter, contradicting \eqref{eq:nonpositive-exp} since $-U\le C\mathcal H^2$ and $n_i\ge i$. Thus $U\ge0$ and $U^+\le CU/(C+c_1)$; summing $\mathcal H_j\le\sqrt{U_j/c_1}$ over $j>k$ and using $U_{k+1}\le C\mathcal H_k^2$ establishes the first bound in
\begin{equation}\label{eq:projected-length}
 \sum_{j\ge k}\mathcal H_j\le C\mathcal H_k,\qquad \|x(k)\|\le C\mathcal H_k .
\end{equation}
For the second, $\|x^+-x\|\le5D/4$ ensures almost sure convergence, while stationarity of $x(n_i)/\mathcal H_{n_i}$ and $\mathcal H_{n_i}\to0$ yield $x(n_i)\to0$ in probability; hence $x(k)\to0$ almost surely, and summing the increments yields the second bound in \eqref{eq:projected-length}.

Consider the support points $\pm r_{\tilde e}\tilde e\in\operatorname{supp}\nu$. Write $z=x+z_N$ with $z_N\in N$ and set $\tilde f_N=P_N\tilde f$. Since $N$ is supported on $A$ and $Mz_N=z_N$, we have $\bar y=P_{N^\perp}y=\Pi(Mx+\tilde t\bar f)$ and $y-z=\Pi(Mx+\tilde t \tilde f)-x=(\bar y-x)+\tilde t \tilde f_N$, whence orthogonality yields $\|\bar y-x\|\le D$. For $\varsigma\in\{-1,1\}$, taking $\xi=\varsigma r_{\tilde e}\tilde e$ yields $\zeta=\varsigma r_{\tilde e}e$ and $x_\varsigma^+=\bar y+\varsigma\delta_{\rm dir}u$, where $u=P_{N^\perp}e$ is supported on $A$. By \eqref{eq:projected-length}, $\|x_\varsigma^+\|\le\|x\|+5D/4\le C_x\mathcal H$, and for $\omega\le1$, $u^\top(M-\omega\mathrm{Id})u=\kappa+(1-\omega)\|u\|^2\ge\kappa$. By Lemma~\ref{lem:exit-limit}(ii)--(iii), any almost sure bound continuous in the draw (with all pre-sampling data fixed) extends to both support points for almost every history.

Set $d_\omega=\bar y-\omega x$. For $\tilde t>0$, define $W_{\rm aux}(x,\tilde t)=x^\top(M-\vartheta\mathrm{Id})x/2+\tilde t\bar f^\top x$. The projection inequality with comparison point $\vartheta x$ yields $W_{\rm aux}(\bar y,\vartheta \tilde t)-\vartheta^2W_{\rm aux}(x,\tilde t)\ge d_\vartheta^\top(M+\vartheta\mathrm{Id})d_\vartheta/2$. Since $(1-\vartheta)\|x\|\le D+\|d_\vartheta\|$ and nonexpansiveness gives $\eta \tilde t\le \tilde t\|\Pi(\tilde f)\|\le D+(1+\|M\|)\|x\|$, we obtain $\mathcal H^2\le C(D^2+\|d_\vartheta\|^2)$. Averaging $W_{\rm aux}$ over both directions yields $\max_{\varsigma=\pm1}W_{\rm aux}(x_\varsigma^+,\vartheta \tilde t)\ge W_{\rm aux}(\bar y,\vartheta \tilde t)+\kappa\delta_{\rm dir}^2/2\ge\vartheta^2W_{\rm aux}(x,\tilde t)+c_0\mathcal H^2$ for some $c_0>0$.

For $\tilde t>0$, with $C_x,c_0$ fixed, choose $0<\delta<1-\vartheta$ satisfying $\delta C_x^2/2\le c_0/4$ and set $\omega_0=\vartheta+\delta$; for $\tilde t\equiv0$, take $0<\omega_0<\min\{1,\lambda_{\min}(M)\}$. For $\omega\in[\omega_0,1]$, define $W_\omega(x,\tilde t)=x^\top(M-\omega\mathrm{Id})x/2-K_1\tilde t^2$. Applying the projection inequality with comparison point $\omega x$ together with Young's inequality, we choose $K_1\ge K_0$ so that, uniformly in $\omega$,
\begin{equation*}
 W_\omega(\bar y,\vartheta \tilde t)-\omega^2W_\omega(x,\tilde t) \ge\tfrac12d_\omega^\top(M+\omega\mathrm{Id})d_\omega
       -\omega \tilde t\langle\bar f,d_\omega\rangle + K_1(\omega^2-\vartheta^2)\tilde t^2\ge \tilde t^2 .
\end{equation*}
Averaging $W_\omega$ over the same two directions yields, for some $c_2>0$,
$\max_{\varsigma=\pm1} W_\omega(x_\varsigma^+,\vartheta\tilde t) \ge\omega^2W_\omega(x,\tilde t)+\tilde t^2+\kappa\delta_{\rm dir}^2/2 \ge\omega^2W_\omega(x,\tilde t)+c_2\mathcal H^2$.

The set of $\omega\in[\omega_0,1]$ with $W_\omega\le0$ almost surely at events is closed by continuity and contains $1$ (since $W_1\le-U$); let $\omega_*$ be its minimum. When $\iota=0$, $W_{\omega_*}^+\ge\omega_*^2W_{\omega_*}$, so positivity after an event would persist until the next. Hence, at events, $W_{\omega_*}(x^+,\vartheta \tilde t)\le0$ almost surely and thus for both signs, yielding $W_{\omega_*}(x,\tilde t)\le-(c_2/\omega_*^2)\mathcal H^2\le-c_2\mathcal H^2$. By \eqref{eq:projected-length}, $W_{\omega_*-\epsilon}=W_{\omega_*}+\epsilon\|x\|^2/2\le(-c_2+C\epsilon)\mathcal H^2$, so minimality of $\omega_*$ forces $\omega_*=\omega_0$. If $\tilde t\equiv0$, $W_{\omega_0}\le0$ forces $x=0$ at events, whence $p'=Bx=0$ and $D=0$, contradicting $\mathcal H>0$.

It remains to consider the case $\tilde t>0$. Since $W_{\omega_0}(x_\varsigma^+,\vartheta \tilde t)\le0$, the choice of $\delta$ and Young's inequality yield $W_{\rm aux}(x_\varsigma^+,\vartheta \tilde t)\le(\delta/2)\|x_\varsigma^+\|^2+\vartheta \tilde t\langle\bar f,x_\varsigma^+\rangle+K_1\vartheta^2\tilde t^2\le(c_0/2)\mathcal H^2+C_{K_1}\tilde t^2$. Comparing the upper and lower bounds on the maximum over both signs gives $Z=W_{\rm aux}(x,\tilde t)/\tilde t^2\le C_{K_1}/\vartheta^2$ at events. By Lemma~\ref{lem:exit-limit}(iii), $(x/\tilde t,\tilde f)$ is stationary at event times, so $Z_*=\operatorname*{ess\,sup} Z_{n_i}\in\R$ is independent of $i$. Since $Z^+\ge Z$ whenever $\iota=0$, we have $Z_{n_i+1}\le Z_{n_{i+1}}\le Z_*$ almost surely, and hence at both support points, yielding
$Z_*\ge\max_{\varsigma=\pm1}W_{\rm aux}(x_\varsigma^+,\vartheta\tilde t)/(\vartheta^2\tilde t^2) \ge Z+c_0\mathcal H^2/(\vartheta^2\tilde t^2)\ge Z+c_0/\vartheta^2$. Taking essential suprema yields a contradiction.
\end{proof}

\subsection{Escape time at the activation scale}\label{subsec:critical-exit}

Let $\mathcal B^{\rm g}_k$ be as in Proposition~\ref{prop:exit-lower}, evaluated prior to testing the safeguard condition at step $k$. For $p>1$ and $I^c\ne\varnothing$, let $\gamma$ and $\chi$ be as in Section~\ref{subsec:activation-scale}.

\begin{theorem}[Matching logarithmic escape-time bounds]\label{thm:critical-exit}
Assume the hypotheses of Theorem~\ref{thm:exit} with $p>1$ and $I^c\ne\varnothing$, and fix $c_0>0$ and $r\in(0,r_*]$. There exist $A_1,c,C,\gamma_0>0$ such that, for every pair $(g,x^*)$ satisfying \eqref{eq:uniform-class}--\eqref{eq:hessian-window} with $0<\gamma\le\gamma_0$, the inequalities $A_1\gamma\le\mu^{\chi k}\le A_1\mu^{-\chi}\gamma$ admit an integer solution $k\ge1$.

For every such $k$ and every $x^k$ satisfying
\begin{equation}\label{eq:critical-entry}
 \mathcal B^{\rm g}_k\cap V=\varnothing,\qquad S(x^k)=I,\qquad \|x^k-x^*\|\le c_0\gamma,
\end{equation}
the following assertions hold.
\begin{assertions}
\item An event occurs at step $k$ with $c\gamma\le\|(y^k)_{I^c}\|\le C\gamma$ and $c\gamma\le D_k\le C\gamma^{1/\chi}$.
\item The escape time satisfies
\begin{equation}\label{eq:critical-time}
 T_V(k)\ge c\log(1/\gamma)\quad\text{on every path},\qquad
 \mathbb E[T_V(k)\mid\mathfrak F_k]\le C\log(1/\gamma).
\end{equation}
\end{assertions}
\end{theorem}
\begin{proof}
(i) With $c_-$ from \eqref{eq:critical-uniform}, choose $A_1>(1+Lc_0)/c_-$. For sufficiently small $\gamma>0$, the largest integer $k$ satisfying $\mu^{\chi k}\ge A_1\gamma$ is positive and satisfies both inequalities; for any such $k$, $t=\mu^k\asymp\gamma^{1/\chi}$, so $t,c_0\gamma\le r/2$ for sufficiently small $\gamma_0$. By \eqref{eq:critical-entry}, step $k$ is ordinary. For each $j\notin I$, \eqref{eq:critical-uniform} and the Lipschitz continuity of $\nabla g$ yield
$[c_-t^\chi-\gamma_j-Lc_0\gamma]_+\le|y_j^k|/\tau\le[c_+t^\chi-\gamma_j+Lc_0\gamma]_+$.
The upper bound is $O(\gamma)$ for every $j\notin I$, whereas for an index attaining $\gamma_j=\gamma$, the lower bound is at least $(c_-A_1-1-Lc_0)\gamma>0$; hence step $k$ is an event with $D_k\ge\|(y^k)_{I^c}\|\ge c\gamma$. Furthermore, by the proof of Theorem~\ref{thm:exit}, $D_k+t\le C(c_0\gamma+t)\le C'\gamma^{1/\chi}$.

(ii) Since $\Delta_{V,k}\ge r/2$, substituting $D_k+t\le C'\gamma^{1/\chi}$ into \eqref{eq:exit-lower} and $D_k\ge c\gamma$ into \eqref{eq:exit-mean} yields \eqref{eq:critical-time} for sufficiently small $\gamma_0$.
\end{proof}

\section{Saddle dynamics under directional bias}\label{subsec:biased}

The constants in Theorem~\ref{thm:exit} may depend on the perturbation distribution. Below, we establish conditions ensuring that a coordinate remains zero despite repeated trial activations; these conditions apply to nonlinear losses and require second derivatives only at $x^*$.

\subsection{Escape times from truncated cones}
Suppose that Assumption~\ref{ass:basic} and case~(i) or~(ii) of Theorem~\ref{thm:finite-boundary} hold. Let $x^*$ be a nonzero strict saddle point attaining equality in \eqref{eq:S2} at a unique index $j$. Set $I=S(x^*)$, $s_j=-\sgn\nabla_jg(x^*)$, $C_{jI}=-\tau s_j\nabla^2_{jI}g(x^*)$, and $A=\mathrm{Id}-\tau H_*$, and define $d(v)=\sqrt{\|(A-\mathrm{Id})v\|^2+[C_{jI}v]_+^2}$ for $v\in\R^I$.
Write $U$ for the spectral subspace of $A$ associated with eigenvalues greater than one and $\operatorname{dir}(v)=v/\|v\|$ for $v\ne0$. Let $\mathcal S_0$ be a compact subset of the unit sphere in $\R^I$ (with $\operatorname{int}\mathcal S_0$ taken relative to the unit sphere) and $\mathcal B\subseteq\overline B(0,R)$ a compact set of positive volume. Suppose $v_0\in\operatorname{int}\mathcal S_0$ satisfies $C_{jI}v_0>0$ and, for some $\mu<q_-<q_+<1$, every $v\in \mathcal S_0$ satisfies
\begin{subequations}\label{eq:direction-conditions}
\begin{align}
 &q_-<\|Av\|-d(v)/4\le\|Av\|+d(v)/4<q_+,\label{eq:dir-contract}\\
 &C_{jI}v\le0\ \Longrightarrow\ \operatorname{dir}(Av)\in\operatorname{int}\mathcal S_0,\label{eq:dir-quiet}\\
 &C_{jI}v\ge0\ \Longrightarrow\
 \begin{cases}
 C_{jI}v+d(v)s_j(\xi)_j/(4R)<0,\\
 \operatorname{dir}(Av+d(v)(\xi)_I/(4R))\in\operatorname{int}\mathcal S_0
 \end{cases}
 \quad(\xi\in\mathcal B),\label{eq:dir-bias}\\
 &\inf_{v'\in \mathcal S_0}\|P_Uv'\|\ge\eta_U>0 .\label{eq:dir-projection}
\end{align}
\end{subequations}
When $C_{jI}v=0$, the strict inequality and the interior conditions in \eqref{eq:dir-quiet}--\eqref{eq:dir-bias} hold simultaneously and persist under sufficiently small perturbations of $v$ and $\xi$.

Let $\psi$ be a smooth, compactly supported function equal to one near $x^*$ and zero near the origin, and define the perturbed loss and mixture distribution by
\begin{equation}\label{eq:margin-tilt}
 g_\gamma^{\rm loc}(x)=g(x)+\gamma s_jx_j\psi(x),\qquad
 \nu_\delta=(1-\delta)\nu_0+\delta\nu_1,\quad 0\le\delta\le1 .
\end{equation}
Assume both laws meet the sampling requirements of Algorithm~\ref{alg:erpr}, with $\nu_0(\mathcal B)=1$ and $\nu_1$ fulfilling \eqref{eq:entropy}.

The perturbation added to $g$ in \eqref{eq:margin-tilt} is linear near $x^*$; consequently, for small $\gamma\ge0$, $x^*$ remains stationary with the same $H_*$, while the slack in \eqref{eq:S2} at coordinate $j$ equals $\gamma$.

For $\varpi_0>0$ and $k_0\ge1$, initialize the iteration at step $k_0$ from $x^{k_0}=x^*+\varpi_0E_Iv_0$ with independent draws from $\nu_\delta$. Write $T_V=T_V(k_0)$, $\mathcal C_{\rm cone}=\{x^*+\varpi E_Iv:0<\varpi\le \varpi_0,\ v\in \mathcal S_0\}$, and $T_{\rm cone}=T_{\mathcal C_{\rm cone}}(k_0)$, and assume no safeguard step occurs in $\mathcal C_{\rm cone}$. In \eqref{eq:direction-time}, we adopt the convention $a/0=+\infty$ ($a>0$) and interpret $\gamma=\delta=0$ as $\mathbb E T_{\rm cone}=+\infty$.

\begin{theorem}[Escape from the truncated cone and saddle avoidance]\label{thm:angular}
Under the conditions of this subsection, including \eqref{eq:direction-conditions}--\eqref{eq:margin-tilt}, for every sufficiently small $\varpi_0>0$ and all sufficiently large $k_0$ depending on $\varpi_0$, there exists $\gamma_0\in(0,\varpi_0)$ such that, uniformly for $0\le\gamma\le\gamma_0$ and $0\le\delta\le1$,
\begin{equation}\label{eq:direction-time}
 \mathbb E T_{\rm cone}\asymp
 \min\{1+\log(\varpi_0/\gamma),\,1/\delta\}.
\end{equation}
If the density $\rho_{\nu_0}$ of $\nu_0$ satisfies \eqref{eq:entropy-integrability}, then
\begin{equation}\label{eq:direction-limit}
 \mathbb P_{\nu_\delta,g_\gamma^{\rm loc}}(x^k\to x^*)
 =\mathbf1_{\{\gamma=\delta=0\}} .
\end{equation}
\end{theorem}
\begin{proof}
The loss perturbation vanishes near the origin and has an $O(\gamma)$ Hessian globally, so Assumption~\ref{ass:basic} holds with $L+O(\gamma)<1/\tau$ for sufficiently small $\gamma$. Near $x^*$, only the $j$th gradient component shifts by $\gamma s_j$, leaving all other inactive inequalities strict.

Write $x=x^*+\varpi E_Iv$, $t=\mu^k$, and $D=D_k$ at step $k$. Both $y_I$ and $x_I^+$ retain the signs of $x_I^*$, whereas the strict inequalities in \eqref{eq:S2} outside $I\cup\{j\}$ and the bound $\tau\|e_k\|\le D/4$ force $y$ and $x^+$ to vanish there. On the stratum containing $x^*$, the threshold for coordinate $j$ at $t=0$ is constant; expanding the smooth trial terms with bounded $t$-derivatives therefore yields, uniformly for $v\in \mathcal S_0$,
\begin{subequations}\label{eq:direction-trial}
\begin{align}
 y_I-x_I^*&=\varpi Av+o(\varpi)+O(t),\label{eq:direction-trial-active}\\
 s_jy_j&=[\varpi C_{jI}v-\tau\gamma+o(\varpi)+O(t)]_+,\label{eq:direction-trial-row}\\
 \frac{D}{\varpi}&=\left(\|(A-\mathrm{Id})v\|^2+
             [C_{jI}v-\tau\gamma/\varpi]_+^2\right)^{1/2}+o(1)+O(t/\varpi).\label{eq:direction-trial-norm}
\end{align}
\end{subequations}
Since the limiting threshold is positive, the $j$th component of the thresholding input retains sign $s_j$ even after perturbation, and the error terms are uniform in $\gamma$ because the added loss term is locally linear. By \eqref{eq:direction-trial-norm}, $D/\varpi\le d(v)+o(1)+O(t/\varpi)$, so for sufficiently small $\varpi$ and $t/\varpi$, $\tau a_k=D/(4R)$ at events. Since $\tau\|(e_k)_I\|\le D/4$, compactness and \eqref{eq:dir-contract} yield, for $\varpi^+=\|x_I^+-x_I^*\|$ and every $\xi_k\in\operatorname{supp}\nu_\delta$,
\begin{equation}\label{eq:direction-shrink}
 q_-\varpi\le \varpi^+\le q_+\varpi,\qquad t^+/\varpi^+\le(\mu/q_-)t/\varpi .
\end{equation}
Thus both $\varpi$ and $t/\varpi$ decrease until escape; moreover, by \eqref{eq:direction-trial-row} and $C_{jI}v_0>0$, step $k_0$ is an event for sufficiently small $\gamma_0$.

For the lower bound, we claim that there exist $\epsilon>0$ and $M_1\ge1$ such that $x^+\in\mathcal C_{\rm cone}$ whenever $\varpi,t/\varpi\le\epsilon$, $\varpi\ge M_1\gamma$, and (at events) $\xi\in\mathcal B$. Suppose to the contrary that this fails along a sequence with $\varpi,t/\varpi,\gamma/\varpi\to0$. By compactness, pass to a subsequence with fixed event indicator and limits $v\in \mathcal S_0$ and (at events) $\xi\in\mathcal B$. At unperturbed steps, \eqref{eq:direction-trial-row} implies $C_{jI}v\le0$, so $\operatorname{dir}(Av)\in\operatorname{int}\mathcal S_0$ by \eqref{eq:dir-quiet}; at events, \eqref{eq:direction-trial-row}--\eqref{eq:direction-trial-norm} yield $C_{jI}v\ge0$ and $D/\varpi\to d(v)$, so \eqref{eq:dir-bias} gives $C_{jI}v+d(v)s_j(\xi)_j/(4R)<0$ and a limiting direction in $\operatorname{int}\mathcal S_0$. In either case, $x_j^+=0$ and \eqref{eq:direction-shrink} gives $0<\varpi^+\le \varpi_0$, a contradiction.

Choose $\varpi_0,\mu^{k_0}/\varpi_0\le\epsilon$. When $\gamma=\delta=0$, every sequence of perturbations in $\mathcal B$ keeps the iterates in $\mathcal C_{\rm cone}$ and yields geometric convergence to $x^*$. For $\gamma_0\le \varpi_0/M_1$, let $N(\gamma)$ be the largest integer $l\ge0$ with $q_-^l\varpi_0\ge M_1\gamma$ (setting $N(0)=\infty$). By \eqref{eq:direction-shrink}, drawing from the $\nu_0$ component of the mixture at each of the first $l\le N(\gamma)$ steps keeps the iterates inside $\mathcal C_{\rm cone}$ through step $k_0+l$, so $\mathbb P(T_{\rm cone}>l)\ge(1-\delta)^l$ by independence. Since $\sum_{l=0}^{N(\gamma)}(1-\delta)^l\asymp\min\{1+N(\gamma),1/\delta\}$ and $1+N(\gamma)\asymp1+\log(\varpi_0/\gamma)$, the lower bound in \eqref{eq:direction-time} follows; for any neighborhood $V\supseteq\mathcal C_{\rm cone}$, $T_V\ge T_{\rm cone}$ implies the same lower bound for $\mathbb E T_V$.

To establish the upper bound in \eqref{eq:direction-time}, fix $1<\lambda_0<\lambda_{\min}(A|_U)$. By \eqref{eq:dir-projection} and \eqref{eq:direction-trial-active}, $\|P_U(x_I^+-x_I^*)\|\ge\lambda_0\|P_U(x_I-x_I^*)\|$ at unperturbed steps for sufficiently small $\varpi$ and $t/\varpi$. Since $l$ consecutive unperturbed steps inside $\mathcal C_{\rm cone}$ require $\eta_U\lambda_0^l\le q_+^l$, in every block of a fixed length $L_{\rm blk}$, either an event occurs or the iterate exits $\mathcal C_{\rm cone}$. At an event $k$, $s_j\xi_{k,j}\ge0$ implies $x_j^{k+1}\ne0$ and hence $x^{k+1}\notin\mathcal C_{\rm cone}$; this sign event has conditional probability at least $\delta p_0$, where $p_0=\nu_1\{\xi:s_j(\xi)_j\ge0\}>0$ by the directional condition on the coordinate axis. Hence $\mathbb P(T_{\rm cone}>lL_{\rm blk})\le(1-\delta p_0)^l$, yielding the $O(1/\delta)$ bound for $\delta>0$.

For $\gamma>0$, \eqref{eq:direction-trial-row} yields $s_jy_j\le[C\varpi-\tau\gamma]_+$, so by \eqref{eq:direction-shrink}, within $O(1+\log(\varpi_0/\gamma))$ steps either the iterates exit the cone or $\varpi\le\tau\gamma/(2C)$, after which no further step in the cone can be an event and escape occurs within $L_{\rm blk}$ steps.

By the induction in Theorem~\ref{thm:layered}, randomization at $k_0$ ensures absolute continuity on nonzero strata from $k_0+1$ onward, so Theorem~\ref{thm:saddle}(i) applies when $\gamma>0$. For $\delta>0$ and $\rho_{\nu_0}$ satisfying \eqref{eq:entropy-integrability}, the mixture satisfies \eqref{eq:entropy} by the convexity of $s\log^+s$ and the directional condition for $\nu_1$, and applying the argument of Theorem~\ref{thm:finite-boundary} from $k_0$ onward yields \eqref{eq:direction-limit}.
\end{proof}

\subsection{Nonuniformity of mean escape times}\label{subsec:strict-comparison}
For $\nu_0$ as in Algorithm~\ref{alg:erpr}, let $\nu_{\rm rot}$ denote its rotational average and take $\nu_1=\nu_{\rm rot}$ in \eqref{eq:margin-tilt}; then all $\nu_\delta$ share the same radial law, and at every positive radius in its support, $\operatorname{supp}\nu_{\rm rot}$ contains the entire sphere. If $\rho_{\nu_0}$ satisfies \eqref{eq:entropy-integrability}, Jensen's inequality and rotational invariance imply \eqref{eq:entropy-integrability} for every mixture and hence \eqref{eq:entropy} for every $\delta>0$.

\begin{corollary}\label{cor:strict-comparison}
In the setting of Theorem~\ref{thm:angular}, assume $\rho_{\nu_0}$ satisfies \eqref{eq:entropy-integrability}. There exist a ball $V=B(x^*,r)$ with $\psi\equiv1$ on $V$, a common initial state $x^{k_0}$ at iteration $k_0$, $0<\gamma_0<\varpi_0<r$, and $c>0$ such that, if the safeguard cannot be applied in $V$, ERPR almost surely avoids $x^*$ under both $\nu_0$ and $\nu_{1/2}$ for $0<\gamma\le\gamma_0$ and
\begin{equation}\label{eq:strict-comparison}
 \sup_{0<\gamma\le\gamma_0}\mathbb E_{\nu_{1/2},g_\gamma^{\rm loc}}T_V<\infty,\quad
 \mathbb E_{\nu_0,g_\gamma^{\rm loc}}T_V\ge c\bigl(1+\log(\varpi_0/\gamma)\bigr)\to\infty
 \ (\gamma\downarrow0).
\end{equation}
Step $k_0$ is an event with the same $D_{k_0}\asymp \varpi_0$ under both laws, uniformly in $\gamma$.
\end{corollary}
\begin{proof}
Applying Theorem~\ref{thm:exit} to $\nu_{1/2}$ (which satisfies \eqref{eq:entropy}) with Lipschitz constant $L'<1/\tau$, choose $r$ satisfying \eqref{eq:hessian-window} with $\psi=1$ on $B(x^*,2r)$, and then $\varpi_0<r$ and $k_0$ as in Theorem~\ref{thm:angular} with $\mu^{k_0}\le r$. Both $\nabla^2 g_\gamma^{\rm loc}$ on $V$ and $H_*$ are independent of $\gamma$. Since $C_{jI}v_0>0$, decreasing $\gamma_0$ ensures $y_j^{k_0}\ne0$; combining \eqref{eq:direction-shrink} and Proposition~\ref{prop:onestep}(i) gives $(1-q_+)\varpi_0\le\|x^{k_0+1}-x^{k_0}\|\le5D_{k_0}/4$, while \eqref{eq:direction-trial-norm} yields $D_{k_0}=O(\varpi_0)$. Using \eqref{eq:exit-mean} for $\nu_{1/2}$ and $T_V\ge T_{\rm cone}$ with \eqref{eq:direction-time} for $\nu_0$ yields \eqref{eq:strict-comparison}; both almost sure avoidance claims follow from \eqref{eq:direction-limit}.
\end{proof}

In \eqref{eq:strict-comparison}, $D_{k_0}$ remains bounded away from zero. For $p>1$, Theorem~\ref{thm:critical-exit} also applies to this family of losses under $\nu_{1/2}$ whenever $A_1\gamma\le\mu^{\chi k}\le A_1\mu^{-\chi}\gamma$ and $x^k$ satisfies \eqref{eq:critical-entry}; in that regime, the logarithmic lower bound stems from the decay of $D_k$ and $\mu^k$ as $\gamma\downarrow0$.

When $\gamma=0$ in Theorem~\ref{thm:angular} and $V\supseteq\mathcal C_{\rm cone}$, we have $\mathbb P(T_V>l)\ge(1-\delta)^l$ for every integer $l\ge0$, so an exponential tail bound $\mathbb P(T_V>l)\le Ce^{-cl}$ with $C<\infty$ requires $c\le-\log(1-\delta)$ for $0<\delta<1$. Note that the upper bound in \eqref{eq:direction-time} pertains only to $\mathbb E T_{\rm cone}$, since exiting the cone need not entail leaving $V$.

\subsection{Failure of almost sure saddle avoidance}\label{subsec:angular-start}
\begin{figure}[H]
\centering
\includegraphics[width=0.80\linewidth]{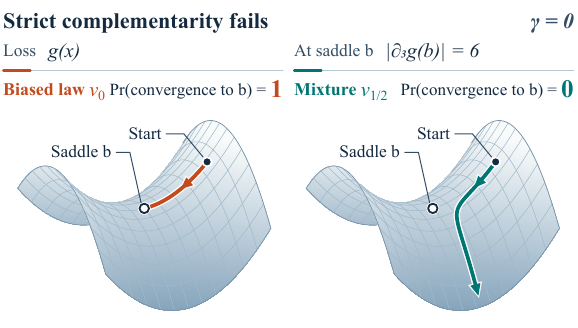}
\caption{ERPR paths from $x_{\rm ref}$ projected onto the graph of $F$ restricted to $x_3=0$.}
\label{fig:biased-paths}
\end{figure}

Let $\nu_\delta$ be as in Section~\ref{subsec:strict-comparison}. Proposition~\ref{prop:biased} shows that Theorem~\ref{thm:finite-boundary} can fail without \eqref{eq:entropy-direction} even for strongly convex quadratics and bounded densities; in Figure~\ref{fig:biased-paths}, the paths for $\delta=0$ and $\delta=1/2$ share the same sequence of radii $\|\xi_k\|$.

\begin{proposition}\label{prop:biased}
There exist a strongly convex quadratic loss $g$ on $\R^3$, admissible ERPR parameters, and a law $\nu_0$ with bounded density such that $F$ has a nonzero strict saddle point $b$ with nonsingular restricted Hessian, and for all $x^0$ in a common nonempty open set and all $0\le\delta\le1$, $\mathbb P_{\nu_\delta}(x^k\to b)=\mathbf1_{\{\delta=0\}}$.
The common radial law is supported away from zero, and under $\nu_0$, both events and unperturbed steps occur infinitely often almost surely.
\end{proposition}
\begin{proof}
Take $\varphi(t)=t$, $p=2$, $\alpha=1/2$, $\lambda=6$, $a=(4,-3,0)^\top/5$, $b=(3,4,0)^\top/5$, and $P=[a,b,\mathbf e_3]$. Set
\begin{equation*}
 Q=P\begin{pmatrix}2&0&-1\\0&1&1/20\\-1&1/20&3\end{pmatrix}P^\top,\qquad
 g(x)=\tfrac12(x-b)^\top Q(x-b)+(3b-6\mathbf1)^\top(x-b).
\end{equation*}
Then $0\prec Q\prec5\mathrm{Id}$, and $b$ is stationary with equality in \eqref{eq:S2} at the third coordinate and restricted Hessian $\Diag(-1,1)$ in the basis $(a,b)$.

Set $L=5$, $\tau=0.01$, $\mu=1/2$, $R=1$, $\hat\eps=10^{-10}\mathbf1$, and $\sigma=5\cdot10^{-5}$. Under $\nu_0$, $P^\top\xi_k$ is uniform on $(-0.65,0,-0.65)^\top+[-0.01,0.01]^3$. For $s=10^{-10}2^{-k}$, let $\mathcal B_k$ consist of all points $x=b+ua+vb$ satisfying
\begin{equation}\label{eq:trap-band}
 0<v\le1.5\cdot10^{-4},\qquad 0.03\le\frac{u}{v}\le0.065,\qquad \frac{s}{v}\le10^{-5}.
\end{equation}
On $\mathcal B_k$, the safeguard cannot trigger, and setting $\rho=u/v$ yields by direct substitution
\begin{equation}\label{eq:trap-trial}
 P^\top(y-x)=\tau v(\rho+\eta_1,-1+\eta_2,[\rho-0.05+\eta_3]_+)^\top,
\end{equation}
where $\|\eta\|_\infty<0.001$ and $\eta_3=3s/(v\|x+s\mathbf1\|)$.

Set $v_{\rm ref}=10^{-4}$ and $x_{\rm ref}=b+v_{\rm ref}(b+0.05a)$. For $x^0=x_{\rm ref}$ and every $\xi_0\in\operatorname{supp}\nu_0$, we have $|z_3^0+\tau a_0\xi_{0,3}|<\tau\lambda w_3^0$. Thus $x_3^1=0$. Moreover, \eqref{eq:trap-band} holds strictly at $x^1$ for $k=1$, and $v_1:=b^\top(x^1-b)>v_{\rm ref}/2$. By continuity and compactness, these inequalities persist on an open neighborhood of $x_{\rm ref}$.

Under $\nu_0$, at ordinary steps in $\mathcal B_k$, \eqref{eq:trap-trial} and the $P^\top\xi_k$ bounds yield $x_3^+=0$ and $0.9899\le v^+/v\le0.9901$. Moreover, the ratio $\rho$ increases at unperturbed steps ($\rho\le0.05$) and decreases at events ($\rho>0.049$), with $10^{-4}<|\rho^+-\rho|<0.002$, so $x^{k+1}\in\mathcal B_{k+1}$ by \eqref{eq:trap-band}. Since $\rho$ stays bounded and $|\rho^+-\rho|>10^{-4}$, both step types occur infinitely often, while the bound $v^+\le0.9901v$ yields geometric convergence to $b$.

For $\delta>0$, rotational averaging as in Section~\ref{subsec:strict-comparison} gives \eqref{eq:entropy}, so Theorem~\ref{thm:finite-boundary} applies.
\end{proof}

Take $I=\{1,2\}$. In the basis $(a_I,b_I)$, $A$ and $C_{3I}$ are $\Diag(1.01,0.99)$ and $0.01(1,-0.05)$, with $s_3=1$. Setting $\widehat v(\rho)=(\rho a_I+b_I)/\sqrt{1+\rho^2}$, $\mathcal S_0=\{\widehat v(\rho):0.03\le \rho\le0.065\}$, and $\mathcal B=\operatorname{supp}\nu_0$, direct substitution for $\rho\le0.05$ and $\rho\ge0.05$ verifies \eqref{eq:direction-conditions} with $q_-=0.98$, $q_+=0.995$, and $\eta_U=0.029$, while $\widehat v(0.06)\in\operatorname{int}\mathcal S_0$ satisfies $C_{3I}\widehat v(0.06)>0$.

For $g_\gamma(x)=g(x)+\gamma x_3$ ($\gamma>0$ small), $\nu_0$ and $\nu_{1/2}$ almost surely avoid $b$ from a common open set; Corollary~\ref{cor:initial-comparison} compares escape times from a ball centered at $b$.

\section{Support identification and second-order properties}\label{subsec:subquadratic}
Under the hypotheses of Theorem~\ref{thm:subquadratic}, including \eqref{eq:singular}--\eqref{eq:marginal-signs}, any trajectory converging to a nonzero stationary point $x^*$ almost surely identifies its support and signs in finitely many steps; when SC fails, we also bound the smallest eigenvalue of the restricted Hessian $H_*$.

\subsection{Finite identification under unbounded curvature}\label{subsec:singular-id}
For $p>1$ and $\ell<\infty$, set $c_{\varphi,p}(s)=c_\varphi(s)+s^{p-2}$ and $K_q(s)=s^{1-q}c_{\varphi,p}(s)$. Suppose that for some $q\in(0,1)$, $C_*\ge1$, and $s_0>0$,
\begin{equation}\label{eq:singular}
 K_q(v)\le C_*K_q(u)\qquad(0<u\le v\le s_0).
\end{equation}
Thus $K_q\ge K_q(s_0)/C_*>0$ near zero. When $1<p<2$, taking $q=p-1$ yields $K_q=1+G$ and $C_*=1$ by Assumption~\ref{ass:basic}(iii); when $p\ge2$, the function $s/(1+s^a)^{1/a}$ ($0<a<1$) satisfies $c_\varphi(s)=(1+a)s^{a-1}(1+s^a)^{-2-1/a}$, has nonincreasing $G$, and obeys $K_a(s)\to1+a$. Hence \eqref{eq:singular} holds with $q=a$, yet this bounded penalty alone cannot make $F$ level-bounded.

We also consider the coordinatewise sign condition
\begin{equation}\label{eq:marginal-signs}
 \mathbb P(\xi_{0,i}>0)>0,\qquad \mathbb P(\xi_{0,i}<0)>0
 \qquad(i=1,\ldots,n).
\end{equation}

\begin{theorem}[Finite identification]\label{thm:subquadratic}
Let $p>1$ and $\ell<\infty$, and suppose that Assumption~\ref{ass:basic} and \eqref{eq:singular}--\eqref{eq:marginal-signs} hold. Almost surely, if ERPR converges to a nonzero stationary point $x^*$, then only finitely many steps are randomized, $\sgn(x^k)=\sgn(x^*)$ eventually, and $H_*\succeq0$.
\end{theorem}
\begin{proof}
Consider a trajectory converging to such an $x^*$. Set $I=S(x^*)$, $W=\{i\notin I:|\nabla_i g(x^*)|=\lambda\ell\}$, and $s_i=-\sgn(\nabla_i g(x^*))$ for $i\in W$, and write $r_k=D_k+t_k$ (suppressing $k$ and using $+$ for $k+1$). Eventually every step is ordinary and $3D/4\le\|x^+-x\|\to0$, so $r\to0$. By Proposition~\ref{prop:subdiff}(i) and the thresholding update, $x^k,y^k,x^{k+1}$ eventually vanish outside $I\cup W$ and maintain fixed signs on $I$; for $i\in W$, both thresholding inputs tend to $\tau\lambda\ell s_i$, so nonzero outputs carry sign $s_i$, and all subsequent events are trial activations in $W$.

Set $\beta=(1-\mu)\hat\eps$, $N=N_k=\||x|+t\hat\eps\|_p$, and $b_{\mathrm{w}}(u,N)=\tau\lambda[\alpha\varphi'(N)(u/N)^{p-1}-\varphi'(u)]$. On $W$, let $v_i=s_ix_i$, $u_i=v_i+t\hat\eps_i$, and $\pi_i=\pi_{k,i}=v_i-\tau s_i\nabla_i g(x)+b_{\mathrm{w}}(u_i,N)$, so that $s_iy_i=[\pi_i]_+$ and $v_i^+=[\pi_i+\eta_i]_+$ with $\eta_i=\tau a_ks_i\xi_{k,i}$ and $\|\eta_W\|\le D/4$. Since $N$ stays in a compact subinterval of $(0,\infty)$, $\partial_N b_{\mathrm{w}}$ is bounded and we obtain the uniform estimate
\begin{equation}\label{eq:subq-derivative}
 \partial_u b_{\mathrm{w}}=\tau\lambda\left[c_\varphi(u)+
 \frac{\alpha(p-1)\varphi'(N)}{N^{p-1}}u^{p-2}\right]
 \asymp u^{q-1}K_q(u).
\end{equation}

We first show that for each fixed $\delta>0$ and all sufficiently large $k$, no $j\in W$ satisfies
\begin{equation}\label{eq:subq-growth}
 v_j\le r,\qquad u_j^+-u_j=v_j^+-v_j-\beta_jt\ge\delta r .
\end{equation}
Indeed, $u_j,u_j^+\le C_u r$ (fixed $C_u$) and $|N^+-N|=O(r)$; integrating \eqref{eq:subq-derivative} via $K_q(u)\ge K_q(C_u r)/C_*$ gives
$\pi_j^+-\pi_j\ge c\delta\Psi_q(r)-Cr$, where $\Psi_q(r)=r^qK_q(C_u r)$ obeys $\Psi_q(r)/r\to\infty$.
Since $\pi_j=v_j^+-\eta_j$, $D^+\ge[\pi_j^+]_+-v_j^+\ge c_\delta \Psi_q(r)$.

Fix $q<q_{\rm split}<1$. Whenever $v_i^+>r^{q_{\rm split}}$ on $W$, eventually $u_i,u_i^+\ge r^{q_{\rm split}}/2>C_u r$, so \eqref{eq:singular} and \eqref{eq:subq-derivative} yield $|[\pi_i^+]_+-v_i^+|\le Cr^{1+q_{\rm split}(q-1)}K_q(C_u r)+Cr=o(\Psi_q(r))$. For the remaining indices in $W$, negative trial increments have magnitude at most $r^{q_{\rm split}}=o(\Psi_q(r))$, while trial increments on $I$ are $O(r)$ by local Lipschitz continuity and $\|x^+-y\|\le D/4$. Hence the vector of positive parts of the trial increments over $i\in W$ with $v_i^+\le r^{q_{\rm split}}$ has norm at least $(1-o(1))D^+$; after a perturbation of size at most $D^+/4$, at least one such coordinate increases by at least $D^+/(2\sqrt n)$. Since $v_i^+,t^+=o(D^+)$ there, \eqref{eq:subq-growth} holds at the next step with $\delta_0=1/(8\sqrt n)$ and $r^+\ge2r$. For all sufficiently large $k$, these estimates hold for both $\delta$ and $\delta_0$, so iterating $r_{k+1}\ge2r_k$ contradicts $r_k\to0$.

At each ordinary step with a trial activation, set $j=\min(S(y^k)\setminus S(x^k))$ prior to sampling. By \eqref{eq:marginal-signs}, $\sgn(y_j)\xi_{k,j}\ge c_{\nu}$ with conditional probability at least $p_\nu$ for fixed $c_{\nu},p_\nu>0$; whenever $C_1t<D\le4R\tau\sigma$, this yields $|x_j^+|\ge c_{\nu}D/(4R)\ge\beta_jt+\delta r$ for sufficiently large fixed $C_1$ and some $\delta>0$. Since both the trial activation and the bounds on $D$ are $\mathfrak F_k$-measurable, the conditional Borel--Cantelli lemma implies that, almost surely, infinitely many such activations force this lower bound on $|x_j^+|$ to occur infinitely often---contradicting the exclusion of \eqref{eq:subq-growth} on paths converging to a nonzero stationary point. Recalling that $\iota_k$ denotes the event indicator and that $D_k\to0$, the preceding argument together with the perturbation bound at ordinary steps yields, almost surely on these paths and for all sufficiently large $k$,
\begin{equation}\label{eq:subq-small}
 4\tau\|e_k\|\le\iota_k D_k\le C_1t_k.
\end{equation}

At any ordinary step with a trial activation, let $\mathcal A_k$ denote the event that $\big||x_i^+|-\beta_it\big|\ge\epsilon t$ for every $i$ with $x_i=0$; we claim that $\mathbb P(\mathcal A_k\mid\mathfrak F_k)\ge1/2$ for sufficiently small $0<\epsilon<\min_i\beta_i/2$. Indeed, $D\le c_0t$ suffices for small $c_0$ since $\|x^+-x\|\le5D/4$, and otherwise $\tau a_k\ge t\min\{\tau\sigma,c_0/(4R)\}$; because the excluded interval for $|x_i^+|$ avoids zero, its preimage lies in two $\xi_{k,i}$-intervals of length $O(\epsilon)$, so absolute continuity and a union bound establish the claim.
Group ordinary steps with trial activations into blocks of $m=(n+1)^2$, counting simultaneous activations once. By successive conditioning (allowing infinite next activation times), the probability that $l$ consecutive blocks from any fixed block are complete and each violates $\mathcal A_k$ is at most $(1-2^{-m})^l$; hence, almost surely, infinitely many activations yield infinitely many complete blocks with $\mathcal A_k$ throughout.

At each trial activation in such a block starting sufficiently late, every $i\in W$ with $v_i=0$ satisfies $v_i^+\le(\beta_i-\epsilon)t$, since $v_i^+\ge(\beta_i+\epsilon)t$ together with \eqref{eq:subq-small} would trigger \eqref{eq:subq-growth}. Thus $u_i^+\le u_i-\epsilon t$ with $u_i=O(t)$, whence \eqref{eq:subq-derivative} yields $\pi_i^+\le \pi_i-c_\epsilon t^q+O(t)$. Since $\pi_i\le D=O(t)$ and $\eta_i^+=O(t)$, $v_i^{++}=0$ even if the perturbation alone made $x_i^{k+1}$ nonzero.

For a block starting at $s$, set $J_k=\{i\in W:v_i^l>0\ \text{for }s\le l\le k\}$ and partition the block into intervals ending just after each trial activation. The nested $J_k$ shrink in at most $n$ intervals, leaving at most $n+1$ groups; since $m-n>n(n+1)$, one group has at least $n+1$ intervals and thus two activations of some $j$ at $k_1<k_2$. Write $J_+=J_{k_1}=\cdots=J_{k_2+1}$. For $i\in W\setminus J_+$ and $k_1\le k\le k_2+1$, the two-step estimate forces $v_i^{k-1}=0$ whenever $v_i^k>0$, so $v_i^k=O(t_{k-1})=O(t_k)$ by \eqref{eq:subq-small}.

Set $d_{k,I}=x_I^{k+1}-x_I^k$, $V_k=v_{J_+}^{k+1}-v_{J_+}^k$, and $A=\mathrm{Id}-\tau H_*\succ0$; both increments are $O(t_k)$ at $k_1$ and $k_2$. Given $0<\omega<1$, for all sufficiently large $s$ and $k_1\le k<k_2$, we obtain, with $C$ independent of $\omega$,
\begin{equation}\label{eq:subq-twoends}
 \|d_{k+1,I}-Ad_{k,I}\|\le\omega\|d_{k,I}\|+C(\|V_k\|+t_k),\qquad
 \|V_k\|\le Ct_k+\omega(\|d_{k,I}\|+\|V_{k+1}\|).
\end{equation}
Indeed, for the difference of consecutive updates on $I$, the Jacobian with respect to $x_I$ converges to $A$, mixed derivatives remain bounded, and the remaining coordinates and perturbations contribute $O(t_k)$. The second bound in \eqref{eq:subq-twoends} is trivial if $J_+=\varnothing$. Otherwise, the sign-transformed coordinates on $J_+$ stay positive. Taking divided differences of $b_{\mathrm{w}}$ in $u$ yields a diagonal matrix $\Lambda_k$ with $\lambda_{\min}(\Lambda_k)\to\infty$ by \eqref{eq:subq-derivative}, and since $\partial_N b_{\mathrm{w}}$ is bounded, we obtain $V_{k+1}=\Lambda_k(V_k-t_k\beta_{J_+})+O(\|d_{k,I}\|+\|V_k\|+t_k)$.
Since $\|\Lambda_k^{-1}\|\to0$, we multiply by $\Lambda_k^{-1}$ and absorb the $\|V_k\|$ term into the left-hand side to obtain the second bound.

Let $P_{<1},P_{\ge1}$ be the orthogonal spectral projections of $A$ associated with $(-\infty,1)$ and $[1,\infty)$, respectively. Let $\rho_{\rm s}=\|AP_{<1}\|$ be the largest eigenvalue of $A$ below $1$ (or $0$ if none exists). Fix $\max\{\rho_{\rm s},\mu\}<\theta<1$. Let $M_d,M_V$ be the respective maxima of $\theta^{k_1-k}\|d_{k,I}\|$ and $\theta^{k_1-k}\|V_k\|$ on $[k_1,k_2]$. Since $\|A^jP_{<1}\|\le\rho_{\rm s}^j$ and $\|A^{-j}P_{\ge1}\|\le1$ for $j\ge1$, summing the first bound in \eqref{eq:subq-twoends} forward on $\operatorname{ran}P_{<1}$ and backward on $\operatorname{ran}P_{\ge1}$ gives geometric ratios $\rho_{\rm s}/\theta$ and $\theta$. Using the endpoint bounds and $\theta^{k_1-k_2}t_{k_2}\le t_{k_1}$ yields $M_d\le C_\theta(t_{k_1}+\omega M_d+M_V)$ and $M_V\le Ct_{k_1}+\omega(M_d+M_V)$.
For small $\omega$, $M_d+M_V\le Ct_{k_1}$ uniformly in $k_2-k_1$. Summing and using the bounds on $W\setminus J_+$ gives $\|x^{k_2}-x^{k_1}\|+|N_{k_2}-N_{k_1}|\le Ct_{k_1}$. Since $x_j^{k_1}=x_j^{k_2}=0$, $0<\pi_{k_1,j}\le C_1t_{k_1}$, and $t_{k_2}\le\mu t_{k_1}$, integrating \eqref{eq:subq-derivative} from $t_{k_2}\hat\eps_j$ to $t_{k_1}\hat\eps_j$ (using Lipschitz continuity of $\nabla g$ and boundedness of $\partial_N b_{\mathrm{w}}$) yields $\pi_{k_2,j}\le \pi_{k_1,j}-ct_{k_1}^q+Ct_{k_1}<0$, contradicting $\pi_{k_2,j}>0$. Thus almost surely only finitely many steps are randomized.

By Lemma~\ref{lem:nonevent}, eventually $x^k\in\mathcal F_{J,\varsigma}$ for some $J\supseteq I$. Consider $T_k$ from the proof of Theorem~\ref{thm:saddle}(i) with $J$ replacing $I$; when $J=I$, the same cone argument excludes $\lambda_{\min}(H_*)<0$ almost surely.
When $J\ne I$, let $V_{\mathrm{loc}}=\overline B(x_J^*,r_{\mathrm{loc}})\cap\overline{O(J,\varsigma)}$ and write $DT_k=\left(\begin{smallmatrix}A_k&B_k\\B_k^\top&C_k\end{smallmatrix}\right)$ in the splitting $(I,J\setminus I)$. By Lemma~\ref{lem:concave}(ii), $A_k$ and $B_k$ remain bounded, while $C_k$ is a bounded perturbation of a diagonal matrix with entries comparable to $c_{\varphi,p}(|x_i|+\eps_i^k)$. By \eqref{eq:singular}, for sufficiently small $r_{\mathrm{loc}}$ and large $k$, $C_k\succeq M\mathrm{Id}$ with $M>1+\sup\|A_k\|+2\sup\|B_k\|$; these bounds persist under segment averages, so the cone $\|\Delta x_{J\setminus I}\|>\|\Delta x_I\|$ is invariant with uniform expansion in the $J\setminus I$ component. As in the proof of Lemma~\ref{lem:cone}, for all sufficiently large $K$, $N_K(V_{\mathrm{loc}})$ is a $1$-Lipschitz graph over a subset of $\R^I$ and hence null. A countable subcover as in Theorem~\ref{thm:saddle}(ii) and Theorem~\ref{thm:layered} applied to each $N_K(V_{\mathrm{loc}})\cap O(J,\varsigma)$ finish the proof.
\end{proof}

\subsection{Spectral bounds and local minimality}\label{subsec:selection}
In this subsection, we show the spectral bounds and local minimality for \eqref{eq:P}.
\begin{theorem}[Saddle avoidance and second-order properties]\label{cor:second-order}
Let Assumption~\ref{ass:basic} hold.
\begin{assertions}
\item Let $\varphi(t)=t$ and fix an admissible $p\ge1$. Assume \eqref{eq:marginal-signs} if $1<p<2$ and \eqref{eq:entropy} otherwise. Then ERPR almost surely avoids every nonzero strict saddle point.
\item Under Assumptions~\ref{ass:level} and~\ref{ass:def}, ERPR converges with finite length to a stationary point $x^*$; if $x^*\ne0$, almost surely $H_*\succeq0$ when SC holds or Theorem~\ref{thm:finite-boundary} or~\ref{thm:subquadratic} applies.
\end{assertions}
\end{theorem}
\begin{proof}
(i) The claim follows from Theorem~\ref{thm:subquadratic} with $q=p-1$ when $1<p<2$, and from Theorem~\ref{thm:finite-boundary} otherwise. Condition \eqref{eq:entropy} suffices for every admissible $p$, since neighborhoods of the two support points on each axis in \eqref{eq:entropy-direction} imply \eqref{eq:marginal-signs}.

(ii) Theorems~\ref{thm:nonlip-length} and~\ref{thm:lip-length} establish convergence and finite length. If $x^*\ne0$, then $H_*\succeq0$ almost surely by Theorem~\ref{thm:saddle}(i) under SC, and by Theorems~\ref{thm:finite-boundary} and~\ref{thm:subquadratic} under their respective hypotheses. When $\ell=\infty$, every nonzero stationary point satisfies SC by Proposition~\ref{prop:subdiff}(i), whereas if $\ell=\infty$ and $x^*=0$, Theorem~\ref{thm:nonlip-length}(ii) yields local minimality (strict when $\alpha<1$).
\end{proof}

Under the assumptions of Theorem~\ref{cor:second-order}(ii), suppose every nonzero stationary point satisfies SC and is either a local minimizer or a strict saddle point, and when $\alpha<1$, assume further that SC holds at the origin whenever it is stationary; then the limit is almost surely a local minimizer by part~(ii) and Proposition~\ref{thm:second-order}(iii).

Under Assumptions~\ref{ass:level} and~\ref{ass:def}, if Theorem~\ref{thm:finite-boundary} or~\ref{thm:subquadratic} applies and each stationary point is a local minimizer or a nonzero strict saddle, the limit is almost surely a local minimizer.

Suppose Assumption~\ref{ass:basic} holds with $p>1$, $\ell<\infty$, and \eqref{eq:singular}; then every nonzero local minimizer satisfies SC. Indeed, let $x^*\ne0$ be stationary and violate SC; choose $j\notin S(x^*)$ with $|\nabla_jg(x^*)|=\lambda\ell$ and $s=-\sgn(\nabla_jg(x^*))$. Integrating \eqref{eq:subq-derivative} at fixed $N$ on $[0,v]$ yields $\Delta_N(v)=\ell-\varphi'(v)+\alpha\varphi'(N)(v/N)^{p-1}\ge c v^q$ for small $v>0$, uniformly in $N$ near $\|x^*\|_p$.
Since $\frac{d}{dv}f(x^*+vs\mathbf e_j)=\ell-\Delta_N(v)$ for $N=\|x^*+vs\mathbf e_j\|_p$, we obtain
$F(x^*+ts\mathbf e_j)-F(x^*)\le Lt^2/2-\lambda ct^{1+q}/(1+q)<0$
for small $t>0$. Hence, by Proposition~\ref{thm:second-order}, a nonzero stationary point with nonsingular $H_*$ is a (strict) local minimizer if and only if SC holds and $H_*\succ0$.

\begin{theorem}[Spectral bound]\label{thm:selection}
Suppose Assumption~\ref{ass:basic} holds with $p>1$ and $\ell<\infty$. Fix $q\in(0,1)$ satisfying \eqref{eq:singular} and assume \eqref{eq:marginal-signs}. Almost surely, if ERPR converges to a nonzero stationary point $x^*$ violating SC, then
\begin{equation}\label{eq:selection}
  0\le\lambda_{\min}(H_*)\le\frac{1-\mu^q}{\tau}.
\end{equation}
Almost surely, if ERPR converges to a nonzero stationary point with $\lambda_{\min}(H_*)>(1-\mu^q)/\tau$, then the limit is a strict local minimizer.
\end{theorem}
\begin{proof}
Suppose SC fails at $x^*$, and choose $j\notin S(x^*)$ attaining equality in \eqref{eq:S2}. By Theorem~\ref{thm:subquadratic}, almost surely $H_*\succeq0$ and $x_j^k=y_j^k=0$ eventually. With $N_k=\||x^k|+\eps^k\|_p$, the threshold condition yields
$L\|x^k-x^*\|\ge\lambda\ell-|\nabla_jg(x^k)| \ge\lambda\Delta_{N_k}(\eps_j^k)\ge c'\mu^{qk}$.
If the upper bound in \eqref{eq:selection} failed, choosing $\max\{\mu,1-\tau\lambda_{\min}(H_*)\}<\rho_{\rm lin}<\mu^q$ would give $\|x^k-x^*\|=O(\rho_{\rm lin}^k)$ via Proposition~\ref{thm:rate}, a contradiction. For the final assertion, $\lambda_{\min}(H_*)>(1-\mu^q)/\tau$ enforces SC by \eqref{eq:selection} and implies $H_*\succ0$, so Proposition~\ref{thm:second-order}(ii) yields strict local minimality.
\end{proof}

\begin{example}\label{ex:selection}
Take $1<p<2$, $q=p-1$, $\varphi(t)=t$, $\lambda=1$, $\alpha=1/2$, and $g(x)=(s^2+sx_2+x_2^2-s)/2-x_2$ with $s=x_1-1$, and set $L=3/2$, $\tau=1/4$, $\hat\eps=10^{-3/q}\mathbf1$, $\sigma=10^{-3}$, $x^0=(1.1,0)$, and $R=1$. Let $x^*=(1,0)$ with each $\xi_k$ uniform on $B(0,1)$; then ${H_*=1}$ and $\mathbb P(x^k\to x^*)=\mathbf1_{\{\mu^q\le3/4\}}$.
Indeed, $\nabla g(x^*)=(-1/2,-1)$, so $x^*$ is stationary and violates SC, while for sufficiently small $t>0$, $F(1,t)-F(1,0)=t^2/2-{[(1+t^p)^{1/p}-1]/2}=-t^p/(2p)+o(t^p)<0$, showing that $x^*$ is not a local minimizer. Since $(1-\mu^q)/\tau<1$ for $\mu^q>\eta:=3/4$, Theorem~\ref{thm:selection} excludes $x^k\to x^*$ almost surely here. For $\mu^q\le\eta$, we prove by induction that $x_2^k=0$ and $|s_k/\eta^k-0.1|\le0.001$, where $s_k=x_1^k-1$. Then $\rho_{\rm g}<0.1<x_1^k$, and since $\eps_1^k=\eps_2^k=10^{-3/q}\mu^k$, we have $(\eps_2^k)^q\le10^{-3}\eta^k$. Substituting into \eqref{eq:weightformula} yields $\tau w_2^k-|z_2^k|\ge0.049\tau\eta^k$, so the perturbation at $k=0$ cannot activate the second coordinate, and since the first coordinate remains positive, no event occurs. Using $(\eps_1^k)^p\le10^{-6}\eta^{2k}$, the first-coordinate update yields
$|s_{k+1}-\eta s_k|\le10^{-6}\eta^{2k}+\mathbf1_{\{k=0\}}\tau\sigma$.
Dividing by $\eta^{k+1}$ and summing bounds the error below $0.001$ for all admissible $\{\xi_k\}$, completing the induction. At $\mu^q=3/4$, $\lambda_{\min}(H_*)=1=(1-\mu^q)/\tau$, confirming that the upper bound in \eqref{eq:selection} is attained.
\end{example}

\section{Uniform escape-time bounds from initialization}\label{sec:global-time}
For $V=B(x^*,r)$, testing begins at $x^1$, so $T_V(0)=\inf\{k\ge1:x^k\notin V\}$ even if $x^0\notin V$.

\begin{theorem}[Uniform escape-time bounds]\label{thm:global-time}
Under the hypotheses of Theorem~\ref{thm:finite-boundary}, fix the parameters and uniform bounds of Theorem~\ref{thm:exit}. There exist $r_*,\eta_*>0$ such that each $r\in(0,r_*]$ admits a constant $C_r>0$ with $\mathbb E T_V(0)\le C_r$. Moreover, if $\rho_\nu\in L^{1+\delta}$ for some $\delta>0$, one can choose $r_*,\eta_*$ so that every such $r$ admits $C_r,c_r>0$ satisfying
\begin{equation}\label{eq:global-tail}
 \mathbb P(T_V(0)>N)\le C_r e^{-c_rN}\qquad(N\ge1).
\end{equation}
Both estimates hold uniformly over $x^0\in\R^n$ and all pairs $(g,x^*)$ satisfying \eqref{eq:uniform-class}--\eqref{eq:hessian-window}.
\end{theorem}

Even when $x^0=x^*$, $T_V(0)$ need not admit a finite deterministic upper bound. Indeed, consider $\varphi(t)=t$, $p=1$, $\xi_k$ uniform on $B(0,R)$, and a nonzero strict saddle point $x^*$ for which the safeguard cannot trigger in $V$. Here the trial map is independent of $k$ and fixes $x^*$, so $\|x^1-x^*\|\le\tau\sigma\|\xi_0\|$; for any finite $N$, local Lipschitz continuity and the perturbation bound ensure $x^1,\ldots,x^N\in V$ whenever $\|\xi_0\|$ is sufficiently small, an event of positive probability.

\subsection{Quantitative absolute continuity on strata}
Retain \eqref{eq:uniform-class} and case~(i) or~(ii) of Theorem~\ref{thm:finite-boundary}. Assume $0\notin\overline V$ and that safeguard steps in $V$ exit $V$, as holds for $r<a_*/4$ by \eqref{eq:guard} and the proof of Lemma~\ref{lem:event-records}(i). Under $\mathbb Q$, the $\xi_k$ are i.i.d.\ uniform on $B(0,R)$ (density $q_0=1/\Leb_n(B(0,R))$). Restricting $\mathbb Q$ to $\{T_V(0)>l\}$ without normalization keeps $x^1,\ldots,x^l$ nonzero and uniformly bounded. On strata, $|E|$ denotes active-coordinate volume.

\begin{lemma}\label{lem:fixed-prefix}
Fix $K\ge1$, taking $K=1$ when $\varphi(t)=t$ and $p=1$. There exist a stopping time $\kappa\in\{K,K+1\}$ for the filtration $\{\mathfrak F_k\}$ and constants $C_K,\theta>0$ such that
\begin{equation}\label{eq:fixed-prefix}
 \mathbb Q(\kappa=l,\ T_V(0)>l,\ x^l\in E)
 \le C_K |E|^\theta,\qquad l=K,K+1,
\end{equation}
for every Borel subset $E$ of any nonzero stratum. The constants are uniform for fixed $K$ and $r$.
\end{lemma}
\begin{proof}
At a randomized step $i$, integrating out the components of $\xi_i$ outside the output support bounds the conditional density under $\mathbb Q$ on each $d$-dimensional output stratum ($d>0$) by $C(\tau a_i)^{-d}$. At $k=0$, $a_0=\sigma$ unless $k_{\rm g}=0$. Stationarity of $x^*$ and \eqref{eq:uniform-class} uniformly bound $\|\nabla g(0)\|$; as $\Delta_{\rm g}\to0$, $x_{\rm esc}\to0$ and $F_{\hat\eps}(x_{\rm esc})-F(0)\to\lambda h(\hat\eps)>0$ uniformly, ruling out $k_{\rm g}=0$ for small $\Delta_{\rm g}$. Thus $\tau a_0$ is bounded below, so $\kappa=1$ suffices when $K=1$.

When $K>1$, necessarily $p>1$; we partition steps into blocks starting at $i=1$ and take $\kappa$ to be the first block boundary at or after $K$. A block has length two if it begins at an event $i$ with $x=x^i\ne0$ and $D=D_i<c\,m(x)$ (where $m(x)=\min_{j\in S(x)}|x_j|$), and length one otherwise. Since each block length is $\mathfrak F_i$-measurable, $\kappa$ is a stopping time; we choose $c>0$ sufficiently small depending on $K$ and the uniform bound on $x$.

For a two-step block starting at $i<K$, only paths with $T_V(0)>i+2$ contribute. Step $i+1$ is then ordinary since a safeguard would exit $V$. We show it is unperturbed with $S(x^{i+2})\subseteq S(x)$. For $x_j=0$, set $N=\||x|+t\hat\eps\|_p$ and $r_l=r_l(t)=(|x_l|+t\hat\eps_l)/N$ for $\mu^{i+1}\le t\le\mu^i$. When differentiating \eqref{eq:weightformula}, the $\varphi''$-terms have nonpositive sum because $|\varphi''(t\hat\eps_j)|\ge r_j^{p-2}|\varphi''(N)|$ by the monotonicity of $G$ and $tN'\le N$; since $N-tN'=\sum_l r_l^{p-1}|x_l|$, this yields
$t\partial_t w_j(x,t\hat\eps) \le-\alpha(p-1)\varphi'(N)r_j^{p-1} (\sum_l r_l^{p-1}|x_l|)/N\le-c_K\|x\|$.
Since $x$ is bounded and $\mu^K\le t\le\mu$, all $r_l$ stay uniformly positive. At fixed $x$, the threshold thus rises by at least $c'_K\|x\|$ as $t$ decreases from $\mu^i$ to $\mu^{i+1}$. For small $c$, this dominates $|y_j^i|\le D$ and the $O_K(D)$ change due to $x^{i+1}-x$, so $y_j^{i+1}=0$ off $S(x)$. On $S(x)$, $|y_j^i|\ge m(x)-D$ and $|x_j^{i+1}|\ge m(x)-5D/4$, with signs unchanged. As $\|z^{i+1}-z^i\|\le5(1+\tau L)D/4$, the second trial cannot reverse these signs for small $c$.
For each nonempty output support $J\subseteq S(x)$, identify $E$ with its image in $\R^J$ and set $A_J(x)=x_J-\tau\nabla_Jg(x)-\tau\lambda \Sigma(\sgn(x_J))w_J(x,\eps^{i+1})$. Then $\|x^{i+2}_J-A_J(x)\|\le C_KD$. For small $c$, $\tau a_i=D/(4R)$. With $\xi_{i,J^c}$ fixed, $x^{i+1}_{J^c}$ is constant and $x^{i+1}_J$ is affine in $\xi_{i,J}$ with linear part $\tau a_i\mathrm{Id}$. On the orthant of $x_J$, the smooth map for the second update on $J$ has Jacobian $\succeq(1-\tau L)\mathrm{Id}$ and is injective as in Lemma~\ref{lem:nonevent}. Changing variables and then integrating over $\xi_{i,J^c}$ yields
\begin{equation*}
\begin{aligned}
 &\mathbb Q(T_V(0)>i+2,\,S(x^{i+2})=J,\,x^{i+2}\in E\mid\mathfrak F_i)\\
 &\qquad\le C D^{-|J|}|E\cap B(A_J(x),C_KD)|\le C'_K\mathcal M_{\rm HL}\mathbf1_E(A_J(x)),
\end{aligned}
\end{equation*}
where $\mathcal M_{\rm HL}$ is the centered Hardy--Littlewood maximal operator on $\R^J$, with weak $(1,1)$ bound $|\{\mathcal M_{\rm HL}\mathbf1_E>z\}|\le C|E|/z$ ($z>0$).

Suppose the measure of every Borel set $E'$ on a nonzero input stratum is at most $C_{\mathrm{ac}}|E'|^\omega$ ($0<\omega\le1/2$), as holds initially on $V$. With coordinates outside $J$ fixed, the Jacobian bound for $A_J$ bounds the preimage volume of this level set by $C_K|E|/z$; integrating over the levels of $\mathcal M_{\rm HL}\mathbf1_E$ yields $C_K C_{\mathrm{ac}}\int_0^1(|E|/z)^\omega\,dz$ for each two-step block. For a single unperturbed step, the same change of variables preserves the exponent. For a single event step from $x\ne0$, set $v=|E|^{1/(2n)}$ for $0<|E|\le1$: the region $m(x)\le v$ has volume $O_K(v)$ per stratum, while $\tau a_i\ge c''_K v$ on $m(x)>v$, bounding the probability by $C_K(C_{\mathrm{ac}}v^\omega+v^{-n}|E|)$. Replacing $\omega$ by $\omega/(2n)$ at each block, summing over the finitely many block-stratum patterns, and invoking outer regularity establishes \eqref{eq:fixed-prefix}.
\end{proof}

\subsection{A stopping-time decomposition}
Take $b_{\rm vol}>0$ from Lemma~\ref{lem:interval-volume} and $\bar D$ from Theorem~\ref{thm:exit}. Choose $K$ with $\mu^K\le r$ for $p>1$, or $K=1$ for $\varphi(t)=t$, $p=1$ (where the ordinary trial map is independent of $k$). Until a safeguard triggers, we couple with a late-started safeguard-free process; since any safeguard in $V$ exits $V$, the escape-time bound and \eqref{eq:before-volume} still hold.

For each $k\ge K$, define $L_{k,V}=\sup_{m\ge0,\,\mathcal N_{k,m}}\bigl\{b_{\rm vol}m+\log(\bar D/D_{k+m})\bigr\}$, where $\mathcal N_{k,m}$ is the event introduced before Lemma~\ref{lem:interval-volume}, with the conventions $\sup\varnothing=0$ and $\bar D/0=+\infty$. Every trial displacement in the supremum---including that at the first event, if any---is $\mathfrak F_k$-measurable, as is $L_{k,V}$. On each stratum, whether or not the safeguard is enabled and still unused,
\begin{equation}\label{eq:waiting-volume}
 |\{x:L_{k,V}(x)>v\}|\le Ce^{-v}\qquad(v\ge0).
\end{equation}
Substituting $\upsilon=(\bar D/r)e^{b_{\rm vol}m-v}$ into \eqref{eq:before-volume} and summing establishes \eqref{eq:waiting-volume}. Under $\mathcal N_{k,m}$, $D_{k+m}\le\bar D$ implies $b_{\rm vol}m\le L_{k,V}$, so escape, the safeguard, or an event must occur within $1+L_{k,V}/b_{\rm vol}$ steps; moreover, if an event occurs first at $j$, then $\log(\bar D/D_j)\le L_{k,V}$.

Define $W_k=\sum_{i<k}\log^+(\rho_\nu(\xi_i)/q_0)$, with $\log^+0=0$; on $\mathfrak F_k$, the likelihood ratio of $\mathbb P$ with respect to $\mathbb Q$ is bounded by $e^{W_k}$. Under $\mathbb P$, the increments of $W$ have finite mean by \eqref{eq:entropy-integrability}, and when $\rho_\nu\in L^{1+\delta}$ for some $\delta>0$, they also have a finite positive-order exponential moment.

\begin{proof}[Proof of Theorem~\ref{thm:global-time}]
Combining \eqref{eq:fixed-prefix} and \eqref{eq:waiting-volume} for $l=K,K+1$ and splitting on $\{W_{K+1}\le\theta v/2\}$ yields $\mathbb P(T_V(0)>\kappa,\ L_{\kappa,V}>v)\le Ce^{-\theta v/2}+\mathbb P(W_{K+1}>\theta v/2)$, which is integrable in $v$ and decays exponentially when $\rho_\nu\in L^{1+\delta}$. On $\{T_V(0)>\kappa\}$, any safeguard step exits $V$, so the waiting-time bound applies. Set $k_{\mathrm{ev}}=\inf\{j\ge\kappa:j<T_V(0),\ \iota_j=1,\ k_{\rm g}\notin[\kappa,j]\}$ (with $\inf\varnothing=+\infty$). On each $\{k_{\mathrm{ev}}=j\}\in\mathfrak F_j$ with $j<\infty$, $x^j\in V$ and \eqref{eq:exit-mean} bounds the conditional mean remaining time by $C(1+L_{\kappa,V})$; summing over $j$ together with the integrable tail and $\kappa\le K+1$ yields the mean bound. When $L_{\kappa,V}\le aN$, the waiting time is at most $1+aN/b_{\rm vol}$, and summing \eqref{eq:exit-tail} with $\beta=1$ over $j$ yields
$\mathbb P(T_V(0)>N,\,L_{\kappa,V}\le aN)\le C\exp(aN-c(N-K-2-aN/b_{\rm vol}))$ for large $N$. Taking $a>0$ small yields \eqref{eq:global-tail}, uniformly for fixed $r$.
\end{proof}

\subsection{Escape times under a fixed radial law}\label{subsec:global-comparison}
\begin{figure}[H]
\centering
\includegraphics[width=0.80\linewidth]{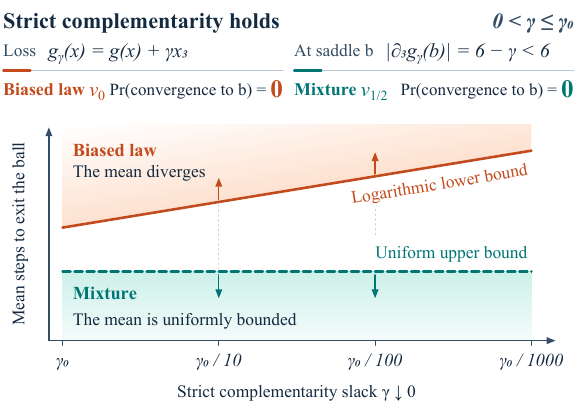}
\caption{Schematic bounds on the mean escape time from $V$ as $\gamma\downarrow0$.}
\label{fig:escape-bounds}
\end{figure}

Retain $g_\gamma,\nu_0,\nu_{1/2}$ from Section~\ref{subsec:angular-start} and set $V=B(b,2v_{\rm ref})$. Small $\gamma>0$ introduces slack $\gamma$ in \eqref{eq:S2} at $b$ without altering $Q$ or the restricted Hessian; Figure~\ref{fig:escape-bounds} illustrates the bounds on $\mathbb E[T_V(0)]$ given by Corollary~\ref{cor:initial-comparison}.

\begin{corollary}\label{cor:initial-comparison}
There exist an open neighborhood $\mathcal O\subset V$ of $x_{\rm ref}$, a number $\gamma_0\in(0,v_{\rm ref})$, and constants $c_0,c,C>0$ such that, for every $x^0\in\mathcal O$ and $0<\gamma\le\gamma_0$, ERPR almost surely avoids $b$ under both distributions and
\begin{equation}\label{eq:initial-comparison}
 \mathbb P_{\nu_0,g_\gamma}\bigl(T_V(0)\ge c_0(1+\log(v_{\rm ref}/\gamma))\bigr)=1,\quad\mathbb P_{\nu_{1/2},g_\gamma}(T_V(0)>N)\le C e^{-cN}\;(N\ge1).
\end{equation}
\end{corollary}
\begin{proof}
Since $\gamma>0$, Theorem~\ref{thm:saddle}(i) implies almost sure avoidance under both distributions, while \eqref{eq:guard} rules out any safeguard step in $V$.

By continuity and compactness of $\operatorname{supp}\nu_0$, the strict inequalities for $x^1\in\mathcal B_1$ and $v_1>v_{\rm ref}/2$ in Proposition~\ref{prop:biased} persist under $\nu_0$ for nearby $x^0$ and small $\gamma$, where $v_k=b^\top(x^k-b)$ ($k\ge1$). In \eqref{eq:trap-trial}, the third entry becomes $[\rho-0.05+\eta_3-\gamma/v_k]_+$ ($\eta_3>0$). At unperturbed steps it vanishes, forcing $\rho\le0.05-\eta_3+\gamma/v_k\le0.051$ for $\gamma/v_k\le10^{-3}$. The same $\rho^+-\rho$ and $v^+/v$ estimates yield \eqref{eq:trap-band} at $k+1$ when $x^k\in\mathcal B_k$ (with $v_{k+1}\ge0.9899v_k$); hence $x^k\in\mathcal B_k\subset V$ while $2\gamma/v_{\rm ref}\le10^{-3}(0.9899)^{k-1}$, giving the lower bound.

At $\gamma=0$, $\partial_3 F(x)<0$ throughout $\overline V\cap\{x_3<0\}$, ruling out stationary points there. Both the restriction of $F$ to $\{x_3=0\}$ and its smooth extension from $\{x_3>0\}$ have zero gradient at $b$, and in the bases $(a,b)$ and $(a,b,\mathbf e_3)$, their Hessians at $b$ are $\Diag(-1,1)$ and
$\left(\begin{smallmatrix}-1&0&-1\\0&1&1/20\\-1&1/20&0\end{smallmatrix}\right)$.
In $\overline V$, write $H_{\rm pl},H_+$ for the respective Hessians. Zeroing both $1/20$ entries of $H_+(b)$ changes it by $1/20$ in operator norm, so $\sigma_{\min}(H(b))\ge(\sqrt5-1)/2-1/20>1/2$ for $H\in\{H_{\rm pl},H_+\}$. Only $-3\|x\|$ affects $H(x)-H(b)$, giving $\|H(x)-H(b)\|\le18v_{\rm ref}/(1-2v_{\rm ref})^2<0.002$ on each domain in $\overline V$. Integration along segments from $b$ excludes other stationary points in $\overline V$.

With loss $g_\gamma$, write $F^{(\gamma)}$ for the objective and $P_k=F^{(\gamma)}_{\eps^k}(x^k)$. For $\nu_{1/2}$, choose $V'=B(b,r')$ with $\overline{V'}\subset V$ so that Lemma~\ref{lem:interval-volume}(ii) and Theorem~\ref{thm:exit}(ii) (with $\beta=1$) apply uniformly in $\gamma$. Since $0\notin\overline V$, \eqref{eq:weightformula} yields joint continuity of the trial map in $(x,t,\gamma)$ up to $t=\gamma=0$ (where $t=\mu^k$), and the limiting trial map has $b$ as its unique fixed point in $\overline V$ by Proposition~\ref{prop:subdiff}(i) and the preceding uniqueness argument. Thus, for sufficiently large $k$ and small $\gamma$, compactness yields $D_k\ge s_0>0$ on $\overline V\setminus V'$ and Proposition~\ref{prop:onestep}(i) implies $P_k-P_{k+1}\ge\eta:=c_d(3s_0/4)^2$.

By continuity, choose a concentric ball $U\subset V'$ and $K\ge1$ with $\mu^K\le r'$ such that $|P_k-F^{(\gamma)}(b)|<\eta/3$ uniformly for $k\ge K$, $x^k\in U$. Between two such visits before escape, $P_k$ drops by less than $2\eta/3$, ruling out any step from $\overline V\setminus V'$ by the preceding bound. Enlarging $K$ and shrinking $\gamma_0$ likewise gives $D_k\ge s_U>0$ on $\overline V\setminus U$. On $\{T_V(0)>K\}$, $P_K$ is uniformly bounded above and $g_\gamma$ below (since $Q\succ0$), so Proposition~\ref{prop:onestep}(i) and~(iii) bound the count of $k\in[K,T_V(0))$ with $x^k\notin U$ by a fixed integer $N_{\mathrm{out}}$. If $T_V(0)>N>K+2N_{\mathrm{out}}+1$, both $[K,K+N_{\mathrm{out}}]$ and $[N-N_{\mathrm{out}},N]$ contain some $k$ with $x^k\in U$, so $x^k\in V'$ on $[K+N_{\mathrm{out}},N-N_{\mathrm{out}}]$.

Since $0\notin\overline V$ and the safeguard cannot apply in $V$, Lemma~\ref{lem:fixed-prefix} at $K+N_{\mathrm{out}}$ yields $\kappa\in\{K+N_{\mathrm{out}},K+N_{\mathrm{out}}+1\}$ satisfying \eqref{eq:fixed-prefix} uniformly in $\gamma$, with $a_0=\sigma$ and uniform derivative bounds. Set $\mathcal E_{\mathrm{in}}=\{T_V(0)>\kappa,\ x^\kappa\in V'\}$. Because $\nu_{1/2}$ has bounded density, the likelihood ratio is bounded on $\mathfrak F_{K+N_{\mathrm{out}}+1}$, and summing \eqref{eq:fixed-prefix} over both $l$ and all strata for the sets in \eqref{eq:waiting-volume} yields $\mathbb P(\mathcal E_{\mathrm{in}},L_{\kappa,V'}>v)\le Ce^{-\theta v}$. For $N>K+2N_{\mathrm{out}}+1$, $\kappa\le K+N_{\mathrm{out}}+1<N-N_{\mathrm{out}}$, so $T_V(0)>N$ implies $\mathcal E_{\mathrm{in}}$ and $x^k\in V'$ for $\kappa\le k\le N-N_{\mathrm{out}}$, whence $T_{V'}(\kappa)>N'=N-K-2N_{\mathrm{out}}-1$. For small $\zeta>0$, the proof of Theorem~\ref{thm:global-time} gives $\mathbb P(\mathcal E_{\mathrm{in}},L_{\kappa,V'}\le\zeta N',T_{V'}(\kappa)>N')\le Ce^{-cN'}$, while $\mathbb P(\mathcal E_{\mathrm{in}},L_{\kappa,V'}>\zeta N')\le Ce^{-\theta\zeta N'}$.
\end{proof}

\section{Conclusion}\label{sec:conclusion}
To address unified proximal reweighting and nonsmooth saddle avoidance without strict complementarity, we proposed ERPR for~\eqref{eq:P} via a scalar curvature condition.
ERPR preserves exact zeros under direct soft thresholding and, without requiring weak convexity, active manifolds, or damping, almost surely avoids all nonzero strict saddle points from every fixed initial point, with uniform mean escape-time bounds from initialization on small saddle balls. With a fixed radial law, changing only perturbation directions can reduce convergence probability to a strict saddle from one to zero, and under strict complementarity can separate diverging and uniformly bounded mean escape times as a slack vanishes. Future work may adapt directions to local geometry and extend event-triggered randomization to low-rank or constrained problems.

\paragraph{Funding.} This work was supported by the National Natural Science Foundation of China (Grant Nos.~12171339 and~12471296).

\paragraph{Competing interests.} The authors have no relevant financial or non-financial interests to disclose.

\paragraph{Availability of data and materials.} No external datasets were used in this study. The examples and their parameters are described in the article.

\bibliographystyle{plain}
\bibliography{references}

\end{document}